\documentclass[reqno,oneside,notitlepage]{amsart}

\usepackage[utf8]{inputenc} %
\usepackage[english]{babel}

\usepackage{amssymb}
\usepackage{amscd}
\usepackage{mathrsfs}
\usepackage{latexsym}
\usepackage{esint}
\usepackage{dsfont} %

\usepackage{geometry}

\usepackage{graphicx} 
\usepackage{tikz}
\usetikzlibrary{patterns, arrows.meta, calc, decorations.pathreplacing}

\usepackage{xspace}
\usepackage{float}
\usepackage[dvipsnames]{xcolor}

\usepackage[colorlinks=true, linkcolor=blue, citecolor=BrickRed, urlcolor=blue]{hyperref}

\usepackage{csquotes}
\usepackage[backend=biber,style=numeric,maxnames=99,minnames=1]{biblatex}
\AtEveryBibitem{%
  \clearfield{url}%
  \clearfield{issn}%
  \clearfield{isbn}%
  \clearfield{pagetotal}%
} 
\DeclareFieldFormat[article]{volume}{\mkbibbold{#1}}  
\DeclareFieldFormat[article]{number}{\mkbibparens{#1}}  

\renewbibmacro*{volume+number+eid}{
  \printfield{volume}%
  \setunit{}%
  \printfield{number}%
  \setunit{\addcomma\space}%
  \printfield{eid}}

\AtBeginBibliography{%
  \footnotesize
  \setlength{\emergencystretch}{2em}%
}
\usepackage{enumitem}

\theoremstyle{plain} %
\newtheorem{theorem}{Theorem}[section]
\newtheorem{lemma}[theorem]{Lemma}
\newtheorem{corollary}[theorem]{Corollary}

\theoremstyle{definition} %

\theoremstyle{remark} %
\newtheorem{remark}[theorem]{Remark}

\numberwithin{equation}{section}

\newcommand{\R}{\ensuremath{\mathbb{R}}}

\newcommand{\SER}{\Lambda}

\DeclareMathOperator{\diag}{diag}
\DeclareMathOperator{\dist}{dist}

\DeclareMathOperator{\Aff}{Aff}

\DeclareMathOperator{\Lip}{Lip}

\newcommand{\K}{\mathscr{K}}

\title[Energy scaling laws for three-well elastic $p$-energies]{On energy scaling laws for singular perturbation problems with three-well elastic $p$-energies without gauges}
	\author{Timo Hofmann}
\address{Institute for Applied Mathematics, University of Bonn, Endenicher Allee 60, 53115 Bonn, Germany}
\email{thofman1@uni-bonn.de}
	\author{Lennart Machill}
\address{Institute for Applied Mathematics, University of Bonn, Endenicher Allee 60, 53115 Bonn, Germany}
\email{lmachill@uni-bonn.de}
\author{Angkana Rüland}
\address{Institute for Applied Mathematics and Hausdorff Center for Mathematics, University of Bonn, Endenicher Allee 60, 53115 Bonn, Germany}
\email{rueland@uni-bonn.de}

\begin{document}

\begin{abstract}
We study a scaling law for a non-(quasi-)convex problem motivated by the analysis of microstructures 
 arising in  shape-memory alloys. 
 Revisiting the setting of  Lorent \cite{Lorent01}, we focus on the material nonlinearity and consider a three-well elastic energy that neglects the presence of gauges. 
More precisely, we deduce a lower scaling bound for a \emph{second-order} Dirichlet boundary datum and verify its sharpness by resorting to the upper bound construction in \cite{RT23a}.
In order to deduce the lower scaling bound, following  Lorent \cite{Lorent01}, we consider a real-space argument which allows us to treat general  $L^p$-based  elastic energies. 
This extends the  pioneering methods by Lorent that deduces a lower scaling bound for a discretized three-well energy in the case $p=1$, and by Chan and Conti \cite{ChanConti2015} for first-order Dirichlet boundary data in the context of continuous two-well energies.  
\end{abstract}


\maketitle

\section{Introduction}
\label{sec:intro}
Singularly perturbed multi-well energies arise in a variety of problems motivated by materials science, including the modelling of shape-memory alloys \cite{Bhat, BallJames1987, M06, Rindler, R25micro}, elastic stretching and bending problems \cite{BellaKohn, BellaKohn14,BellaMarziani25,Marziani2026} as well as models from micromagnetism \cite{KnupferNolte18,KnupferMuratovNolte19,KnupferStantejsky22,GinsterZwicknagl24,RiedRoman25}. In this article,  we focus on a model without gauge invariances with  $L^p$-based  elastic energies and a $BV$-based singular perturbation contribution
\begin{align} \label{eq:three_well}
E_\varepsilon^{(p)}(u,\Omega):= E_{el}^{(p)}(u,\Omega) +   E_{\varepsilon,surf}(u,\Omega):=\int_\Omega \dist^p(\nabla u(x),\mathscr{K}) +\varepsilon |D^2u|(\Omega)  , 
\end{align}
where $p\geq 1$ and $\K \subset \R^{n\times n}_{diag}:= \{M \in \R^{n \times n}: \ M \mbox{ is a diagonal matrix}\}$. Typically the set $\K$ is non-quasiconvex and the corresponding elastic energies hence give rise to complex energy landscapes with possibly infinitely fine microstructures.

In this article, we seek to obtain an associated scaling law in the singular perturbation parameter $\varepsilon>0$ as $\varepsilon \rightarrow 0$, i.e., we study the behaviour of $\inf_{u\in \mathcal{A}^{ (p)}}E_\varepsilon^{(p)}(u,\Omega)$ as $\varepsilon \rightarrow 0$ for a suitable class of admissible displacements $\mathcal{A}^{(p)}$. We view the resulting scaling law as providing important information on the complexity of the resulting microstructure. While it does not reveal the ``optimal structure'' of minimizers, it does encode valuable insights on the involved length scales and hence on the minimizing structures.

In order to achieve this, we revisit and extend ideas by Lorent from \cite{Lorent01} in which scaling laws for a discrete three-well problem had been deduced. In particular, we translate Lorent's ideas which had been detailed for a finite element model to the continuum (see also \cite{Lorent09} for a one-to-one relation between continuum and discrete models), extend them from the case $p=1$ 
to general  $L^p$-based  energies with $p\geq 1$ and provide a direct proof instead of relying on a contradiction argument.

\subsection{The three-well problem of Lorent}
\label{sec:three-well}
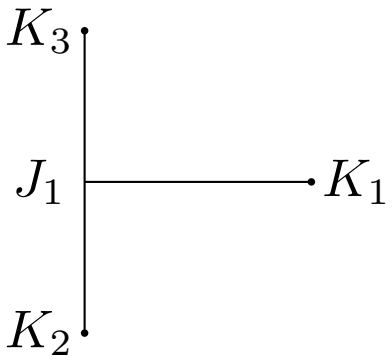
\begin{figure}[t]
  \centering
\begin{tikzpicture}
  \draw (0.5,0) -- (2,0);
   \draw (0.5,-1) -- (0.5,1);
  \node at (0.2,0) {$J_1$};
\node at (0.2,1) { $K_3$};
\node at (0.2,-1) { $K_2$};
\node at (2.3,0) {$K_1$};

\node at (2,0) [circle,fill,inner sep=0.5pt]{};
\node at (0.5,1) [circle,fill,inner sep=0.5pt]{};
\node at (0.5,-1) [circle,fill,inner sep=0.5pt]{};

\end{tikzpicture}
  \caption{A schematic visualization of the lamination convex hull formed by $\mathscr{K}$.}
    \label{fig:comparisonnonlinera}
\end{figure}

Following Lorent \cite{Lorent01}, we will assume that the set $\K$ has a specific ``one-dimensional'' structure allowing for the presence of second-order laminates.
In this setting,  $\mathscr{K}$ is of the form $\mathscr{K}=\{K_1,K_2,K_3\}$, where 
\begin{align}\label{eq:wells}
K_1=\diag(1,0)\,,\quad K_2=\diag(-1,-1)\,,\quad K_3=\diag(-1,1)\,.
\end{align}
We refer to the set $\K$ as the energy wells. Physically, they model the stress-free strains of a given material.
  We note that the energy wells from above allow for laminate structures up to order two. Indeed, rank-one connections within $\mathscr{K}$ are given by
  \begin{align}\label{eq:rankoneconnections}
    K_3 - K_2 = 2 e_2 \otimes e_2, \qquad K_1 - J_1 = 2 e_1 \otimes e_1 \quad \text{for} \quad J_1 = \frac{1}{2} (K_2+K_3) ,
 \end{align}
see Figure~\ref{fig:comparisonnonlinera}. 
Furthermore we choose $\Omega=  (0,1)^2 $ and we define the set of admissible transformations to be $\mathcal{A}^{(p)}=\{u\in W^{1,p}(\Omega,\R^2) \,;\, Du\in BV(\Omega,\R^{2\times 2}) \, {\rm and}\, u|_{\partial \Omega}=0\}$.

We highlight that a discrete  analogue of the energy in \eqref{eq:three_well},  based on a finite element approximation, was already studied in \cite{Lorent01} for the case $p=1$. 
Furthermore in \cite{Lorent09} it was shown that the scaling of the minimal energy of the continuous problem and the minimal energy of the discrete problem are the same. As a consequence of these results, it is already known that 
$$
\varepsilon^{1/3}\lesssim \inf_{u\in \mathcal{A}^{(1)}}E_\varepsilon^{(1)}(u,\Omega)
$$
holds for sufficiently small $\varepsilon$. An upper bound construction shows that this scaling behaviour is optimal, see  e.g.\ \cite[Theorem 3.3]{C99}. 

In this article, we revisit the results from \cite{Lorent01},  and
transfer them into a continuous argument. Instead of the detour via the finite element method,
we introduce a suitable approximation with piecewise affine (not necessarily continuous) functions. 
Moreover, we consider general exponents $p \in [1,\infty)$ and provide the optimal energy scaling for the full range of $p\geq 1$. We remark that for the setting $p>1$ laminate microstructures do no longer provide optimal scaling configurations (as in \cite{Lorent01}) but have to be replaced by branching type structures (see the discussion in Section \ref{sec:upper}).
We show that the ideas from \cite{Lorent01} remain valid in this setting.

\subsection{The main scaling result and its ideas}
\label{sec:threewellthm}

As our main result, we turn to the scaling of \eqref{eq:three_well} and deduce the associated  lower scaling bound  in $\varepsilon>0$.

\begin{theorem} \label{thm-lower-bound}
There exist $\varepsilon_0>0$ and a constant $c_*>0$ such that for all $\varepsilon \in (0,\varepsilon_0)$ it holds that
$$
 \inf_{u\in \mathcal{A}^{(p)}}  E_\varepsilon^{(p)}(u,\Omega)\geq  c_* \varepsilon^{\frac{p}{p+2}}
$$  for any $p\ge 1$. 
Moreover, $c_*$ satisfies
$$
 c_*=\left(  \frac{1}{768\cdot 2080^p \cdot 4000^p C^p}  \left( \frac{2}{5 \cdot 320 \cdot 200^p C^p } \right)^p \right)^{1/(p+2)} , 
$$
where $C>0$ is given in Lemma \ref{lem-comp-poincare} below.
\end{theorem}
An  upper bound construction shows that the lower scaling bound in $\varepsilon>0$ is optimal, i.e., there exist a constant $C_*> c_*$ and a sequence of functions $(u_\varepsilon)_\varepsilon \subset \mathcal{A}^{(p)}$ such that
\begin{align*}
  E_\varepsilon^{(p)}(u_\varepsilon,\Omega) \leq C_* \varepsilon^{\frac{p}{p+2}}.
\end{align*}
In fact, this was shown e.g.\ in \cite{RT23a} via iterated branching structures, and we refer to
Section~\ref{sec:upper} for a summary of the latter construction.

In our set-up we consider $L^p$-based energies with $p\in [1,\infty)$ which implies that simple laminate structures are in general no longer structures with the optimal energy scaling. Instead, branching constructions provide the optimal scaling behavior for $p>1$. Nevertheless, as outlined below, the ideas introduced in \cite{Lorent01} (for $p=1$ in which simple laminates are scaling optimal) are robust and are also applicable in this setting. More precisely, as in \cite{Lorent01}, the strategy of the proof of Theorem \ref{thm-lower-bound} 
is to use a real-space localization technique. The general goal is to select representative rectangles $R$ of dimensions $\nu_1 \times \nu_2$, where the energy $E_\varepsilon^{(p)}(u,R)$ is comparable with the total energy on $\Omega$, and contains a sufficient amount of energy to deduce the overall lower bound. 
Instead of an immediate localization on these rectangles $R$ with $E_\varepsilon^{(p)}(u,R) \sim \nu_1 \nu_2
E_\varepsilon^{(p)}(u,\Omega)$ as e.g.\ in \cite{CC14},
a central idea of \cite{Lorent01} is to localize first on minirows of height $\varepsilon$, which serves as a reference row for the construction of these rectangles $R$. This also explains the validity of the argument both for $p=1$  and for $p>1$ outlined in the present article, as only sufficiently many ``representative'' domains have to be present.

Although the argument from \cite{Lorent01} implicitly detects the length scales $\nu_1$ and $\nu_2$ via a contradiction argument,
the formulation as a direct proof with free parameters $\nu_1$ and $\nu_2$ characterizes these length scales purely in terms of the energy $E_\varepsilon^{(p)}(u,\Omega)$. 
As we work in the continuous setting, we first construct a suitable version of discrete approximations of $u$. More specifically, we pass to affine approximations on squares with side lengths $\varepsilon$ such that we obtain an $L^\infty$ control of the jump between neighboring squares as the associated space is finite dimensional, see Lemma~\ref{lem-comp-poincare} below, which also allows us to follow the argument of \cite{Lorent01}.
The direct approach then makes it possible to identify $\nu_1$ as the scale on which horizontal oscillations of the approximation occur, whereas $\nu_2$ is the scale below which no vertical oscillations arise.
More precisely, due to the boundary data, oscillations between the wells $K_1$ and $K_2$ or $K_3$ are visible on minirows as long as $\nu_1$ is sufficiently large with respect to the energy $E_\varepsilon^{(p)}(u,\Omega)$, see Lemma~\ref{lem-pki-mki-rki}. Up to the scale $\nu_2$, the gradient does not jump in the vertical direction, for which the scale is also quantified in terms of energy, see Lemma~\ref{lem-def-Ui-Phi2}.
Thus, the transition between two phases inside the generated rectangle of dimension $\nu_1 \times \nu_2$ yields the desired lower bound.
We refer to Subsection~\ref{sec:heuristics} for a more detailed outline of this reduction.

\subsection{Relation to the literature}

Let us comment on the relation of our result to the available ones from the literature. Scaling laws for models for shape-memory alloys have been objects of intensive research. Building on the seminal results \cite{KM92, KM94} on a two-well model without gauge invariants, these scaling laws have been derived in order to infer information on the structure and complexity of minimizers and minimizing sequences. For instance, already in the seminal work of  Kohn and Müller  \cite{KM92, KM94}, they have allowed to differentiate between branching and lamination regimes giving important insight into possible minimizers. Hence, scaling laws have been investigated for various models: Such models include two-well problems within the geometrically linearized and nonlinear theories of elasticity  \cite{CO09, CO12,CC14, ChanConti2015, RT24, MR26, CDMZ20},  the investigation of nucleation results  \cite{KK11, KKO13, KO19, RT23, AKKR24, TZ24},  the structure of higher-order laminates  \cite{RT22, RT23a, MR26, IKRTZ26}  as well as models inspired by hysteresis  \cite{Z14,CDZ17,CZ16}.  Moreover, models for low energy microstructures \cite{CKZ17, CDPRZZ20, GRTZ25},  asymptotic self-similarity results \cite{C00, CDKZ21}  and the effects of different forms of surface energies \cite{RTTZ25} have been investigated.
 We mention \cite{TS21,TS21a} analyzing further rigidity problems of branching microstructures.
We also highlight recent scaling laws for incompatible two-well problems \cite{PF25,MRP26}.
Further we point to \cite{CoKoOl24} relating bending effects with twinning and to \cite{BellaKohn,BellaKohn14,BellaMarziani25,Marziani2026} for wrinkling phenomena.
Scaling laws also find applications in biomembranes \cite{Anastasija26}, compliance minimization \cite{KW14,KW16,PW22},
as well as in magnetism \cite{ChoksiKohnOtto99,KnupferNolte18,KnupferMuratovNolte19,KnupferStantejsky22,GinsterZwicknagl24,RiedRoman25}.

The scaling law from Theorem \ref{thm-lower-bound} belongs to the class of scaling laws for higher-order laminates. After the pioneering work by Lorent \cite{Lorent01} who considered the case of the three wells from above in a discrete setting and for $p=1$, higher-order scaling laws had been systematically analyzed by means of Fourier methods in a series of works  including the analysis of certain $T_N$-structures \cite{RT22, RRT23, RT23a, MR26, IKRTZ26, ARCTATCZ25, MachillTartar}.
In \cite{ARCTATCZ25} it was rigorously proved that the lower bounds which are deduced in a Fourier analytical framework transfer to perturbations as in \eqref{eq:three_well}.
By  virtue of the results from \cite{Lorent09} which establishes a discrete-to-continuum scaling relation, all of these results would also immediately transfer to discrete models with $p=2$. 

In the present article, we again return to the original -- real-space -- ideas of Lorent for the three-well problem. In view of potential applications to models with gauge invariants (see also \cite{L06}), we revisit Lorent's ideas and extend these to the full range $p \in [1,\infty)$ and directly work with continuum energies. We show that also for $p>1$, in which branching constructions are energetically favoured compared to laminates, the strategy of Lorent remains robust and provides the optimal lower scaling bounds. In particular, for the special case of second-order laminates, contrary to the arguments relying on the described Fourier tools, we can here directly deal with elastic energies of arbitrary $p$-growth behaviour. In comparison, in the Fourier theoretic framework from \cite{MR26}, we had extended the Fourier tools to the regime $p \in [2,\infty)$, however, the regime $p \in [1,2)$ was not immediately accessible. We hope that building on the real-space results, we may eventually turn to settings involving second-order data and (linear and, in particular, nonlinear) gauges. 
 We also mention that real space localization methods for first-order Dirichlet boundary data in the context of continuous two-well energies as in \cite{CC14,ChanConti2015} were also applied
for general $L^p$-based energies, see e.g.\ \cite{CDZ17}. 

Closely related functionals as in \eqref{eq:three_well} arise in the study of classical Modica--Mortola energies \cite{ModicaMortola77},
and the derivation of sharp-interface limits for states with energies of order $\varepsilon$ via $\Gamma$-convergence, see \cite{Braides02} for an introduction.
The solid-to-solid transformation setting in the regime of ``bounded surface energy scaling'' was first analyzed in \cite{ContiFonsecaLeoni02},
followed by models including gauges \cite{ContiSchweizer06lin,ContiSchweizer06nonlin,FriedrichDavoli25} and their relation with discrete models \cite{KitavtsevLuckhausRueland17}.
We also refer to \cite{SavinValdinoci12,Heilmann25,HeilmannFusco26,Gianna26,Davide25} for recent developments 
on Modica--Mortola-type models with more general perturbations and to \cite{Steinke2025,Kreutz1,Kreutz2} for second-order $\Gamma$-limits.

\subsection{Outline of the article}
The remainder of the article is structured as follows: In Section \ref{sec:proofs_threewell}, we present the argument for the lower scaling bound. This is based on energy localization arguments in combination with sufficiently strong $L^{\infty}$ bounds which enforce oscillations between the wells.   To this end, we suitably adapt the ideas from \cite{Lorent01} to our setting. In particular, we turn the indirect proof from \cite{Lorent01} into a direct argument which holds for all $p \in [1,\infty)$.
 In Section \ref{sec:upper} we complement the derivation of the lower bound by a discussion of an upper bound construction.

\section{Proof for the lower bound}
\label{sec:proofs_threewell}

In this section, we present the proof of the main result of this article, i.e., of the lower scaling bound from Theorem \ref{thm-lower-bound}. In order to give an overview of it, we first heuristically discuss its outline in the next subsection and then introduce the main quantities, following \cite{Lorent01}.

 \subsection{Outline of the proof argument}
\label{sec:heuristics}

Let us discuss the main ideas behind the proof of Theorem \ref{thm-lower-bound} in more detail. It strongly relies on the ideas from \cite{Lorent01} and adapts them suitably to the setting of general $p\geq 1$.  As in the original setting of \cite{Lorent01}, it is instructive to first consider a suitable laminate upper bound construction, and, building on this, to subsequently present the heuristics behind the proof.
We emphasize that for branching constructions, which are energetically favored for $p>1$, the length scales are ``not as evenly distributed'' as in the laminate setting. Yet on a representative part of the domain, they are also roughly of this structure (see the discussion in Section \ref{sec:upper}). As a consequence, as shown below, Lorent's strategy from \cite{Lorent01} also persists in this regime.

\begin{figure}[t]
\begin{tikzpicture}[scale=2.4]
    \def\cols{4}
    \def\rows{28} 
    \def\w{1}  %
    \def\h{0.1429}  %

\filldraw[color=red, opacity=.4] (2*\w,8*\h) -- (3*\w,8*\h) -- (3*\w,9*\h) --(2*\w,9*\h) -- (2*\w,8*\h) -- cycle;

\node[text=red] at (2.75*\w, 8*\h-.1) {$R$};

    \foreach \i in {0,...,3} {
        \foreach \j in {0,...,27} {

            \coordinate (BL) at (\i*\w, \j*\h);           %
            \coordinate (BR) at (\i*\w + \w, \j*\h);      %
            \coordinate (TL) at (\i*\w, \j*\h + \h);      %
            \coordinate (TR) at (\i*\w + \w, \j*\h + \h); %
            \coordinate (M)  at (\i*\w + 0.5*\w, \j*\h + 0.5*\h); %
            \coordinate (BM) at (\i*\w + 0.5*\w, \j*\h);  %
            \coordinate (TM) at (\i*\w + 0.5*\w, \j*\h + \h); %
            \coordinate (LM) at (\i*\w, \j*\h + 0.5*\h);  %
            \coordinate (RM) at (\i*\w + \w, \j*\h + 0.5*\h); %

            \draw[black, thin] (BL) rectangle (TM);

            \draw[black, thin] (BM) -- (TM);

        }

        \draw[pattern=north west lines, pattern color=gray] (\i*\w, 0) -- (\i*\w + \w, 0) -- (\i*\w + 0.5*\w, 2*\h) -- cycle;
        \draw[pattern=north west lines, pattern color=gray] (\i*\w, \rows*\h) -- (\i*\w + \w, \rows*\h) -- (\i*\w + 0.5*\w, \rows*\h -2*\h) -- cycle;
    }
    \foreach \i in {0,...,3} {
        \foreach \j in {0,2,4,...,26} {
        \draw[pattern=north west lines, pattern color=gray] (\i*\w, \j*\h) -- (\i*\w , \j*\h+\h) -- (\i*\w + 0.1*\w, \j*\h+\h) -- cycle;
        }
}

\foreach \i in {0,...,3} {
        \foreach \j in {1,3,5,...,27} {
        \draw[pattern=north west lines, pattern color=gray] (\i*\w, \j*\h) -- (\i*\w+.1*\w , \j*\h) -- (\i*\w , \j*\h+\h) -- cycle;
        }
}

\foreach \i in {0,...,3} {
        \foreach \j in {2,4,...,24} {
        \draw[pattern=north west lines, pattern color=gray] (\i*\w+.5*\w, \j*\h) -- (\i*\w +.5*\w, \j*\h+\h) -- (\i*\w + .4*\w, \j*\h+\h) -- cycle;
        }
}

\foreach \i in {0,...,3} {
        \foreach \j in {3,5,...,25} {
        \draw[pattern=north west lines, pattern color=gray] (\i*\w+.5*\w, \j*\h) -- (\i*\w+.4*\w , \j*\h) -- (\i*\w +.5*\w, \j*\h+\h) -- cycle;
        }
}

\foreach \i in {0,...,3} {
        \foreach \j in {0,2,...,26} {
    \node at (\w*\i+0.2*\w, \h*\j+.5*\h) {$K_2$};
        }
}

\foreach \i in {0,...,3} {
        \foreach \j in {1,3,...,27} {
    \node at (\w*\i+.2*\w, \h*\j+.5*\h) {$K_3$};
        }
}

\foreach \i in {0,...,3} {
    \node at (\w*\i+0.7*\w, \h*13+.5*\h) {$K_1$};
        }

    \draw[black, thick] (0,0) rectangle (\cols*\w, \rows*\h);

    \draw[|-|] (0, \rows*\h + 0.1) -- (.5*\w, \rows*\h + 0.1) node[midway, above] {$\varepsilon^{\frac{1}{p+2}}$};
    \draw[|-|] (-0.1, \h) -- (-0.1, 2*\h) node[midway, left] {$\varepsilon^{\frac{2}{p+2}}$};

\node at (-.2, \h*13+.5*\h) {$\Omega$};

\end{tikzpicture}

\caption{The figure shows the distribution of the gradient of a second-order laminate construction $u^{(\varepsilon,p)}$ where the value of the gradient and the size of the building blocks are indicated in the figure. Here the gray shaded region corresponds to a cutoff region such that $u^{(\varepsilon,p)}$ attains the correct boundary values and such that $u^{(\varepsilon,p)}$ is continuous.\\
Furthermore the rectangle $R$ is highlighted in red.} \label{fig-opt-fct}
\end{figure}
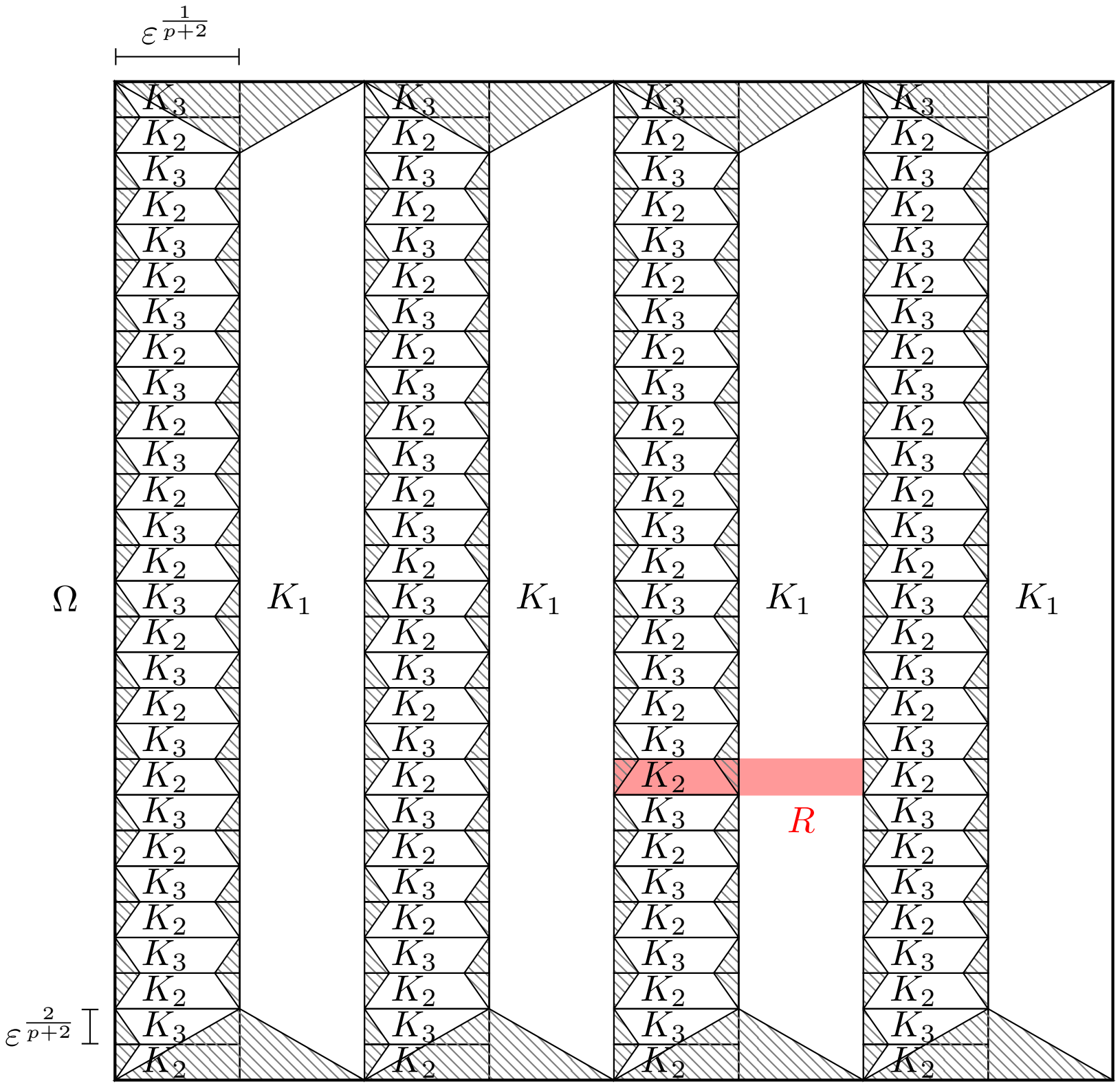

Let us now consider the second order laminate $u^{(\varepsilon,p)}$ which is introduced in Figure \ref{fig-opt-fct}.
It is  well-known  that this function satisfies $E_\varepsilon^{(p)}\left(u^{(\varepsilon,p)},\Omega\right)\sim \varepsilon^{\frac{p}{p+2}}$  in the case $p=1$, see e.g.\ \cite{C99,Lorent09,Lorent01}.   Here, we stress that the latter visualization does not correspond to an optimal construction for $p > 1$ (see instead the branching constructions from Section \ref{sec:upper}). However, these length scales are locally present in optimal branching constructions as pointed out in Figure~\ref{fig:branchingsecondorder} in Section~\ref{sec:upper}.
 Based on this observation, let us  demonstrate the procedure behind the proof of Theorem \ref{thm-lower-bound} by showing that 
$$
E_\varepsilon^{(p)}\left(u^{(\varepsilon,p)},\Omega\right)\gtrsim  \varepsilon^{\frac{p}{p+2}}
$$
holds true for every $p\ge 1$. 

In order to obtain the lower bound, we follow the strategy of \cite{Lorent01}: In the setting highlighted in the upper bound (laminate) construction, we consider the rectangle $R$ which is highlighted in red in Figure \ref{fig-opt-fct} and choose $x_0,x_1,y_0,y_1$ such that $R=[x_0,x_1]\times [y_0,y_1]$ holds true. 

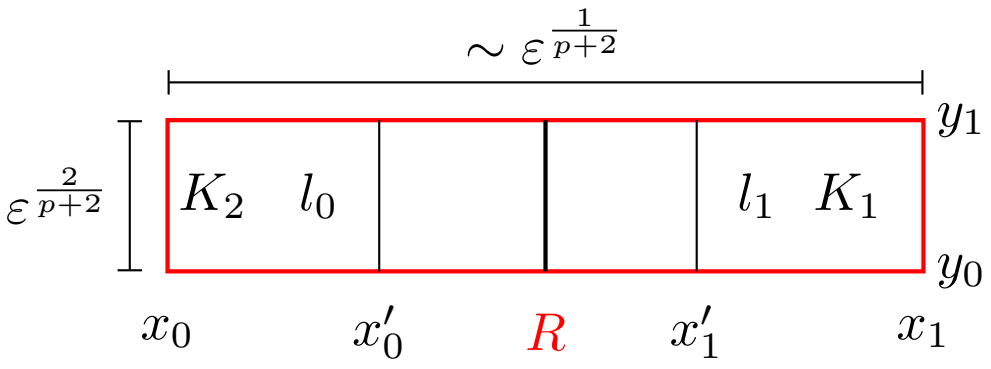
\begin{figure}[t]
\begin{tikzpicture}
\draw[red, thick] (0,0) rectangle (5,1);
\draw[thick] (2.5,0) -- (2.5,1);
\draw (1.4,0) -- (1.4,1);
\draw (3.5,0) -- (3.5,1);

\node at (.3, .5) {$K_2$};
\node at (4.5, .5) {$K_1$};
\node at (1.4, -.4) {$x_0'$};
\node at (1, .5) {$l_0$};
\node at (3.5, -.4) {$x_1'$};
\node at (3.9, .5) {$l_1$};
\node at (5.25, 0) {$y_0$};
\node at (5.25, 1) {$y_1$};
\node at (0, -.4) {$x_0$};
\node at (5, -.4) {$x_1$};
\node[text=red] at (2.5,-.4) {$R$};

\draw[|-|] (-0.25, 0) -- (-0.25, 1) node[midway, left] {$\varepsilon^{\frac{2}{p+2}}$};
\draw[|-|] (0, 1.25) -- (5, 1.25) node[midway, above] {$\sim\varepsilon^{\frac{1}{p+2}}$};
\end{tikzpicture}
\caption{This figure shows an enlarged version of the rectangle $R$ which was highlighted in Figure \ref{fig-opt-fct} as well as the choice of the lines $l_0$ and $l_1$.}
\label{fig-rect-R}
\end{figure}

Furthermore we introduce the rectangles $R_1:=\{x\in R\,;\, \nabla u^{(\varepsilon,p)}(x)=K_1\}$ and $R_0:=R\backslash R_1$. Then we consider an arbitrary vertical line $l_1=\{(x_1',y)\, ; \, y\in [y_0,y_1]\}$ in $R_1$, i.e., $\frac{ x_0+x_1}{2}<x_1'<x_1$. Similarly we choose a vertical line $l_0=\{(x_0',y)\,;\, y\in [y_0,y_1]\}$ which is contained in the set $\{x\in R\,;\, \nabla u^{(\varepsilon,p)}(x)=K_2\}\subsetneq R_0$. The choice of these lines is illustrated in Figure \ref{fig-rect-R}.

Then we know that $\nabla u^{(\varepsilon,p)}(x_1',y)\equiv K_1=\diag(1,0)$ holds true for every $y\in [y_0,y_1]$ which yields $\partial_2 u^{(\varepsilon,p)}_2=0$ on $l_1$ by the choice of $l_1$. Hence, we conclude that there exists some $c_1\in \R$ such that
\begin{equation}
u^{(\varepsilon,p)}_2(x_1',y)=c_1\quad \forall y\in [y_0,y_1] \label{eq-intr-main-ideas-u2-l1}
\end{equation}
holds true. Similarly, we can deduce $\nabla u^{(\varepsilon,p)}(x_0',y)\equiv K_2= \diag(-1,-1)$ which implies $\partial_2 u^{(\varepsilon,p)}_2= -1$ on $l_0$ and hence the existence of some $c_2\in \R$ for which
\begin{equation}
u^{(\varepsilon,p)}_2(x_0',y)= -y+c_2\quad \forall y\in [y_0,y_1]\, \label{eq-intr-main-ideas-u2-l0}
\end{equation}
holds true. From \eqref{eq-intr-main-ideas-u2-l1} and \eqref{eq-intr-main-ideas-u2-l0} we conclude the existence of an interval $I\subset [y_0,y_1]$ which satisfies the following two properties
\begin{equation}
|I|\gtrsim \varepsilon^{\frac{2}{p+2}} \label{eq-intr-main-ideas-prop-I-1}
\end{equation}
and 
\begin{equation}
\left|u^{(\varepsilon,p)}_2(x_1',y)-u^{(\varepsilon,p)}_2(x_0',y)\right|\gtrsim \varepsilon^{\frac{2}{p+2}}\,. \label{eq-intr-main-ideas-prop-I-2}
\end{equation}
With the help of such an interval $I$ we can now derive a lower bound for $E_\varepsilon^{(p)}\left(u^{(\varepsilon,p)},R\right)$:
\begin{align*}
 \varepsilon^{\frac{4}{p+2}} &\stackrel{\eqref{eq-intr-main-ideas-prop-I-1},\eqref{eq-intr-main-ideas-prop-I-2}}{\lesssim} \int_{I} \vert u^{(\varepsilon,p)}_2(x_0',y)-u^{(\varepsilon,p)}_2(x_1',y) \vert \, dy \lesssim \int_{I} \left\vert \int_{x_0'}^{x_1'} \partial_1u^{(\varepsilon,p)}_2(x,y)\, dx \right\vert \, dy \\
&\lesssim \int_{R} \dist(\nabla u^{(\varepsilon,p)},\mathscr{K})  \lesssim \left(\varepsilon^{\frac{3}{p+2}}\right)^{\frac{p-1}{p}}\left(\int_{R} \dist^p(\nabla u^{(\varepsilon,p)}, \mathscr{K})\right)^{1/p}\,.
\end{align*}
From this we conclude
$$
E_\varepsilon^{(p)}\left(u^{(\varepsilon,p)},R\right)\gtrsim \varepsilon^{ \frac{p+3}{p+2}}\,.
$$
Since the dimensions of the rectangle $R$ are given as $\varepsilon^{\frac{1}{p+2}}\times \varepsilon^{\frac{2}{p+2}}$ there are $\sim \varepsilon^{-\frac{3}{p+2}}$ many rectangles on which $u^{(\varepsilon,p)}$ behaves analogously as on $R$. Therefore, on each of these rectangles the energy of $u^{(\varepsilon,p)}$ is bounded from below by $\varepsilon^{ \frac{p+3}{p+2}}$. Hence, we conclude
$$
E_\varepsilon^{(p)}\left(u^{(\varepsilon,p)},\Omega\right)\gtrsim \varepsilon^{-\frac{3}{p+2}}\cdot \varepsilon^{ \frac{p+3}{p+2}}=\varepsilon^{\frac{p}{p+2}}
$$
which shows the lower bound for the function $u^{(\varepsilon,p)}$. 

Adapting the strategy of \cite{Lorent01}, now the actual proof of Theorem \ref{thm-lower-bound} proceeds as follows: we show that for an arbitrary function $u\in \mathcal{A}^{(p)}$ with sufficiently small energy we can find enough rectangles of dimensions $\varepsilon^{\frac{1}{p+2}}\times \varepsilon^{\frac{2}{p+2}}$ in which the aforementioned arguments that we used in $R$ work (cf. Lemma \ref{lem-rect-gr-en-x0-x0'}).

To this end, we divide $\Omega$ into squares of side length $\varepsilon$. Then we approximate $u$ on each of these squares by an affine function with the help of Poincar\'e's inequality. Additionally we divide $\Omega$ into vertical stripes which correspond to the ``outer laminate structures'' and we divide each of these vertical stripes into ``minirows'' of height $\varepsilon$ (cf. Figure \ref{fig-blocks-minirows}). Then with the help of the boundary values we conclude that in many of these minirows the averaged gradient of $u$ must oscillate horizontally between $K_1$ and $K_2$ or $K_3$ (cf. Lemma \ref{lem-pki-mki-rki}). After this we can recover from each of these minirows a rectangle of dimensions $\varepsilon^{\frac{1}{p+2}}\times \varepsilon^{\frac{2}{p+2}}$ on which the oscillation property of the gradient in the horizontal direction is still true. This allows us to finally conclude the desired lower bound (cf. Lemma \ref{lem-rect-gr-en-x0-x0'} and Corollary \ref{cor:energyPsiik}).

\subsection{Formulation of the setting on a square lattice}
After the heuristic discussion from the previous section, we now begin the rigorous lower bound proof by adapting the ideas from \cite{Lorent01} to the case of general $p\geq 1$ in the continuum setting.

Let us begin by describing the set-up. We define squares of length $\varepsilon$ in $\Omega$ which are denoted by 
\begin{equation} \label{eq:definitionsquares}
S_{i,j}:=[(j-1)\varepsilon,j\varepsilon)\times[(i-1)\varepsilon,i\varepsilon)\, \quad \text{for } i,j \in \{1,\dots, \lfloor\varepsilon^{-1} \rfloor \},
\end{equation}
where  $\mathcal{S} = \{S_{i,j}\}_{i,j \in \{1,\dots, \lfloor\varepsilon^{-1} \rfloor \}}$  is the collection of these squares. 

Given $u\in\mathcal{A}^{(p)}$, we now define a piecewise affine approximation $\bar u \colon \Omega \to \R^2$ as follows.
For $S\in \mathcal{S}$, the averages of $\nabla u$ and $u$ on $S$ are defined by
\begin{equation}
A_{S}:=\fint_{S}\nabla u(x) dx, \label{eq-As-def}
\end{equation}
and
\begin{equation}
a_S:=\fint_{S} u(x) dx\,. \label{eq-as-def}
\end{equation}
Let $x_{S}$ denote the midpoint of $S\in \mathcal{S}$. 
With this notation fixed, we now define the approximation on each of the squares $S\in \mathcal{S}$ as follows
\begin{equation}
\bar{u}_S(x):=A_{S} (x-x_{S})+a_{S}\,. \label{eq-def-ubar}
\end{equation}
Furthermore, we define $\bar{u}: \bigcup \mathcal{S} \to \R^2$ by  setting
\begin{equation}\label{def:affine}
\bar{u}(x):=\bar{u}_S(x)\quad \mbox{if $x\in S$},
\end{equation}
 where we used the notation $\bigcup\mathcal{S}:=\bigcup_{S\in \mathcal{S}} S$.  Note that for this approximation $\bar{u}$  may jump across  the edges of the squares in $\mathcal{S}$. 
The amplitude of the jump, however, is controlled in terms of surface energy.
The following lemma will be crucial to compare $\bar{u}$ and $D\bar{u}$ on  two  touching squares  and furthermore it shows why it is helpful to consider the approximation $\bar{u}$.

\begin{lemma} \label{lem-comp-poincare}
Let $S$ and $S'$ be two touching squares in $\mathcal{S}$ and let $\Gamma=\partial S\cap \partial S'$ be the edge along which these squares touch each other.
Then the following three inequalities are true for some constant $C>1$ which is independent of $\varepsilon$, $p$ and $u\in \mathcal{A}^{(p)}$.
\begin{eqnarray}
 \int_{S} \dist(\nabla \bar{u},\mathscr{K})& \le&  C E_{\varepsilon,surf}(u,S)+\varepsilon^{2-\frac{2}{p}}\left(E_{el}^{(p)}(u,S)\right)^{1/p}\label{eq:comp-discr-en-cont-en}, \\
|A_S-A_{S'}|&\le& C  \varepsilon^{-2}E_{\varepsilon, surf}(u,S\cup S'), \label{eq:averagecontrol}\\
\|\bar{u}_S-\bar{u}_{S'}\|_{L^\infty(\Gamma)}&\le& C   \varepsilon^{-1} E_{\varepsilon, surf}(u,S\cup S')\,. \label{eq:jumpcontrol}
\end{eqnarray}
\end{lemma}

\begin{figure}[t]
\begin{tikzpicture}[scale=2]
    \def\cols{5} 
    \def\rows{20} 
    \def\w{.8}  %
    \def\h{0.2}  %

\foreach \k in {0,1,...,19} {
	\foreach \i in {0,1,...,19}{   	
    	\draw[gray] (\i*\h,\k*\h) rectangle (\i*\h+\h,\k*\h+\h);
	   }   
   }

    \foreach \i in {2} {
        \foreach \j in {0,...,19} {
           \filldraw[red, opacity=.05] (\w*\i, \h*10) rectangle (\w*\i+\w, \h*11); 
            \coordinate (BL) at (\i*\w, \j*\h);           %
            \coordinate (BR) at (\i*\w + \w, \j*\h);      %
            \coordinate (TL) at (\i*\w, \j*\h + \h);      %
            \coordinate (TR) at (\i*\w + \w, \j*\h + \h); %
            \coordinate (M)  at (\i*\w + 0.5*\w, \j*\h + 0.5*\h); %
            \coordinate (BM) at (\i*\w + 0.5*\w, \j*\h);  %
            \coordinate (TM) at (\i*\w + 0.5*\w, \j*\h + \h); %
            \coordinate (LM) at (\i*\w, \j*\h + 0.5*\h);  %
            \coordinate (RM) at (\i*\w + \w, \j*\h + 0.5*\h); %

            \filldraw[gray, opacity=.3] (BL) rectangle (TR);

    \node at (\w*\i-0.16, \h*10+.4*\h) {$R_{k,i}$};

    \node at (\w*\i+0.5*\w, -.1) { $B_i$};

        }

    }

    \draw[black, thick] (0,0) rectangle (\cols*\w, \rows*\h);

    \draw[|-|] (2*\w, \rows*\h + 0.1) -- (2*\w+\w, \rows*\h + 0.1) node[midway, above] {$n_0\cdot \varepsilon$};
    \draw[|-|] (2*\w-0.1, \h) -- (2*\w-0.1, 2*\h) node[midway, left] {$\varepsilon$};

\end{tikzpicture}
\caption{Subdivision of $\Omega$ into blocks and rows as defined in \eqref{eq-def-n0-N}--\eqref{eq:minirows}.} 
\label{fig-blocks-minirows}
\end{figure}
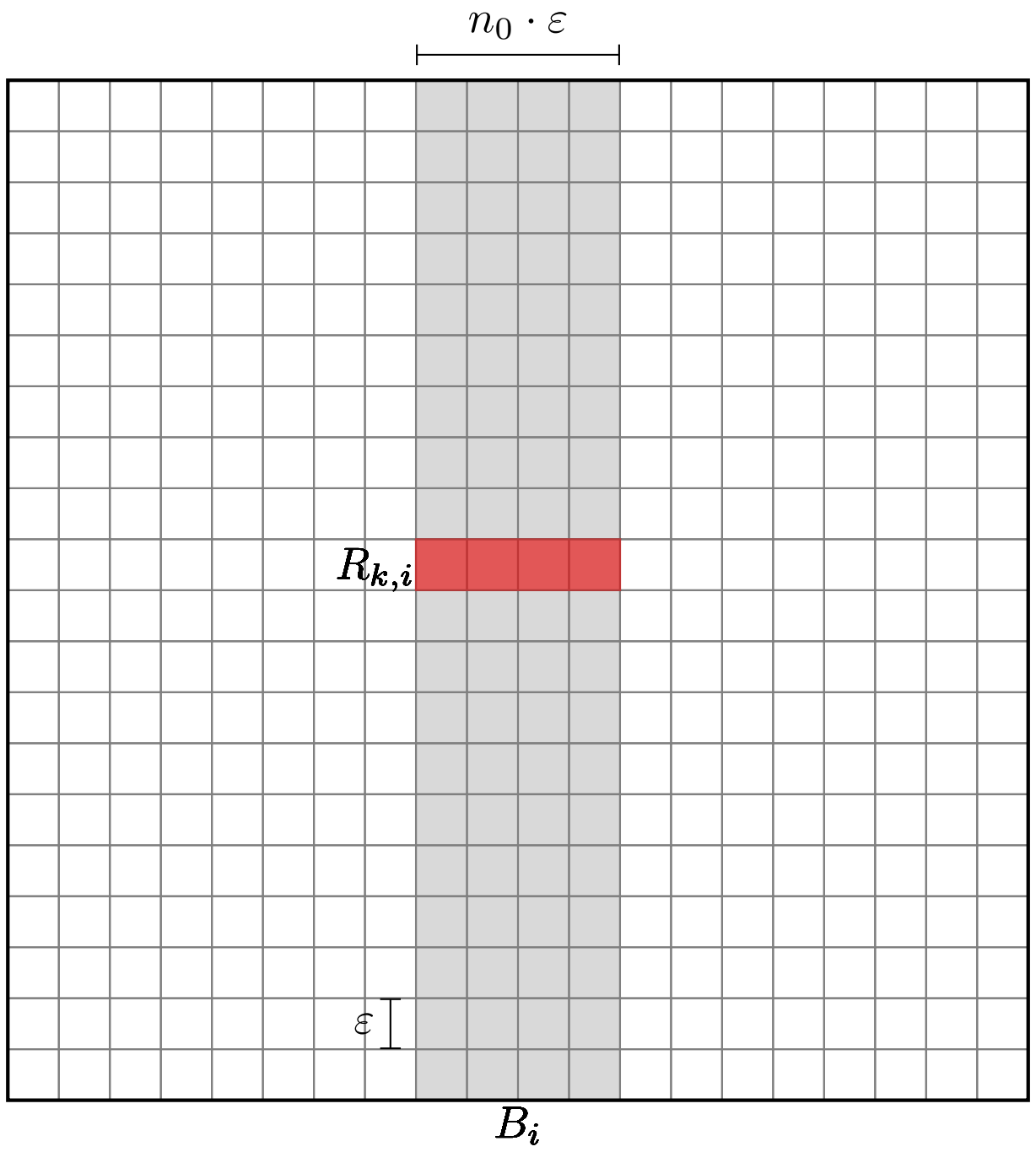

\begin{proof}
 In order to prove the first estimate we note that for any $K\in \mathscr{K}$ we deduce 
$$
\dist(A_S,\mathscr{K})\le |A_S- K|\le |A_S-\nabla u(x)|+|\nabla u(x)-K|\,.
$$
If we choose $K$ such that $|\nabla u(x)-K|=\dist(\nabla u(x),\mathscr{K})$ we see that $\dist(A_S,\mathscr{K})\le \dist(\nabla u(x),\mathscr{K})+|A_S-\nabla u(x)|$.
Therefore by Poincar\'e's inequality we conclude
\begin{eqnarray*}
\int_{S} \dist(\nabla \bar{u},\mathscr{K})&\le& \int_{S} |\nabla u-\nabla \bar{u}|+\int_{S} \dist(\nabla u,\mathscr{K})\\
&\le& C E_{\varepsilon,surf}(u,S)+\varepsilon^{2-\frac{2}{p}}\left(E_{el}^{(p)}(u,S)\right)^{1/p}\,.
\end{eqnarray*} 
 In order to prove \eqref{eq:averagecontrol} let $A:=\fint_{S\cup S'}\nabla u$. Then by the  triangle inequality, and  Poincar\'e's inequality
\begin{eqnarray*}
|A_S-A_{S'}|&\le& |A_S-A|+|A_{S'}-A|\\
&=&\left|\fint_{S}(\nabla u-A)\right|+\left|\fint_{S'}(\nabla u-A)\right|\\
&\le&\fint_{S}|\nabla u-A|+\fint_{S'}|\nabla u-A|\\
&=&\frac{1}{\varepsilon^2}\int_{S\cup S'}|\nabla u-A|\\
&\leq&  C  \varepsilon^{-1} |D^2 u|(S\cup S').
\end{eqnarray*}
This shows \eqref{eq:averagecontrol}.

Furthermore we can deduce \eqref{eq:jumpcontrol} from Poincar\'e's inequality as well. The argument is slightly more involved since we make a detour by first deriving an estimate for the $L^1$-norm of $\bar{u}_S-\bar{u}_{S'}$ and then, using the fact that both $\bar{u}_S$ and $\bar{u}_{S'}$ are affine, derive a bound for the $L^\infty$-norm by the $L^1$-norm up to a constant.
 Note that the triangle inequality yields
\begin{equation}
\int_\Gamma |\bar{u}_S-\bar{u}_{S'}|\le \int_\Gamma |\bar{u}_S-u|+\int_\Gamma |\bar{u}_{S'}-u|\le \underbrace{\int_{\partial S} |\bar{u}_S-u|}_{:=I}+\underbrace{\int_{\partial S'} |\bar{u}_{S'}-u|}_{:= J}\,. \label{eq-bew-comp-lem-L1}
\end{equation}
Since both  $\bar u_S$  and $u$ are $W^{1,1}(S,\R^2)$ functions, the trace theorem and Poincar\'e's inequality imply:
\begin{eqnarray*}
I&\lesssim& \frac{1}{\varepsilon} \int_{S}|u-\bar{u}_S|+\int_S|\nabla u-\underbrace{\nabla \bar{u}_S}_{=A_S}|\\
&\lesssim&\frac{1}{\varepsilon} \int_{S}|u(x)-A_Sx-(a_S-A_Sx_S)|\, dx+\varepsilon |D^2 u|(S)\\
&\stackrel{(*)}{\lesssim}&\int_{S}|\nabla u-A_S|+\varepsilon |D^2 u|(S)\\
&\lesssim& \varepsilon |D^2 u|(S)\,.
\end{eqnarray*} 
Here ($\ast$) follows by Poincar\'e's inequality and the fact that $\fint_{S}(u(x)-A_Sx)\, dx=a_S-A_S x_S$.
 Similarly  we obtain 
$$
J\lesssim \varepsilon |D^2u|(S')\,.
$$
 
Plugging the estimates for $I$ and $J$ into \eqref{eq-bew-comp-lem-L1} yields:
\begin{equation}
\int_\Gamma |\bar{u}_S-\bar{u}_{S'}|\lesssim \varepsilon |D^2 u|(S\cup S')\,. \label{eq-bew-comp-lem-absch-l1-gamma-surf}
\end{equation}

To finish the proof of the lemma we now only need to estimate $\|\bar{u}_S-\bar{u}_{S'}\|_{L^{\infty}(\Gamma)}$ by $\|\bar{u}_S-\bar{u}_{S'}\|_{L^{1}(\Gamma)}$.

In order to do this let us assume that $\Gamma=[x,x+\varepsilon e_i]$, where $i=1$ if $\Gamma$ is horizontal and $i=2$ if $\Gamma$ is vertical. Now let $f_\varepsilon:x+te_i\in \Gamma\mapsto tv+w\in \R^2$ be some given affine function on $\Gamma$. Then we define $f:t\in[0,1]\mapsto f_\varepsilon(x+t\varepsilon e_i)=\varepsilon tv+ w$ which in turn is an affine function on $[0,1]$. Since both $\left(\Aff([0,1],\R^2), \|\cdot\|_{L^{\infty}([0,1])} \right)$ and $\left(\Aff([0,1],\R^2), \|\cdot\|_{L^1([0,1])} \right)$ are finite dimensional normed vector spaces there exists some $c>0$ (independent of $\varepsilon$ and $f$) such that
\begin{equation}
\|f\|_{L^{\infty}([0,1])}\le c \|f\|_{L^1([0,1])} \label{eq-bew-comp-lem-comp-norms}
\end{equation} 
holds. But by the definition of $f$ we find 
\begin{eqnarray*}
\|f\|_{L^{\infty}([0,1])}&=&\|f_\varepsilon\|_{L^{\infty}(\Gamma)} , \\
\int_0^1 |f(t)|\, dt&=&\int_0^1 |f_\varepsilon(x+\varepsilon t e_i)|\, dt=\int_\Gamma \varepsilon^{-1}|f_\varepsilon(y)|\, dy=\varepsilon^{-1}\|f_\varepsilon\|_{L^1(\Gamma)}.
\end{eqnarray*}
By plugging these two equations into \eqref{eq-bew-comp-lem-comp-norms} we get
\begin{equation}
\|f_\varepsilon\|_{L^{\infty}(\Gamma)}\le c \varepsilon^{-1} \|f_\varepsilon\|_{L^1(\Gamma)}\,. \label{eq-bew-comp-lem-vomp-norms-gamma}
\end{equation}
Since $\bar{u}_S-\bar{u}_{S'}$ is affine on $\Gamma$, \eqref{eq-bew-comp-lem-absch-l1-gamma-surf} together with \eqref{eq-bew-comp-lem-vomp-norms-gamma} yield
$$
\|\bar{u}_S-\bar{u}_{S'}\|_{L^\infty(\Gamma)}\lesssim  |D^2u|(S\cup S'),
$$ 
which finishes the proof.
\end{proof}
 In what follows, following \cite{Lorent01}, we  introduce further subsets of $\Omega$,  see Figure~\ref{fig-blocks-minirows}. 
To this end, let
\begin{equation}
N:=\left\lfloor \varepsilon^{-1}\right\rfloor \quad  \mbox{and} \quad  n_0:=\left\lfloor N  \nu_1  \right\rfloor\label{eq-def-n0-N}
\end{equation}
 where $\nu_1$ denotes a constant which will be chosen later. 
 Recalling the definition of the squares $S_{i,j}$ in \eqref{eq:definitionsquares},  we define blocks of touching columns that all have the width $n_0\cdot \varepsilon   \sim \nu_1$ by:
\begin{equation}
B_k:=\bigcup_{\substack{i\in\{1,{\dots}, N\}\\\, j\in \{(k-1)n_0  + 1  ,{\dots}, kn_0\}}}S_{i,j}\quad \mbox{for } k=1,2,\dots, \left\lfloor \frac{N}{n_0}\right\rfloor\,. \label{eq-def-blocks}
\end{equation}
 Notice that the first subindex $i$ in $S_{i,j}$ reflects the vertical position of the square, while $j$ indicates the horizontal position of the square. 
Then we subdivide each of these blocks into the rows given by the squares in $\mathcal{S}$, i.e.,  for $i \in \{ 1,2,\dots, \left\lfloor \frac{N}{n_0}\right\rfloor \}$ and $k\in\{1,{\dots}, N\} $ we set 
\begin{equation}\label{eq:minirows}
\mathcal{R}_{k,i}:=\{S_{k,j}\,;\, j\in \{(i-1)n_0  + 1  ,{\dots},in_0\}\}\quad \mbox{and}\quad R_{k,i}:=\bigcup \mathcal{R}_{k,i}\,.
\end{equation}
So $R_{k,i}$ denotes the $k$-th minirow in the $i$-th block $B_i$ and $\mathcal{R}_{k,i}$ denotes the collection of the squares $R_{k,i}$. Figure~\ref{fig-blocks-minirows} visualizes the definitions in \eqref{eq-def-blocks} and \eqref{eq:minirows}.

Furthermore let us introduce an auxiliary function:
\begin{equation}
\sigma:x\in [0, N\varepsilon]\mapsto \sup_{ t\in[0,N\varepsilon]} |u_1(x,t)|\,.
\end{equation}
Because $u_1$ is absolutely continuous on almost every vertical line (up to changing it on a set of measure 0) we deduce that $\sigma$ is finite almost everywhere.
  
Additionally we denote by 
\begin{align}\label{def:orthogonalprojection}
    \Pi_i:(x_1,x_2)\in \R^2\mapsto x_i
\end{align}
the orthogonal projection onto the $e_i$-axis.

\subsection{ Localization on vertical blocks with a width of $\nu_1$}\label{sec:locverticalblock}

With this notation we can now state the next lemma which shows that on most of the blocks  $\sigma$  cannot get too big.

\begin{lemma}\label{lem-phi1}
Let 
\begin{equation}
\Phi_1:=\left\{ k\in \left\{1,\dots, \left\lfloor \frac{N}{n_0}\right\rfloor\right\}\,;\,  E_\varepsilon^{(p)}(u,B_k)\le 11^p \nu_1 E_\varepsilon^{(p)}(u,\Omega)     \right\}.
\end{equation}
Then  for $\nu_1 \in (0, \frac{1}{110})$ it holds that
$$
\# \Phi_1 \ge \frac{9}{10} \nu_1^{-1}.
$$ 
 Furthermore for any $k\in \Phi_1$ we get 
\begin{equation}
\int_{\Pi_1(B_k)}\sigma(x)\, dx<  11 \nu_1 E_\varepsilon^{(p)}(u,\Omega)^{\frac{1}{p}}  \,. \label{eq-L1bound-sigma}
\end{equation}

\end{lemma}
\begin{proof}
 
For any $k\notin \Phi_1$ it follows $E_\varepsilon^{(p)}(u,B_k)> 11^p \nu_1 E_\varepsilon^{(p)}(u,\Omega)$.  Therefore the  pairwise disjointness of $B_k$  implies

$$
\# \left( \left\{1,\dots, \left\lfloor \frac{N}{n_0}\right\rfloor\right\}\backslash \Phi_1\right)\cdot  11^p \nu_1 E_\varepsilon^{(p)}(u,\Omega) \le \sum_{k\in \left\{1,\dots, \left\lfloor \frac{N}{n_0}\right\rfloor\right\}\backslash \Phi_1} E_\varepsilon^{(p)}(u,B_k)  \le E_\varepsilon^{(p)}(u,\Omega) ,
$$

which  together with $p \geq 1 $ yields that 
\begin{equation}
\# \left( \left\{1,\dots, \left\lfloor \frac{N}{n_0}\right\rfloor\right\}\backslash \Phi_1\right)\le \frac{1}{11^p}   \nu_1^{-1}  \le \frac{1}{11}  \nu_1^{-1}  \,. \label{eq-bew-lem-rw-card}
\end{equation}
But by \eqref{eq-def-n0-N} it follows that  $\left\lfloor \frac{N}{n_0}\right\rfloor\ge \left\lfloor \nu_1^{-1} \right\rfloor\ge \nu_1^{-1} -1\ge \frac{109}{110} \nu_1^{-1}$ holds for $\nu_1< \frac{1}{110}$.  Because of this bound, the first part of the lemma follows from \eqref{eq-bew-lem-rw-card} and the estimate
$$
\# \Phi_1=\left\lfloor \frac{N}{n_0}\right\rfloor-\# \left( \left\{1,\dots, \left\lfloor \frac{N}{n_0}\right\rfloor\right\}\backslash \Phi_1\right) \ge \frac{9}{10}  \nu_1^{-1}  \,.
$$

In order to show the second estimate of the lemma, let $k\in \Phi_1$ be arbitrary. Then for a.e.  $t\in \Pi_1(B_k)$ we can find some $ z_t\in [0,N\varepsilon]$ such that $|u_1(t,z_t)|=\sigma(t)$ holds. Thus, the fundamental theorem of calculus and $u=0$ on  $[0,1] \times \{0 \}$  lead to
\begin{eqnarray*}
\sigma(t)&=&|u_1(t,z_t)|=\left|\int_{0}^{z_t}\partial_2 u_1(t,s)\, ds\right|\le \int_{0}^{ N\varepsilon}|\partial_2 u_1(t,s)|\, ds\\
&\stackrel{(*)}{\le}& \int_0^{ N\varepsilon} \dist(Du(t,s),\mathscr{K})\, ds\le \left(\int_0^{ N\varepsilon} \dist^p(Du(t,s),\mathscr{K})\, ds\right)^{1/p}\,,
\end{eqnarray*}
where the estimate ($\ast$) immediately follows from the fact that $\mathscr{K}\subset \R^{2\times 2}_{diag}$.

Therefore Hölder's inequality and Fubini's theorem imply that
\begin{eqnarray*}
\int_{\Pi_1(B_k)}\sigma(x)\, dx&\le& \int_{\Pi_1(B_k)}\left(\int_0^{ N\varepsilon} \dist^p(Du(x,s),\mathscr{K})\, ds\right)^{1/p}\, dx\\
&\le& \underbrace{|\Pi_1(B_k)|^{1-\frac{1}{p}}}_{=(n_0 \cdot \varepsilon)^{1-\frac{1}{p}}} \cdot \left( \int_{\Pi_1(B_k)}\int_0^{ N\varepsilon} \dist^p(Du(x,s),\mathscr{K})\, ds\, dx \right)^{1/p}\\
&=& (n_0\cdot \varepsilon)^{1-\frac{1}{p}}\left(\int_{B_k} \dist^p(Du,\mathscr{K})\, dx\right)^{1/p}\\
&\le& (n_0\cdot \varepsilon)^{1-\frac{1}{p}} \left(E_\varepsilon^{(p)}(u,B_k)\right)^{1/p}\\
& \stackrel{(*)}{\le}& \nu_1^{1-\frac{1}{p}} \left(11^p\nu_1 E_\varepsilon^{(p)}(u,\Omega)\right)^{1/p}\\
&\le& 11 \nu_1  E_\varepsilon^{(p)}(u,\Omega)^{1/p}\,.
\end{eqnarray*}
 Here the estimate ($\ast$) followed from $n_0\varepsilon\le \nu_1$ and $k\in \Phi_1$.

\end{proof}

\subsection{ Localization on horizontal minirows with a height of $\varepsilon$}

Now we localize the energy on the earlier introduced horizontal minirows.
While in Subsection~\ref{sec:locverticalblock}
 it was shown that the $L^1$-norm of $ \sup_{t \in [0,1]} \vert u_1 (\cdot,t) \vert $ cannot become too large on most of the vertical blocks, our next goal is to localize the energy on minirows of height $\varepsilon$.
The main result of this section is to show that the $L^\infty$-norm of  $ \vert \bar u_1 \vert$  
 is controlled on the minirows, see Lemma~\ref{lem-seri-Linfty} below.

\begin{lemma}\label{lem-seri}
 Given $i \in  \Phi_1$,  let us denote by
$$
\SER_i:=\left\{ k\in  \{1,\dots, N\}\,;\, E_\varepsilon^{(p)}(u,R_{k,i})< 10 \varepsilon E_\varepsilon^{(p)}(u, B_i) \right\}
$$
the set of indices of minirows in $B_i$ for which the energy of $u$ is small enough. 

Then 
$$
\# \SER_i\ge  \frac{17}{20}\varepsilon^{-1}
$$
follows for $\varepsilon\le \frac{1}{20}$.
Further, for $k\in \SER_i$ it holds that
\begin{align}
\dist(A_S,\K)&\le 20 C\varepsilon^{-1}E_\varepsilon^{(p)}(u,\Omega)\quad \mbox{for every $S\in \mathcal{R}_{k,i}$.} \label{eq:smalllipconst}
\end{align}
\end{lemma}
The previous lemma shows how far the average $A_S$ of the gradient of $u$ can be away from the wells $\K$.
Before proceeding with the proof of this lemma, let us recall that an $\varepsilon$-scaling always serves as a lower bound for the energy as shown in the following remark.
\begin{remark}\label{rem:epsilonlowerbound}
Note that Poincaré's inequality and $\int_\Omega \nabla u = 0$ (due to $u = 0$ on $\partial \Omega$) imply that
\begin{align*}
    E_\varepsilon^{(p)}(u,\Omega) \geq \int_\Omega \dist^p (\nabla u,\mathscr{K} )  + \frac{\varepsilon}{C} \int_\Omega \vert \nabla u \vert .
\end{align*}
 Setting $Z:= \{ \dist(\nabla u , \K ) < \frac{1}{11} \}$, we have
\begin{align*}
       \int_\Omega \dist^p (\nabla u,\mathscr{K} )  + \frac{\varepsilon}{C} \int_\Omega \vert \nabla u \vert \geq \vert \Omega \setminus Z \vert \frac{1}{11^p} + \frac{\varepsilon}{C} \vert Z \vert \frac{10}{11} \geq \frac{10\varepsilon}{11C}
\end{align*}
for $\varepsilon < \frac{11^{1-p}}{10}$ as $\vert \Omega \vert = 1$. 
Note that  the constant $C$ is chosen to be the same constant as in Lemma \ref{lem-comp-poincare}. 
\end{remark}

\begin{proof}[Proof of Lemma~\ref{lem-seri}]
The definition of $\SER_i$ provides
$$
\#( \{1,\dots,N\}\backslash \SER_i)\cdot 10 \varepsilon E_\varepsilon^{(p)}(u, B_i) \le \sum_{k\in \#( \{1,\dots,N\}\backslash \SER_i)} E_\varepsilon^{(p)}(u,R_{k,i})\le E_\varepsilon^{(p)}(u, B_i). 
$$
This shows $\#(\{1,\dots, N\}\backslash \SER_i)\le \frac{1}{10} \varepsilon^{-1}$. Therefore  $ N\ge \varepsilon^{-1}-1$ implies

$$
\# (\SER_i)= N- \#(\{1,\dots, N\}\backslash \SER_i)\ge  \frac{17}{20}\varepsilon^{-1}
$$
for $\varepsilon\le \frac{1}{20}$.   Let us show
 \eqref{eq:smalllipconst}. For each $S\in \mathcal{R}_{k,i}$ we get
\begin{eqnarray*}
\dist(A_S,\K)&=&\varepsilon^{-2}\int_S\dist(A_S,\K)\\
&\stackrel{\eqref{eq:comp-discr-en-cont-en}}{\le}& C\varepsilon^{-2} E_\varepsilon^{(p)}(u,S)+\varepsilon^{-\frac{2}{p}}\left(E_\varepsilon^{(p)}(u,S)\right)^{1/p}\\
&\le & C \varepsilon^{-2} E_\varepsilon^{(p)}(u,R_{k,i})+\varepsilon^{-\frac{2}{p}}\left(E_\varepsilon^{(p)}(u,R_{k,i})\right)^{1/p}\\
&\stackrel{i\in \Phi_1,k\in \SER_i}{\le}& C\varepsilon^{-2}\cdot 10 \varepsilon E_\varepsilon^{(p)}(u, B_i)+\varepsilon^{-2/p}\left(10 \varepsilon E_\varepsilon^{(p)}(u, B_i) \right)^{1/p}\\
&\le&10C\varepsilon^{-1}E_\varepsilon^{(p)}(u, \Omega)+\left(10 \varepsilon^{-1} E_\varepsilon^{(p)}(u, \Omega) \right)^{1/p}\\
&\stackrel{(*)}{\le}&20C\varepsilon^{-1}E_\varepsilon^{(p)}(u, \Omega)\,.
\end{eqnarray*}
The estimate ($\ast$) follows since Remark \ref{rem:epsilonlowerbound} implies $10C\varepsilon^{-1}E_\varepsilon^{(p)}(u, \Omega)\ge \frac{100}{11}>1$ which in turn entails that
$$
\left(10 \varepsilon^{-1} E_\varepsilon^{(p)}(u, \Omega) \right)^{1/p}\le \left(10 C \varepsilon^{-1} E_\varepsilon^{(p)}(u, \Omega) \right)^{1/p}\le 10 C \varepsilon^{-1} E_\varepsilon^{(p)}(u, \Omega) 
$$ 
because of $C\ge 1$.
\end{proof}
 As a preparation for the bound on $\sup_{R_{k,i}}|\bar{u}_1|$,
let us introduce the set of squares in $\mathcal{R}_{k,i}$ on which the mean of  $u_1$  is already small. 
To this end, we recall the definition of the piecewise affine (not necessarily continuous) function $\bar u$ in \eqref{eq-As-def}--\eqref{def:affine} and show the following lemma. 
\begin{lemma} \label{lem-wki}
For $i\in \Phi_1$ and $k\in\{1,\dots, N\}$ we define
\begin{equation}\label{def:wki}
\mathcal{W}_{k,i}:=\left\{S\in \mathcal{R}_{k,i}\,;\,  |\bar{u}_1(x_S)|\le 3000  E_\varepsilon^{(p)}(u,\Omega)^{\frac{1}{p}}  \right\}\,.
\end{equation}
Then for $\nu_1 \geq 500 \varepsilon$ it holds that
$$
\# \mathcal{W}_{k,i} \ge \frac{248}{250}\varepsilon^{-1} \nu_1\quad \mbox{and} \quad \# (\mathcal{R}_{k,i}\backslash \mathcal{W}_{k,i})\le \frac{1}{250} \varepsilon^{-1} \nu_1\,.
$$
\end{lemma}
\begin{proof} Let $i\in \Phi_1$ and $k\in \{1,\dots, N\}$ be given.  Then, by recalling \eqref{eq-as-def} and \eqref{eq-def-ubar}, we deduce the following estimate for every $S\notin \mathcal{W}_{k,i}$
$$
3000 E_\varepsilon^{(p)}(u,\Omega)^{\frac{1}{p}}  <  |\bar{u}_1(x_S)|=|(a_S)_1|=\left|\fint_S u_1\right|\le \fint_S |u_1|\,.
$$
Therefore we obtain from Fubini's theorem and  \eqref{eq-L1bound-sigma}  
\begin{align*}
\# (\mathcal{R}_{k,i}\backslash \mathcal{W}_{k,i})  \varepsilon^2   3000 E_\varepsilon^{(p)}(u,\Omega)^{\frac{1}{p}}   & \le \sum_{S\in \mathcal{R}_{k,i}\backslash \mathcal{W}_{k,i}} \varepsilon^2 \fint_S |u_1|\le \int_{R_{k,i}}|u_1|\le \varepsilon \int_{\Pi_1(B_i)}\sigma(t)\, dt   \\
&\stackrel{i\in \Phi_1}{\le}   \varepsilon 11 \nu_1 E_\varepsilon^{(p)}(u,\Omega)^{\frac{1}{p}}    \,.
\end{align*}
This yields that
$$
\# (\mathcal{R}_{k,i}\backslash \mathcal{W}_{k,i})\le \frac{1}{250}\varepsilon^{-1} \nu_1\,.
$$
Therefore, by \eqref{eq-def-n0-N}, $\nu_1 \geq 500 \varepsilon$, we arrive at
$$
\# \mathcal{W}_{k,i}\ge \#\mathcal{R}_{k,i}-\#(\mathcal{R}_{k,i}\backslash \mathcal{W}_{k,i})\ge  \left\lfloor  N \nu_1 \right\rfloor-\frac{1}{250}\varepsilon^{-1} \nu_1\ge\varepsilon^{-1} \nu_1 -2 - \frac{1}{250}\varepsilon^{-1} \nu_1\ge \frac{248}{250}\varepsilon^{-1} \nu_1.
$$
\end{proof}

We now show the main result of this subsection, namely, that $\bar{u}_1$  is uniformly bounded on $R_{k,i}$ for $i\in \Phi_1$ and $k\in \SER_i$.

\begin{lemma}\label{lem-seri-Linfty}
Assume that $\nu_1 \leq  125 \cdot 4000 C E_\varepsilon^{(p)}(u,\Omega)^{1/p} $, $E_\varepsilon^{(p)}(u,\Omega) \leq 1$ and $\frac{\varepsilon}{\nu_1}  \le \frac{1}{2500}$.
For all $i\in \Phi_1$ and $k\in \SER_i$ we then have
$$
\sup_{R_{k,i}}|\bar{u}_1|\le \left(  3080C +3010   \right) E_\varepsilon^{(p)}(u,\Omega)^{1/p}
$$
for $\varepsilon$ small enough.
\end{lemma} 
\begin{proof}
By the definition of $\bar{u}$ there exists an $S\in \mathcal{R}_{k,i}$ and some $z\in \overline{S}$ such that 
\begin{equation}\label{ineq:Lipschitzbound2}
 \left|(\bar{u}_S)_1(z)\right|=\sup_{R_{k,i}}|\bar{u}_1|\,.
\end{equation}
Recalling \eqref{eq:smalllipconst}, for small enough $\varepsilon$ we bound the Lipschitz constant of $\bar{u}_{S}$ as
\begin{equation}
\Lip(\bar{u}_{S})\le |A_S|\le \dist(A_S,\mathscr{K})+\max_{K\in \mathscr{K}}\{|K|\} \le   20 C \varepsilon^{-1} E_\varepsilon^{(p)}(u,\Omega) + \sqrt{2}. \label{eq-bew-char-seri-0} 
\end{equation}
In view of \eqref{ineq:Lipschitzbound2} and \eqref{eq-bew-char-seri-0}, we find for all $x\in S$ 
\begin{align}
 |\bar{u}_1(x)|\ge  \left| (\bar{u}_S)_1(z)\right| -\Lip(\bar{u}_S)|x-z|&\ge   \sup_{R_{k,i}}|\bar{u}_1|  - \left(  20 C \varepsilon^{-1} E_\varepsilon^{(p)}(u,\Omega) + \sqrt{2} \right) \sqrt{2}\varepsilon . \label{eq-bew-char-seri-1} 
\end{align}
 Recalling \eqref{def:wki},  let now $S'\in \mathcal{W}_{k,i}$ be the square in $\mathcal{W}_{k,i}$ that is closest to $S$.  If $S\in \mathcal{W}_{k,i}$, we choose $S=S'$.  Let us furthermore denote by $x_S$ and $x_{S'}$ the midpoints of $S$ and $S'$, respectively. 
Then by the definition of $\mathcal{W}_{k,i}$ we get 
\begin{equation}
 |\bar{u}_1(x_{S'}) |
\le  3000  E_\varepsilon^{(p)}(u,\Omega)^{\frac{1}{p}} . \label{eq-bew-char-seri-2}
\end{equation} 
Furthermore, analogously as in  \eqref{eq-bew-char-seri-0}, we arrive at
$$
\Lip(\bar{u}_{S'})\le   20 C \varepsilon^{-1} E_\varepsilon^{(p)}(u,\Omega) + \sqrt{2}.
$$
Therefore from \eqref{eq-bew-char-seri-2} we deduce for $x' \in S'$
\begin{equation}
 |\bar{u}_1(  x'  )|\le  |\bar{u}_1(x_{S'})|+\Lip(\bar{u}_{S'}) | x'  -x_{S'}|\le 3000  E_\varepsilon^{(p)}(u,\Omega)^{\frac{1}{p}} +\left(   20 C \varepsilon^{-1} E_\varepsilon^{(p)}(u,\Omega) + \sqrt{2} \right) \varepsilon. \label{eq-bew-char-seri-3}
\end{equation}
By the choice of $S'$ %
  not more  than $(\# (\mathcal{R}_{k,i}\backslash \mathcal{W}_{k,i})-1)$ many squares can be between $S$ and $S'$.
Thus, Lemma \ref{lem-wki} yields
\begin{equation}
|x_S-x_{S'}|\le \# (\mathcal{R}_{k,i}\backslash \mathcal{W}_{k,i}) \cdot \varepsilon \le \frac{1}{250} \nu_1. \label{eq-bew-char-seri-4}
\end{equation}
Now  consider  a horizontal line $l$ through $R_{k,i}$. Then by \eqref{eq-bew-char-seri-4} we choose $z_1\in l\cap S$ and $z_2\in l\cap S'$ such that $|z_1-z_2|<\frac{1}{250} \nu_1$ holds.
As a consequence, \eqref{eq-bew-char-seri-1} and \eqref{eq-bew-char-seri-3} imply for $\varepsilon$ small enough:
\begin{eqnarray}
 & &    \sup_{R_{k,i}}|\bar{u}_1|-3000   E_\varepsilon^{(p)}(u,\Omega)^{1/p} - \left(  20 C \varepsilon^{-1} E_\varepsilon^{(p)}(u,\Omega) + \sqrt{2} \right) (\sqrt{2} + 1)\varepsilon \nonumber\\
  &\le& |\bar{u}_1(z_1)-\bar{u}_1(z_2)|\nonumber \\
&\stackrel{(*)}{\le}&\int_{[z_1,z_2]}|\partial_1 \bar{u}_1(x)|\, dx+2C|D^2u|(R_{k,i}) \nonumber \\
&\le& \int_{[z_1,z_2]}|\partial_1 \bar{u}_1(x)|\, dx+2C \varepsilon^{-1}\cdot E_\varepsilon(u,R_{k,i})\nonumber\\
&\stackrel{k\in \SER_i}{\le}&  \int_{[z_1,z_2]}|\partial_1 \bar{u}_1(x)|\, dx+20 C  E_\varepsilon^{(p)}(u,\Omega)  . \nonumber
\end{eqnarray}
 Here $\partial_1 \bar{u}_1$ denotes the absolutely continuous part of the distributional derivative of $\bar{u}_1$ in the $e_1$ direction.  
Furthermore the estimate $(\ast)$ follows if we apply Lemma \ref{lem-comp-poincare} to estimate the jumps of $\bar{u}_1$ on all vertical edges of the squares between $S$ and $S'$.
As $\sqrt{2} + 1 \leq \frac{5}{2}$, this yields
\begin{equation*}
 \sup_{R_{k,i}}|\bar{u}_1|-3000   E_\varepsilon^{(p)}(u,\Omega)^{1/p}  -   70 C   E_\varepsilon^{(p)}(u,\Omega)    -  5\varepsilon \le \int_{[z_1,z_2]}|\partial_1 \bar{u}_1(x)|\, dx\,.
\end{equation*}
Hence we deduce 
\begin{eqnarray}
\int_{[z_1,z_2]}||\partial_1 \bar{u}_1(x)|-1|\, dx&\ge& \int_{[z_1,z_2]}|\partial_1 \bar{u}_1(x)|-1\label{eq-bew-char-seri-6}\\
&\ge&   \sup_{R_{k,i}}|\bar{u}_1|-3000   E_\varepsilon^{(p)}(u,\Omega)^{1/p}  -   70 C   E_\varepsilon^{(p)}(u,\Omega)    -  5\varepsilon -|z_1-z_2|\nonumber\\
&\ge&   \sup_{R_{k,i}}|\bar{u}_1|-3000   E_\varepsilon^{(p)}(u,\Omega)^{1/p}  -   70 C   E_\varepsilon^{(p)}(u,\Omega)    -  5\varepsilon -\frac{1}{250} \nu_1.   \nonumber  
\end{eqnarray}
Let now $K\in \mathscr{K}$ be arbitrary. Then, by definition, it follows $|K_{11}|=1$ and thus the reverse triangle inequality yields
$$
||\partial_1\bar{u}_1|-1|\le |\partial_1\bar{u}_1-K_{11}|\le |\nabla \bar{u}-K|\,.
$$
So by \eqref{eq-bew-char-seri-6} we get
\begin{eqnarray}
\int_l \dist(\nabla \bar{u},\mathscr{K})\ge    \sup_{R_{k,i}}|\bar{u}_1|-3000   E_\varepsilon^{(p)}(u,\Omega)^{1/p}  -   70 C  E_\varepsilon^{(p)}(u,\Omega)    -  5\varepsilon -\frac{1}{250} \nu_1   \,.
\end{eqnarray}
Since $l$ was an arbitrary horizontal line through $R_{k,i}$ we conclude by Fubini's theorem,  Hölder's  inequality for sums, $n_0 \leq \varepsilon^{-1} \nu_1$,  and   the fact that $k\in \SER_i$ that
\begin{eqnarray}
 & &  \varepsilon\sup_{R_{k,i}}|\bar{u}_1|-3000  \varepsilon E_\varepsilon^{(p)}(u,\Omega)^{1/p}  -   70 C \varepsilon E_\varepsilon^{(p)}(u,\Omega)    -  5 \varepsilon \nu_1 \frac{\varepsilon}{\nu_1}  -\frac{1}{250} \nu_1 \varepsilon \notag \\
  &\le& \int_{R_{k,i}} \dist(\nabla \bar{u},\mathscr{K})    \notag \\
& \stackrel{\eqref{eq:comp-discr-en-cont-en}}{\le}& \sum_{S\in \mathcal{R}_{k,i}}\left(C\varepsilon |D^2u|(S)+\varepsilon^{2-\frac{2}{p}}\left(\int_{S} \dist^p(\nabla u,\mathscr{K})\right)^{1/p}\right) \notag \\
&  \leq  &CE(u,R_{k,i})+\varepsilon^{2-\frac{2}{p}} n_0^{1-\frac{1}{p}} \underbrace{\left(\sum_{S\in \mathcal{R}_{k,i}} \int_S \dist^p(\nabla u,\mathscr{K})\right)^{1/p}}_{\le (E_\varepsilon^{(p)}(u,R_{k,i}))^{1/p}} \notag \\
&\leq &10 C\varepsilon E_\varepsilon^{(p)}(u,\Omega)+ \varepsilon \nu_1^{1-\frac{1}{p}}   10^{1/p}  E_\varepsilon^{(p)}(u,\Omega)^{1/p} .  \label{eq:similarestimatelater}
\end{eqnarray}
Using that $1 \geq E_\varepsilon^{(p)}(u,\Omega)^{1/p} \geq E_\varepsilon^{(p)}(u,\Omega)$ and $\nu_1 \geq  2500 \varepsilon$, we see that
\begin{eqnarray*}
 \sup_{R_{k,i}}|\bar{u}_1|  &\leq& (3000+80C)  E_\varepsilon^{(p)}(u,\Omega)^{1/p} +\left( \frac{1}{250} +  5\frac{\varepsilon}{\nu_1} \right)   \nu_1 + 10^{1/p}   \nu_1^{1-\frac{1}{p}} \cdot E_\varepsilon^{(p)}(u,\Omega)^{1/p}\\
& \le& (3000+80C)  E_\varepsilon^{(p)}(u,\Omega)^{1/p}+\frac{3}{500}   \nu_1 + 10^{1/p}   \nu_1^{1-\frac{1}{p}} \cdot E_\varepsilon^{(p)}(u,\Omega)^{1/p} .
\end{eqnarray*}
By the choice $  125 \cdot 4000 C E_\varepsilon^{(p)}(u,\Omega)^{1/p} \geq \nu_1$  and because $\nu_1\le 1$ holds true  we  therefore  obtain 
\begin{eqnarray*}
 \sup_{R_{k,i}}|\bar{u}_1|&\le& (3000+80C)  E_\varepsilon^{(p)}(u,\Omega)^{1/p}+\frac{3}{4}   4000C  E_\varepsilon^{(p)}(u,\Omega)^{1/p} + 10^{1/p}   E_\varepsilon^{(p)}(u,\Omega)^{1/p}\\
&\le&  (3080C +3010)  E_\varepsilon^{(p)}(u,\Omega)^{1/p} 
\end{eqnarray*}
which proves the lemma.
\end{proof}

\subsection{Quantified oscillation of $\partial_1 \bar u_1$ on horizontal minirows}\label{sec:quantifiedoscillation}
Now that the smallness of the $L^\infty$-norm of $\bar u_1$ on most of the minirows has been shown,
this information will imply that $\partial_1 \bar u_1$ needs to be close to both $1$ and $-1$ in a large number of these squares inside these minirows with almost  \emph{equal}  distribution, see Lemma~\ref{lem-pki-mki-rki} below.
To this end, we first introduce a notion of good and bad squares in $\mathcal{S}$.
Lemma~\ref{lem-good-bad-squares} quantifies the amount of bad squares (inside a minirow),
while
Lemma~\ref{lem-part-gpm} shows that good squares can be characterized by the property that $\partial_1 \bar u_1$ is close to $1$ or $-1$, respectively.
It further allows one to relate the component $\partial_1 \bar u_1$ with the other components of $\nabla \bar u$ and the wells $\mathscr{K}$ on good squares.
\begin{lemma} \label{lem-good-bad-squares}
We define the good and bad squares as
\begin{equation}\label{def:G}
\mathcal{G}=\left\{S\in \mathcal{S}\,;\, E_\varepsilon^{(p)}(u,S)< (200C)^{-p}  \varepsilon^2  \right\}   \quad \text{ and } \quad \mathcal{B}:=\mathcal{S}\backslash \mathcal{G}\,.
\end{equation}
Then, the total number of bad squares is bounded as
$$
\#\mathcal{B}  \leq   200^p C^p  \varepsilon^{-2} E_\varepsilon^{(p)}(u,\Omega) \,.
$$
Further, for $i\in \Phi_1$ and $k\in \SER_i$, $\nu_1\ge 12\varepsilon$ and $E_\varepsilon^{(p)}(u,\Omega)\le \frac{1}{600\cdot (200C)^p\cdot 10\cdot 11^p}$ the number of bad squares inside a minirow $\mathcal{R}_{k,i}$ enjoys the bound
\begin{align}
\#(\mathcal{B}\cap \mathcal{R}_{k,i})&\le \frac{  n_0  }{500} . \label{eq:fewbadsquares}
\end{align}
\end{lemma}
\begin{proof}
The first part of the lemma immediately follows from the definition of $\mathcal{G}$ as
$$
\#\mathcal{B}\cdot (200C)^{-p} \varepsilon^2\le \sum_{S\in \mathcal{B}} E_\varepsilon^{(p)}(u, S)\le E_\varepsilon^{(p)}(u,\Omega) \,.
$$
In order to show \eqref{eq:fewbadsquares} we first note that the definitions of $\mathcal{B}$ and $\SER_i$ as well as $E_\varepsilon^{(p)}(u,\Omega)\le \frac{1}{600\cdot (200C)^p\cdot 10\cdot 11^p}$ imply
\begin{eqnarray*}
\#(\mathcal{B}\cap \mathcal{R}_{k,i})\cdot (200 C)^{-p}\varepsilon^2 &\le& \sum_{S\in \mathcal{B}\cap \mathcal{R}_{k,i}} E_\varepsilon^{(p)}(u,S)\\
&\le& E_\varepsilon^{(p)}(u,R_{k,i})\\
&\stackrel{i\in\Phi_1,k\in \SER_i}{\le}&10 \cdot 11^p \varepsilon \nu_1 E_\varepsilon^{(p)}(u,\Omega)\\
&\le& \frac{1}{600\cdot (200C)^p}\varepsilon\nu_1\,.
\end{eqnarray*}
If we now additionally take into account $\nu_1\ge 12\varepsilon$, which implies $n_0\ge \nu_1\cdot \varepsilon^{-1}-2\ge \frac{5}{6}\nu_1\cdot\varepsilon^{-1}$, we conclude
$$
\#(\mathcal{B}\cap \mathcal{R}_{k,i})\le \frac{1}{600} \varepsilon^{-1}\nu_1\le \frac{1}{500} n_0\,.
$$
\end{proof}
According to the definition of $E_\varepsilon^{(p)}(u,\Omega)$, good squares necessarily satisfy $\vert D^2 u \vert (S)  < (200C)^{-p}  \varepsilon$.
This rules out a jump of  $\nabla \bar u$   from a well into another one, and hence $\nabla \bar u $ needs to be close to a well on good squares.
This is discussed in the next lemma and we distinguish between two subclasses of good squares:
one corresponding to the squares on which $\nabla \bar{u}$ is approximately $K_1$ and the other corresponding to the squares on which $\nabla \bar{u}$ is close to $\{K_2,K_3\}$.
\begin{lemma} \label{lem-part-gpm}
Consider the sets
\begin{align} \label{eq-def-P}
\mathcal{P}:= \left\{S\in \mathcal{G}\,;\, |(A_S)_{11}-1|<\frac{1}{50} \right\} \quad \text{ and }  \quad
\mathcal{M}:=\left\{S\in \mathcal{G}\,;\, |(A_S)_{11}+1|<\frac{1}{50} \right\} \,. 
\end{align}
Then, it holds that
$$
\mathcal{G}=\mathcal{P}\sqcup \mathcal{M}.
$$
Additionally, for $S\in \mathcal{P}$ we obtain
$$
|(A_S)_{22}|\le \frac{1}{50}
$$
and for $S\in \mathcal{M}$ it holds that
$$
\dist((A_S)_{22},\{-1,1\})\le \frac{1}{50}.
$$
 Further $S\in \mathcal{G}$ implies 
$$
|(A_S)_{12}|\le \frac{1}{50}\quad \mbox{and}\quad |(A_S)_{21}|\le \frac{1}{50}\,.
$$   
\end{lemma}
More specifically, the lemma shows for good squares that if $\partial_1 \bar u_1$ is close to $1$,
$\partial_2 \bar u_2$ needs to be close to $0$. Contrary, if $\partial_1 \bar u_1$ is close to $-1$, $\partial_2 \bar u_2$ is either close to $-1$ or $1$.

\begin{proof}
Let now $S\in \mathcal{G}$ be a good square. Then  $C>1$ and $p \geq 1$ imply that  
\begin{eqnarray*}
\int_{S} \dist(\nabla \bar{u},\mathscr{K})& \stackrel{\eqref{eq:comp-discr-en-cont-en}}{\le}&  C E_\varepsilon^{(p)}(u,S)+\varepsilon^{2-\frac{2}{p}}\left(E_\varepsilon^{(p)}(u,S)\right)^{1/p}\\
&\stackrel{S\in \mathcal{G}}{\le}& \frac{\varepsilon^2}{ 200^p} +  \frac{\varepsilon^{2}}{ 200} \\
&\le& \frac{\varepsilon^2}{ 100}\,.
\end{eqnarray*}

If we now choose $K\in \mathscr{K}$ such that $\dist(\nabla \bar{u},\mathscr{K})=\dist(A_S,\mathscr{K})=|A_S-K|$ for any $x\in S$, we end up with 
$$
|A_S-K|\le \frac{1}{ 100}\,.
$$
Since $K_{11}\in \{-1,1\}$, we therefore either obtain 
$$
|(A_S)_{11}-1|\le \frac{1}{100}<\frac{1}{50},
$$
or
$$
|(A_S)_{11}+1|\le \frac{1}{100}<\frac{1}{50},
$$
which concludes the proof of the first part of the lemma. The additional part follows immediately from the observation $\dist(A_S,\mathscr{K})\le \frac{1}{100}$ above and the structure of $\mathscr{K}$.
\end{proof}
\begin{lemma} \label{lem-pki-mki-rki}
        Assume that $  \frac{500 (6030 + 6190C)}{80} E_\varepsilon^{(p)}(u,\Omega)^{1/p}\le \nu_1\le 125\cdot 4000 CE_\varepsilon^{(p)}(u,\Omega)^{1/p}$ and $E_\varepsilon^{(p)}(u,\Omega) \leq \frac{1}{600\cdot (200C)^p\cdot 10\cdot 11^p}$. Moreover, let $\frac{\varepsilon}{\nu_1}  \le \frac{1}{2500}$.
For $i\in \Phi_1$ and $k\in \SER_i$ we define
\begin{eqnarray*}
P_{k,i}&:=&\{j\in \{1,\dots, n_0\}\,;\, S_{k,(i-1)n_0+j}\in \mathcal{P}\},\\
M_{k,i}&:=&\{j\in \{1,\dots, n_0\}\,;\, S_{k,(i-1)n_0+j}\in \mathcal{M}\}  .  \\
\end{eqnarray*}
Then we obtain
$$
\# P_{k,i}\ge \frac{15}{40}n_0\quad \mbox{and}\quad \# M_{k,i}\ge \frac{15}{40}n_0\,.
$$
\end{lemma} 

\begin{remark}
We point out that the lower bound on $\nu_1$ in Lemma~\ref{lem-pki-mki-rki} is also to be expected from a heuristic point of view: if the width of the minirow $\nu_1$ becomes too small, $\partial_1 \bar u_1$ could be either close to $1$ or $-1$ without any oscillation.
Further, it is consistent with the upper bound on $\nu_1$ in Lemma~\ref{lem-seri-Linfty} as
\begin{align}\label{eq:possiblechoicesnu_1}
 \frac{500 (6030 + 6190C)}{80} E_\varepsilon^{(p)}(u,\Omega)^{1/p}    \leq  26  \cdot 4000 C E_\varepsilon^{(p)}(u,\Omega)^{1/p}  \leq \nu_1 \leq   125 \cdot 4000 C E_\varepsilon^{(p)}(u,\Omega)^{1/p} .
\end{align}
\end{remark}

 Throughout the remaining part of the paper, further constraints on the length scales for auxiliary statements will arise, including ones on a second length scale $\nu_2$ in Subsection~\ref{sec:nu_2length} below.
Once the proof of Theorem~\ref{thm-lower-bound} is concluded, we discuss the compatibility of all these assumptions in Remark~\ref{rem:compatiblityofassumptions}. 

\begin{proof} 
     Let us  first show the following claim. 
     
\noindent {\bf Claim:}  It holds that 
\begin{align*}
 |\# P_{k,i}- \# M_{k,i}|\le \frac{n_0}{5}\,.
\end{align*}
Let $a_0,\dots, a_{n_0}$ denote the midpoints of the vertical edges of the squares in $\mathcal{R}_{k,i}$ indexed from left to right. Let us furthermore denote the squares in $\mathcal{R}_{k,i}$ by $S_1,\dots, S_{n_{0}}$ indexed from left to right,  see Figure~\ref{fig:neighbouringsquaresminirow} for a  visualization.
\begin{figure}[t]
\begin{tikzpicture}[scale=3]
    \def\cols{5} 
    \def\rows{1} 
    \def\w{.8}  %
    \def\h{.8}  %

\foreach \k in {0,1,...,4} {
    \draw[black, thin] (\w*\k,0) rectangle (\w*\k+\w,\h);
   
   \fill (\k*\w,.5*\h) circle (.5pt);
   
   }   
  
   \node at (\w*0+0.5*\w, -.1) {$S_1$}; 
   
   \node at (\w*1+0.5*\w, -.1) {$S_2$}; 
   
   \node at (\w*2+0.5*\w, -.1) {$\dots$}; 
   
   \node at (\w*3+0.5*\w, -.1) {$\dots$}; 
   
   \node at (\w*4+0.5*\w, -.1) {$S_{n_0}$}; 

	\node at (-.2, .25*\h) {$R_{k,i}$}; 
           
      \fill (5*\w,.5*\h) circle (.5pt);

    \node at (\w*0-0.1,.5*\h+.05) {$a_0$}; 
   
   \node at (\w*1-0.1,.5*\h+.05) {$a_1$};  
   
   \node at (\w*2-0.1,.5*\h+.05) {$\dots$}; 
   
   \node at (\w*3-0.1,.5*\h+.05) {$\dots$}; 
   
   \node at (\w*4-0.1,.5*\h+.05) {$\dots$};
   
   \node at (\w*5+0.1,.5*\h+.05) {$a_{n_0}$};

    \draw[black,thick] (0,0) rectangle (\cols*\w, \rows*\h);

    \draw (0,.5*\h) -- (5*\w, .5*\h);

\end{tikzpicture}

\caption{Visualizations of $a_0,\dots, a_{n_0}$ and $S_1,\dots, S_{n_0}$ as defined in the proof of Lemma~\ref{lem-pki-mki-rki}.}

\label{fig:neighbouringsquaresminirow}
\end{figure}
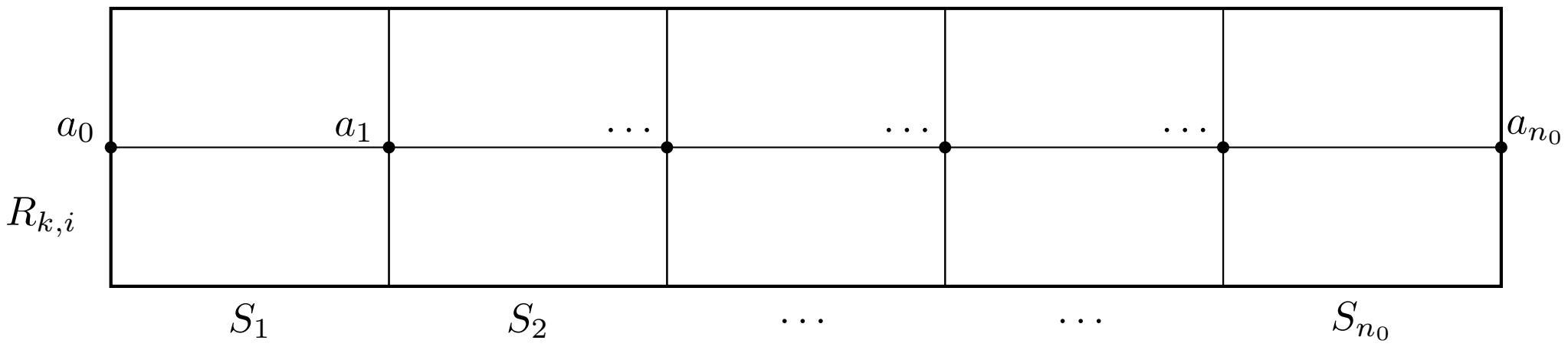
We   denote by
$X_{k,i}:= \{1,\dots, n_0\}\backslash (P_{k,i}\cup M_{k,i}) $ the indices of bad squares in the minirow, see Lemma~\ref{lem-part-gpm}.
 By the fundamental theorem of calculus and the fact that $k\in \SER_i$ we find that
\begin{eqnarray*}
(\bar{u}_{S_{n_0}})_1(a_{n_0})-\bar{u}_1(a_{0})&\stackrel{(*)}{\ge}& \sum_{j=1}^{n_0}\int_{[a_{j-1},a_j]}\partial_1 \bar{u}_1- 2 C\varepsilon^{-1} E_\varepsilon^{(p)}(u,R_{k,i}) \\
&\ge& \sum_{j\in P_{k,i}}\int_{[a_{j-1},a_j]}\partial_1 \bar{u}_1+\sum_{j\in M_{k,i}}\int_{[a_{j-1},a_j]}\partial_1 \bar{u}_1\\
&&+\sum_{j\in X_{k,i}}\int_{[a_{j-1},a_j]}\partial_1 \bar{u}_1- 20 C E_\varepsilon^{(p)}(u,\Omega) \\
&\stackrel{\eqref{eq-def-P}}{\ge}&\#P_{k,i}\cdot \left(1-\frac{1}{50}\right)\varepsilon-\#M_{k,i}\cdot \left(1+\frac{1}{50}\right)\varepsilon\\
&&+\sum_{j\in X_{k,i}}\int_{[a_{j-1},a_j]}\partial_1 \bar{u}_1- 20 C E_\varepsilon^{(p)}(u,\Omega)\\
&=&(\# P_{k,i}-\# M_{k,i})\varepsilon -\frac{1}{50}\underbrace{\varepsilon(\# P_{k,i}+\# M_{k,i})}_{\le \varepsilon n_0\le \nu_1}\\
&& +\sum_{j\in X_{k,i}}\int_{[a_{j-1},a_j]}\partial_1 \bar{u}_1- 20 C E_\varepsilon^{(p)}(u,\Omega)\\
&\ge& (\# P_{k,i}-\# M_{k,i})\varepsilon -\frac{1}{50}\nu_1\\
&& +\sum_{j\in X_{k,i}}\int_{[a_{j-1},a_j]}\partial_1 \bar{u}_1- 20 C E_\varepsilon^{(p)}(u,\Omega)  , 
\end{eqnarray*}
where the inequality ($\ast$) follows by estimating all the jumps on the vertical edges of the squares by Lemma \ref{lem-comp-poincare}.
On the other hand from $k\in \SER_i$ and Lemma \ref{lem-seri-Linfty} we deduce that
$$
 |(\bar{u}_{S_{n_0}})_1(a_{n_0})-\bar{u}_1(a_{0}) |\le |(\bar{u}_S)_1(a_{n_0})|+|\bar{u}_1(a_{0})| \le  2  \left(  3010 + 3080 C \right) E_\varepsilon^{(p)}(u,\Omega)^{1/p}\,.
$$
A combination of the latter inequalities yields

\begin{align}
(\# P_{k,i}-\# M_{k,i})\varepsilon\le& 2  \left( 3010 + 3080 C \right) E_\varepsilon^{(p)}(u,\Omega)^{1/p}+\frac{1}{50}\nu_1+ 20 C E_\varepsilon^{(p)}(u,\Omega)\nonumber\\
&-\sum_{j\in X_{k,i}}\int_{[a_{j-1},a_j]}\partial_1 \bar{u}_1 .
\label{eq-bew-lem-oszi-absch-differenz-1}
\end{align}
Furthermore with an analogous computation as above we conclude from the fundamental theorem of calculus and Lemma \ref{lem-comp-poincare}
\begin{eqnarray*}
(\bar{u}_{S_{n_0}})_1(a_{n_0})-\bar{u}_1(a_{0})&\le& \sum_{j=1}^{n_0}\int_{[a_{j-1},a_j]}\partial_1 \bar{u}_1+ 2 C\varepsilon^{-1} E_\varepsilon^{(p)}(u,R_{k,i}) \\
&\le& (\# P_{k,i}-\# M_{k,i})\varepsilon +\frac{1}{50}\nu_1\\
&& +\sum_{j\in X_{k,i}}\int_{[a_{j-1},a_j]}\partial_1 \bar{u}_1+ 20 C E_\varepsilon^{(p)}(u,\Omega) .
\end{eqnarray*}
Therefore analogously to \eqref{eq-bew-lem-oszi-absch-differenz-1} we  obtain 
\begin{align}
(\# M_{k,i}-\# P_{k,i})\varepsilon\le& 2  \left( 3010 + 3080 C \right) E_\varepsilon^{(p)}(u,\Omega)^{1/p}+\frac{1}{50}\nu_1+ 20 C E_\varepsilon^{(p)}(u,\Omega)\nonumber\\
&+\sum_{j\in X_{k,i}}\int_{[a_{j-1},a_j]}\partial_1 \bar{u}_1 .
\label{eq-bew-lem-oszi-absch-differenz-2}
\end{align}
From \eqref{eq-bew-lem-oszi-absch-differenz-1} and \eqref{eq-bew-lem-oszi-absch-differenz-2} we deduce
\begin{align}
|\# M_{k,i}-\# P_{k,i}|\varepsilon\le& 2  \left( 3010 + 3080 C \right) E_\varepsilon^{(p)}(u,\Omega)^{1/p}+\frac{1}{50}\nu_1+ 20 C E_\varepsilon^{(p)}(u,\Omega)\nonumber\\
&+\left|\sum_{j\in X_{k,i}}\int_{[a_{j-1},a_j]}\partial_1 \bar{u}_1\right| .
\label{eq-bew-lem-oszi-absch-differenz-3}
\end{align}
In order to estimate $\left|\sum_{j\in X_{k,i}}\int_{[a_{j-1},a_j]}\partial_1 \bar{u}_1\right|$, let us define $X_{k,i}^{(-)}:=\left\{j\in X_{k,i}\,;\, \int_{[a_{j-1},a_j]}\partial_1 \bar{u}_1\le 0\right\}$ and $X_{k,i}^{(+)}:=\left\{j\in X_{k,i}\,;\, \int_{[a_{j-1},a_j]}\partial_1 \bar{u}_1\ge 0\right\}$. Then from the fact that
$\partial_1\bar{u}_1$ is constant on each of the lines $[a_{j-1},a_{j})$ we derive
\begin{align*}
\left|\sum_{j\in X_{k,i}}\int_{[a_{j-1},a_j]}\partial_1 \bar{u}_1\right| &\leq  \max\left\{\sum_{j\in X_{k,i}^{(-)}}\int_{[a_{j-1},a_j]}|\partial_1 \bar{u}_1|,\sum_{j\in X_{k,i}^{(+)}}\int_{[a_{j-1},a_j]}|\partial_1 \bar{u}_1|\right\}  \\
&\le\max\left\{\sum_{j\in X_{k,i}^{(-)}}\int_{[a_{j-1},a_j]}(|\partial_1 \bar{u}_1+1|+1),\sum_{j\in X_{k,i}^{(+)}}\int_{[a_{j-1},a_j]}(|\partial_1 \bar{u}_1-1|+1)\right\}\\
&\le\max\left\{\sum_{j\in X_{k,i}^{(-)}}\varepsilon|(A_{S_{j}})_{11}+1|,\sum_{j\in X_{k,i}^{(+)}}\varepsilon|(A_{S_{j}})_{11}-1|\right\}+\varepsilon\#X_{k,i}\\
&\stackrel{(*)}{\le}\max\left\{\sum_{j\in X_{k,i}^{(-)}}\varepsilon^{-1}\int_{S_{j}}\dist(\nabla \bar{u},\K),\sum_{j\in X_{k,i}^{(+)}}\varepsilon^{-1}\int_{S_{j}}\dist(\nabla \bar{u},\K)\right\}+\varepsilon\#X_{k,i}\\
&\stackrel{(**)}{\le} \varepsilon^{-1}\int_{R_{k,i}}\dist(\nabla \bar{u},\K)+\frac{1}{500}\nu_1 .
\end{align*}
Here, we conclude ($\ast$) since the definitions of  $X_{k,i}^{(\pm)}$  ensure $(A_{S_j})_{11}\le 0$ for $j\in X_{k,i}^{(-)}$ and $(A_{S_j})_{11}\ge 0$ for $j\in X_{k,i}^{(+)}$, respectively.
Furthermore in step ($ \ast \ast$) we used that  $k\in  \SER_i$, Lemma~\ref{lem-part-gpm}, and \eqref{eq:fewbadsquares}   imply that   $\# X_{k,i}\le  \frac{n_0}{500}$ holds,  and that $n_0 \leq \varepsilon^{-1} \nu_1$. 
 
Proceeding  as in  \eqref{eq:similarestimatelater}, we obtain by  Hölder's inequality,  $n_0 \leq \varepsilon^{-1} \nu_1 $,  and  $k\in \SER_i$ 
$$
\int_{R_{k,i}} \dist(\nabla \bar{u},\mathscr{K})\le 10 C\varepsilon E_\varepsilon^{(p)}(u,\Omega)+ \varepsilon \nu_1^{1-\frac{1}{p}}   10^{1/p}  E_\varepsilon^{(p)}(u,\Omega)^{1/p}\,.
$$ 
 This together with \eqref{eq-bew-lem-oszi-absch-differenz-3} implies 
\begin{align*}
|\# M_{k,i}-\# P_{k,i}|\varepsilon\le& 2  \left( 3010 + 3080 C \right) E_\varepsilon^{(p)}(u,\Omega)^{1/p}+\frac{1}{50}\nu_1+ 20 C E_\varepsilon^{(p)}(u,\Omega)\\
&+\varepsilon^{-1}\left(10 C\varepsilon E_\varepsilon^{(p)}(u,\Omega)+\varepsilon \nu_1^{1-\frac{1}{p}}   10^{1/p}  E_\varepsilon^{(p)}(u,\Omega)^{1/p}\right)+\frac{1}{500}\nu_1\,.
\end{align*}

Using that $1 \geq E_\varepsilon^{(p)}(u,\Omega)^{1/p} \geq E_\varepsilon^{(p)}(u,\Omega)$  and $\nu_1\le 1$,  it follows  that

\begin{align*}
|\# M_{k,i}-\# P_{k,i}|\varepsilon\le&  (6030+6190 C)E_\varepsilon^{(p)}(u,\Omega)^{1/p}+\frac{11}{500}\nu_1.
\end{align*} 
By the choice $ \frac{500 (6030 + 6190C)}{80} E_\varepsilon^{(p)}(u,\Omega)^{1/p} \leq \nu_1$, we obtain for sufficiently small $\varepsilon$
$$
|\# M_{k,i}-\# P_{k,i}|\le \frac{91}{500}\nu_1\varepsilon^{-1}\le \frac{1}{5}n_0  , 
$$
which proves the claim.

 As above, $k\in  \SER_i$, Lemma~\ref{lem-part-gpm}, and \eqref{eq:fewbadsquares} imply the bound $\# X_{k,i}\le  \frac{n_0}{500}$, which yields 
$$
\# P_{k,i}=n_0-\# M_{k,i}-\# X_{k,i}\ge n_0-\# P_{k,i}-\frac{n_0}{5}-\frac{n_0}{500}\,.
$$
As desired, this then entails
$$
\# P_{k,i}\ge \frac{15}{40}n_0.
$$
Similarly, we arrive at
$$
\# M_{k,i}\ge \frac{15}{40}n_0.
$$
This proves the lemma.
\end{proof}

\subsection{Refinement of blocks with a height of $\nu_2$}\label{sec:nu_2length}
While we showed in Subsection~\ref{sec:quantifiedoscillation} that $\nabla \bar u$ is close to both $K_1$ and $K_2$ or $K_3$ on many squares in the minirows,
our next aim is to quantify how much energy is paid. To this end, we also make use of the component $\partial_2 u_2$.
In particular, we analyze neighbouring good squares and Lemma~\ref{lem-nbgh-good-sq-pm} shows that $\nabla \bar u$ does not jump between the wells across neighbouring good squares.
Then, in Lemma~\ref{lem-def-vi} we select minirows such that the vertical distance between the minirows is of order $\nu_2$  which will be chosen later, while we show in Lemma~\ref{lem-def-Ui-Phi2} that there are many vertical lines of length $\nu_2$ containing only good squares.
In those lines, the value of $\partial_2 \bar u_2$ is either close to $-1$, $0$, or $1$, giving rise to a high cost of energy. The precise energy estimates, however, are postponed to Subsection~\ref{sec:energyonrectangle}.

Let us first prove a result for neighboring good squares,
justifying also the definition of good squares.
\begin{lemma}\label{lem-nbgh-good-sq-pm}
Let $S,S'\in \mathcal{G}$ be two neighboring good squares. If $K\in \mathscr{K}$ satisfies $|A_S-K|=\dist(A_S,\mathscr{K})$ then 
$$
|A_{S'}-K|=\dist(A_{S'},\mathscr{K})
$$ 
follows. Additionally 
$$
S\in \mathcal{P}\,\Leftrightarrow\, S'\in \mathcal{P}  \quad \text{ and } \quad  S\in \mathcal{M}\,\Leftrightarrow\, S'\in \mathcal{M}.
$$
\end{lemma}

\begin{proof}
Let $K$ be as in the statement.  As $C\geq 1$ and $p \geq 1$, we derive that 
\begin{eqnarray*}
\varepsilon^2 |A_S-K|&=&\int_{S} \dist(A_S,\mathscr{K})\\
& \stackrel{\eqref{eq:comp-discr-en-cont-en}}{\le}& C E_\varepsilon^{(p)}(u,S)+\varepsilon^{2-\frac{2}{p}}\left(E_\varepsilon^{(p)}(u,S)\right)^{1/p}\\
&\stackrel{S\in \mathcal{G}}{\le}& C^{1-p}\frac{\varepsilon^2}{200^p} + \varepsilon^{2-\frac{2}{p}}\cdot C^{-1}\frac{\varepsilon^{2/p}}{200}\\
&\le& \frac{\varepsilon^2}{100}.
\end{eqnarray*}
Therefore we conclude 
$$
|A_S-K|\le \frac{1}{100}\,.
$$
But then from Lemma \ref{lem-comp-poincare} we obtain 
$$
|A_S-A_{S'}|\le C \varepsilon^{-2} E_\varepsilon^{(p)}(u,S\cup S')\stackrel{S,S'\in \mathcal{G}}{\le} \frac{1}{100} \,.
$$
This implies 
$$
|A_{S'}-K|\le |A_{S'}-A_S|+|A_S-K|\le \frac{1}{50},
$$
which shows that $\dist(A_{S'},\mathscr{K})=|A_{S'}-K|$ by the definition of $\mathscr{K}$.
From the observations  in Lemma~\ref{lem-part-gpm} we deduce  the statement on the equivalence between  $S$ and $S'$. 
\end{proof}
  We now take a second scale $\nu_2$ into account and refine $\SER_i$ by selecting minirows that are separated by a distance of at least $2 \nu_2$ from each other.
More precisely, we will construct rectangles with a height smaller than $\nu_2$ on which we obtain sufficient lower energy estimates, see Subsection~\ref{sec:energyonrectangle} below, using minirows as a reference line.
In order to measure the full energy contribution, they must not overlap, see Subsection~\ref{subsec:proofofthreewell}.  
This will be ensured by the following technical covering lemma. 
\begin{lemma} \label{lem-def-vi}
    Let $\nu_2  \geq  \varepsilon$.
For every $i\in \Phi_1$ there exists a subset $V_i\subset \SER_i$ with the following two properties:
\begin{itemize}
\item $\bigcup_{j\in \SER_i} [(j-1)\varepsilon,j\varepsilon]\subset \bigcup_{j\in V_i} [j\varepsilon-5\nu_2,j\varepsilon+5\nu_2]$
\item The intervals $[j\varepsilon-\nu_2,j\varepsilon+\nu_2]$, $j\in V_i$ are pairwise disjoint.  
\end{itemize}
Furthermore this set $V_i$ satisfies
$$
\# V_i\ge  \frac{1}{12}\nu_2^{-1}\,.
$$
\end{lemma}
\begin{proof}
The family $\{[j\varepsilon-\nu_2, j\varepsilon+\nu_2]\,;\, j\in \SER_i\}$ covers the set $\bigcup_{j\in \SER_i} [(j-1)\varepsilon,j\varepsilon]$. Therefore we find the desired set $V_i$ by applying Vitali's covering theorem to this family.

Furthermore Lemma \ref{lem-seri} implies 
$$
\left| \bigcup_{j\in \SER_i} [(j-1)\varepsilon,j\varepsilon] \right|\ge  \frac{17}{20}\,.
$$
Therefore from the first property of $V_i$ we obtain
$$
10\nu_2\cdot \# V_i\ge  \frac{17}{20},
$$
which leads to 
$$
\# V_i\ge  \frac{1}{12}\nu_2^{-1}
$$
as desired.
\end{proof}

\begin{remark} \label{rem-col-good-sq}
If we find a good square $S_{i,j}\in \mathcal{G}$ such that $S_{i+1,j},\dots, S_{i+\lfloor \varepsilon^{-1} \nu_2\rfloor-1,j}\in \mathcal{G}$ holds,  i.e., these squares touch each other vertically,  we get by applying Lemma \ref{lem-nbgh-good-sq-pm} successively that all of these squares are either in $\mathcal{P}$ or in $\mathcal{M}$.

If furthermore the square  $S_{i,j}\in \mathcal{G}$  is contained in a minirow  $R_{i,k}$ indexed by some $ i \in V_k$ the construction of $V_k$ implies that
$l \notin V_k$ for all $l \in \{ i+1-\lfloor \varepsilon^{-1} \nu_2\rfloor,\dots,i+\lfloor \varepsilon^{-1} \nu_2\rfloor-1 \}\backslash \{i\} $.
\end{remark}

With these properties in mind we introduce a last refinement of the sets $\mathcal{G}$, $V_i$ and $\Phi_1$ in the following lemma.
 
\begin{lemma} \label{lem-def-Ui-Phi2}
     Assume that  $\varepsilon\le  \nu_2  \leq \frac{2}{5 \cdot 320 \cdot 200^p C^p } \frac{\varepsilon}{E_\varepsilon^{(p)}(u,\Omega) }$,  $2\left\lfloor \varepsilon^{-1}\nu_2 \right\rfloor\le N+1$ and  $4\varepsilon < \nu_1<\frac{1}{110}$. 
Setting 
\begin{align*}
d_k:=\left\{\begin{array}{rl}
1&\mbox{if  $k+\left\lfloor \varepsilon^{-1}\nu_2 \right\rfloor-1\le N$,}\\
-1&\mbox{else},
\end{array}\right.
\end{align*}
we define  
$$ 
\mathcal{G}':=\left\{S_{k,j}\in \mathcal{G}\,;\, S_{k+d_k r ,j}\in \mathcal{G} \ \forall\, r \in \{ 0 , \dots, \left\lfloor \varepsilon^{-1}\nu_2 \right\rfloor-1  \} \right\}\,.
$$
 Further, for $i\in \Phi_1$,   consider the sets of indices
$$
U_i:=\left\{ k\in V_i\,;\, \#(\mathcal{R}_{k,i}\cap \mathcal{G}')\ge \frac{ 68}{80}n_0\right\},
$$
and
$$
\Phi_2=\left\{ i\in \Phi_1\, ;\, \# U_i\ge \frac{\# V_i}{2}\right\}\,.
$$
Then  it holds that 
$$
\# \Phi_2 \ge \frac{1}{2} \nu_1^{-1}.
$$
\end{lemma} 
 Let us briefly discuss the statement of Lemma~\ref{lem-def-Ui-Phi2}. Fixing $i \in \Phi_1$, Lemma~\ref{lem-def-vi} shows that $\# V_i\ge \frac{1}{12}\nu_2^{-1}$. As our construction below will require the presence of many good squares which are stacked on top of each other, one seeks to find a uniform lower bound of the form
$c \nu_2^{-1} < \# U_i$ for some positive constant $c>0$, holding for any $i \in \Phi_1$.
A priori a lower bound on the number of long vertical chains of neighboring good squares is not guaranteed for any $i \in \Phi_1$. To this end, the previous lemma selects only the indices in $\Phi_1$, where such a uniform bound holds true. 

\begin{remark}
 The upper bound on $\nu_2$ is also justified by heuristic arguments: if $\nu_2$ becomes too large, the chain of vertically aligned, neighbouring good squares in $\mathcal{G}'$ becomes large.
According to Lemma~\ref{lem-nbgh-good-sq-pm}, $\nabla \bar u$ does not jump across neighbouring good squares, but in view of the upper bounds in Figure~\ref{fig-opt-fct} and Figure~\ref{fig:branchingsecondorder}, $\nabla \bar u$ jumps in the $e_2$-direction. Therefore, the occurrence of bad squares is expected if $\nu_2$ becomes large. 
\end{remark}

\begin{proof}
Let now $i\in \Phi_1\backslash \Phi_2$ be given,  implying that  $\# U_i\le \frac{1}{2}\# V_i$. 

Therefore for any $k\in V_{i}\backslash U_i$ we find at least $\left\lceil\frac{ 12}{80}n_0\right\rceil$ squares $S_1,\dots, S_{\left\lceil\frac{ 12}{80}n_0\right\rceil}\in \mathcal{R}_{k,i}\backslash \mathcal{G}'$. 
 By the definition of $\mathcal{G}'$, these squares have the property of having bad squares within a range of $\lfloor\varepsilon^{-1} \nu_2\rfloor$ squares vertically above or below $R_{k,i}$  (including $R_{k,i}$, cf. Figure \ref{fig-4-g'}). By Remark \ref{rem-col-good-sq} we therefore find at least 
$$
 \# (V_i \setminus U_i) \cdot \left\lceil \frac{ 12}{80}n_0 \right\rceil \geq  \frac{1}{2}\# V_i\cdot \frac{ 12}{80}n_0
$$ 
bad squares in $B_i$,  which was defined in \eqref{eq-def-blocks}. 
\begin{figure}[t]
\begin{tikzpicture}[scale=3.5]
    \def\cols{12} 
    \def\rows{6} 
    \def\w{.25}  %
    \def\h{.25}  %

\foreach \k in {0,1,...,11} {
	\foreach \i in {0,1,...,5}{
    \draw[black, thin] (\w*\k,\h*\i) rectangle (\w*\k+\w,\h*\i+\h);
   
   } 
}  
  
   \node at (\w*3+0.5*\w, -.1) {$S_1$};  
   
   \node at (\w*7+0.5*\w, -.1) {$\dots$}; 
      
   \node at (\w*11+0.5*\w, -.1) {$S_{\left\lceil  \frac{12}{80}  n_0\right\rceil}$}; 

	\node at (-.2, .25*\h) {$R_{k,i}$}; 

 \fill[gray]  (\w*3,\h*0) rectangle (\w*3+\w,\h*0+\h);   
 
 \fill[red]  (\w*3,\h*4) rectangle (\w*3+\w,\h*4+\h);

 \fill[gray]  (\w*7,\h*0) rectangle (\w*7+\w,\h*0+\h); 
 
 \fill[red]  (\w*7,\h*2) rectangle (\w*7+\w,\h*2+\h); 
 
 \fill[gray]  (\w*11,\h*0) rectangle (\w*11+\w,\h*0+\h);
     
 \fill[red]  (\w*11,\h*3) rectangle (\w*11+\w,\h*3+\h);

    \draw[black,thick] (0,0) rectangle (\cols*\w, \h);
    
    \draw [
    decorate, 
    decoration={brace, amplitude=10pt, raise=5pt}
  ] (\w*\cols,\h*\rows) -- (\w*\cols,0)
    node [midway, xshift=15pt, anchor=west] {$\left \lfloor  \varepsilon^{-1} \nu_2 \right\rfloor$ squares};

\end{tikzpicture}

\caption{ The rectangle enjoys a width and a height of order $\sim \nu_1 $ and $\sim \nu_2$, respectively,
and its baseline is formed by a minirow $R_{k,i}$ for $i\in \Phi_1\backslash \Phi_2$ and $k\in V_{i}\backslash U_i$.
The minirow $R_{k,i}$ consists of $n_0$ squares, and there must be $\lceil \frac{ 12}{80} n_0\rceil$ columns indexed by a gray square $S \notin \mathcal{G}'$ in the minirow $R_{k,i}$, which contain a square in $\mathcal{B}$ highlighted in red. 
  }
\label{fig-4-g'}
\end{figure}
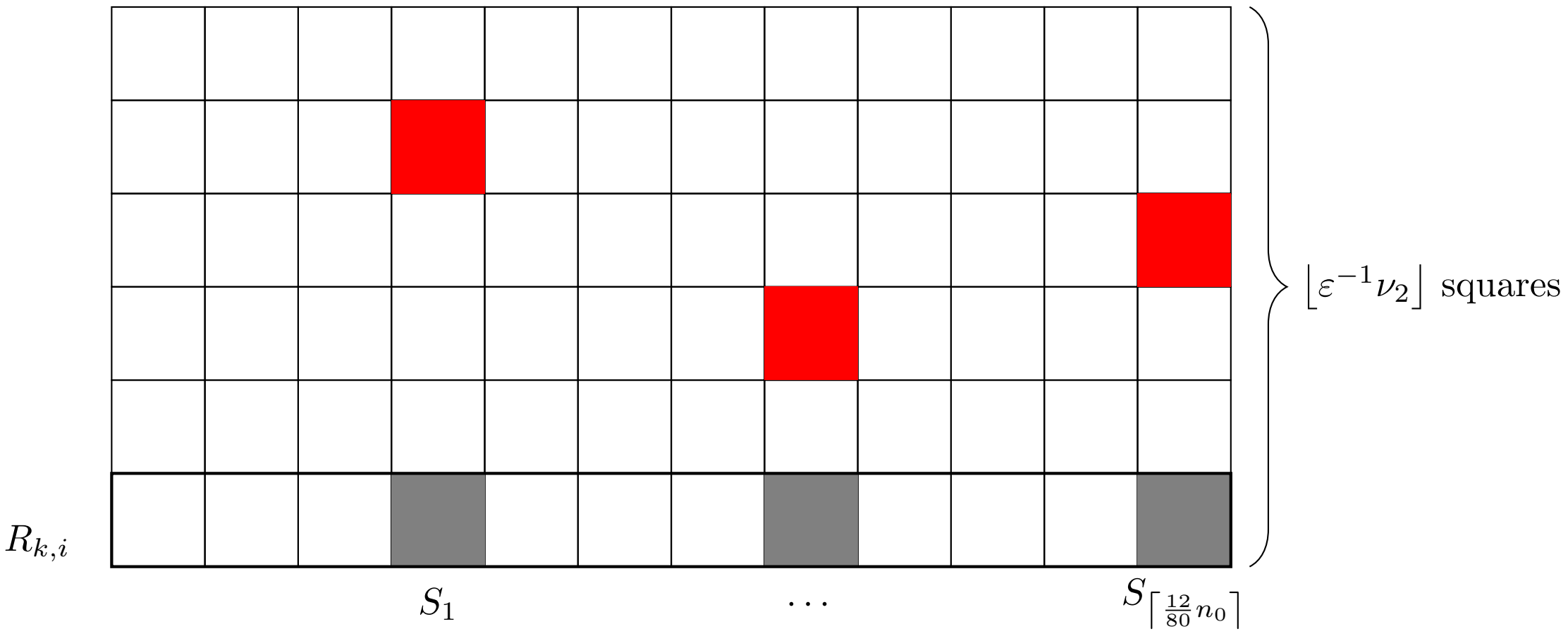

Therefore we conclude for  $4\varepsilon < \nu_1$ 
\begin{eqnarray*}
 200^p C^p  \varepsilon^{-2} E_\varepsilon^{(p)}(u,\Omega)  &\stackrel{\rm Lem.\, \ref{lem-good-bad-squares}}{\ge} &\# \mathcal{B}\\
&\ge& \#(\Phi_1\backslash\Phi_2)\cdot \frac{1}{2}\# V_i\cdot \frac{ 12}{80}n_0\\
& \stackrel{\rm Lem.\, \ref{lem-def-vi}}{\ge} & \#(\Phi_1\backslash\Phi_2)\cdot \frac{1}{2}\cdot \frac{1}{ 12}\nu_2^{-1}\cdot \frac{ 12}{80}n_0\\
&\stackrel{\eqref{eq-def-n0-N}}{\ge} & \#(\Phi_1\backslash\Phi_2)\cdot \frac{1}{160}\nu_2^{-1}(\varepsilon^{-1} \nu_1 -2)\\
&\ge& \#(\Phi_1\backslash\Phi_2)\cdot \frac{1}{320} \nu_2^{-1}\varepsilon^{-1} \nu_1,
\end{eqnarray*} 
which implies 
$$
\#(\Phi_1\backslash\Phi_2)\le 320 \cdot 200^p C^p  \varepsilon^{-1} \nu_1^{-1} \nu_2  E_\varepsilon^{(p)}(u,\Omega)  \,.
$$
In view of Lemma \ref{lem-phi1} it follows that 
$$
\# \Phi_2=\# \Phi_1-\#(\Phi_1\backslash\Phi_2)\ge \frac{9}{10} \nu_1^{-1}   -320 \cdot 200^p C^p  \varepsilon^{-1} \nu_1^{-1} \nu_2  E_\varepsilon^{(p)}(u,\Omega) 
$$
holds true, which shows the lemma due to our assumption on $\nu_2$.
\end{proof} 
 As a corollary, we obtain a refined version of Lemma~\ref{lem-pki-mki-rki}, showing that in the selected minirows one finds sufficiently many vertical chains of neighboring good squares, where $\nabla \bar u$ stays in $\mathcal{P}$ or $\mathcal{M}$ over a distance of $\nu_2$, respectively. 
\begin{corollary}\label{cor:howmuchofthewells}
    Consider $\nu_1>0$ satisfying the constraint \eqref{eq:possiblechoicesnu_1} and $\frac{\varepsilon}{\nu_1}  \le \frac{1}{2500}$.
Assume that $ E_\varepsilon^{(p)}(u,\Omega) \leq \frac{1}{600\cdot (200C)^p\cdot 10\cdot 11^p}$.
For each $i\in\Phi_2$  
and for each $k\in U_i$ it holds that 
$$
\#(\mathcal{G}'\cap \mathcal{P}\cap \mathcal{R}_{k,i})\ge \frac{ 18}{80}n_0 \quad \text{ and } \quad \#(\mathcal{G}'\cap \mathcal{M}\cap \mathcal{R}_{k,i})\ge \frac{ 18}{80}n_0\,.
$$
\end{corollary}
\begin{proof}
By Lemma \ref{lem-pki-mki-rki} we obtain
$$
\#(\mathcal{P}\cap \mathcal{R}_{k,i})\ge \frac{15}{40}n_0\quad \mbox{and}\quad \#(\mathcal{M}\cap \mathcal{R}_{k,i})\ge \frac{15}{40}n_0.
$$
As the number of squares in a minirow is $n_0$, this in turn implies that 
$$
\#(\mathcal{P}\cap \mathcal{R}_{k,i})\le \frac{25}{40}n_0\quad \mbox{and}\quad \#(\mathcal{M}\cap \mathcal{R}_{k,i})\le \frac{25}{40}n_0.
$$
But then the definition of $U_i$ in Lemma~\ref{lem-def-Ui-Phi2} yields 
$$
\#(\mathcal{G}'\cap \mathcal{P}\cap \mathcal{R}_{k,i})\ge \#(\mathcal{G}'\cap \mathcal{R}_{k,i})-\#(\mathcal{M}\cap \mathcal{R}_{k,i})\ge \frac{ 68}{80}n_0-\frac{25}{40}n_0=\frac{ 18}{80}n_0
$$
as  $\mathcal{P} \cup \mathcal{M}$ are precisely the good squares due to Lemma~\ref{lem-part-gpm}. 
Similarly we deduce
$$
\#(\mathcal{G}'\cap \mathcal{M}\cap \mathcal{R}_{k,i})\ge \frac{ 18}{80}n_0\,.
$$
\end{proof}

\subsection{Construction of rectangles with optimal energy estimates from below}\label{sec:energyonrectangle}

In this subsection, we construct rectangles with a width and height that are comparable to $\nu_1$ and $\nu_2$, respectively, such that $ \nu_1^{ 1 - p} \nu_2^{p+1} \lesssim E_\varepsilon^{(p)}(u,\Psi_{i,k})$ for $i \in \Phi_2$ and $k \in U_i$.
Due to the refinements in the previous subsection, it is additionally guaranteed that we  will  find sufficiently many of these rectangles.
This subsection is divided into three steps.
First we show Lemma~\ref{lem-u2bar-gr-en-rect}  generating  a rectangle where the second component of the approximation $\bar{u}$ grows with different slopes
on the lateral boundary. A version for $u_2$ instead of $\bar u_2$ is provided in Lemma~\ref{lem-rect-gr-en-x0-x0'}. This property allows us to deduce the desired energy estimate in Corollary~\ref{cor:energyPsiik}.

Recall the definition of the orthogonal projections $\Pi_i$ for $i = 1,2$ in \eqref{def:orthogonalprojection}.

\begin{lemma} \label{lem-u2bar-gr-en-rect}

Let $i\in\Phi_2$ and $k\in U_i$.
Suppose that $\nu_1$ satisfies \eqref{eq:possiblechoicesnu_1} ,
$
\varepsilon\nu_2^{-1}\le \frac{1}{100}
$, and that the assumptions of Lemma \ref{lem-def-Ui-Phi2} and Corollary \ref{cor:howmuchofthewells} are satisfied.

Consider squares
$$
S=S_{k,j}\in\mathcal G'\cap\mathcal P\cap\mathcal R_{k,i} \quad \text{ and }
\quad
S'=S_{k,j'}\in\mathcal\ G'\cap\mathcal M\cap\mathcal R_{k,i}\,.
$$
Then the two associated vertical chains
$$
C_S:=\bigcup_{r=0}^{\lfloor\varepsilon^{-1}\nu_2\rfloor-1}
S_{k+r d_k,j}
\quad \text{ and } \quad
C_{S'}:=\bigcup_{r=0}^{\lfloor\varepsilon^{-1}\nu_2\rfloor-1}
S_{k+r d_k,j'}
$$ 
satisfy the following property: denoting by $x_b$ and $x_t$ the midpoints of the lower and upper
horizontal edges of $C_S$, respectively, and defining $x_b'$ and
$x_t'$ analogously for $C_{S'}$,
 there exist $c\in\R$, $\eta\in\{-1,1\}$, and points
$$
z_1,z_2\in[x_b,x_t],
\qquad
z_1',z_2'\in[x_b',x_t']
$$
such that
\begin{enumerate}[itemsep=3pt, topsep=3pt, label=\textbullet]
\item $|\bar u_2(x)-c|\le\frac{\nu_2}{33}$ for every $x\in[z_1,z_2)$,
\item $\eta\bigl(\bar u_2(x')-c\bigr)\ge\frac{\nu_2}{5}$
 for every $x'\in[z_1',z_2')$,
\item $\Pi_2(z_l)=\Pi_2(z_l')$ for $l=1,2$ and
$
z_2-z_1=z_2'-z_1'=\frac{\nu_2}{4}e_2$.
\end{enumerate}
\end{lemma}

\begin{proof}
 First of all we note that the existence of $S$ and $S'$ is guaranteed by Corollary \ref{cor:howmuchofthewells}.
  Here, we employ and recall the notation of Lemma~\ref{lem-def-Ui-Phi2}, i.e., $ d_k\in\{-1,1\}$
is the direction of a vertical chain of good neighboring squares.
 Further, we note that the midpoints of lower and upper horizontal edges of the chains satisfy
$$
x_t=x_b+\lfloor\varepsilon^{-1}\nu_2\rfloor\varepsilon e_2 
\quad \text{ and } \quad
x_t'=x_b'+\lfloor\varepsilon^{-1}\nu_2\rfloor\varepsilon e_2.
$$

The proof consists of two steps. First, we show that $\bar u_2$
is uniformly close to a constant $c$ on $[x_b,x_t)$. After this we
construct a subsegment of $[x_b',x_t')$ of length $\nu_2/4$ such that $\bar u_2$ is uniformly
separated from $c$ on it which then yields the claimed properties.   

\textbf{Step 1:} The estimate 
$$
\|\bar{u}_2(x)-c\|_{L^{\infty}([x_b,x_t))}\le \frac{\nu_2}{33}
$$
holds true with $c:=\bar{u}_2(x_b)$.

Let us first note that by Remark \ref{rem-col-good-sq} all of the $\lfloor\varepsilon^{-1} \nu_2\rfloor$ squares in $C_S$ belong to $\mathcal{P}$ as well. Then we deduce from Lemma \ref{lem-part-gpm} that on each of these $\lfloor\varepsilon^{-1} \nu_2\rfloor$ squares $|\partial_2 \bar{u}_2|\le \frac{1}{50}$ holds. 

Thus, on the one hand,  on each vertical segment of one of the squares  the oscillation of $\bar{u}_2$ is less than $\frac{1}{50}\cdot \varepsilon$. 

On the other hand, along the common horizontal edge $\Gamma$ of two neighboring squares $S_1,S_2$ belonging to $C_S$ (recall  Lemma~\ref{lem-good-bad-squares}) 
the function $\bar{u}_2$ jumps, but the height of the jump is controlled by Lemma \ref{lem-comp-poincare}:
\begin{align}\label{eq:jumpcontrol-1}
\|\bar u_{S_1}-\bar u_{S_2}\|_{L^\infty(\Gamma)}\le C\varepsilon^{-1}E_\varepsilon^{(p)}(u,S_1\cup S_2)\stackrel{S_1,S_2\in \mathcal{G}}{\le}\frac{1}{100}\varepsilon\,.
\end{align} 
Since for any $x\in[x_b,x_t)$ the function $\bar{u}_2$ jumps less than $\varepsilon^{-1}\nu_2$ times on the interval $[x_b,x]$ we conclude by adding these two contributions (the jumps and the growth in the squares):
$$
|\bar{u}_2(x)-\bar{u}_2(x_b)|\le\varepsilon^{-1} \nu_2\cdot \left(\frac{1}{50}\cdot \varepsilon+ \frac{1}{100}\cdot \varepsilon\right)\le \frac{1}{33}\nu_2
$$
which indeed shows $\|\bar{u}_2(x)-c\|_{L^{\infty}([x_b,x_t)}\le \frac{\nu_2}{33}$.
 This proves the first bullet point in the statement.

\textbf{Step 2:} In this step, we choose points $z_1,z_2\in[x_b,x_t]$ and
$z_1',z_2'\in[x_b',x_t']$ along which the second and last bullet point of the lemma hold true.

Similarly to the first step, Remark \ref{rem-col-good-sq} shows that all of the $\lfloor\varepsilon^{-1} \nu_2\rfloor$ squares in $C_{S'}$ belong to $\mathcal{M}$ as well. Then Lemma \ref{lem-part-gpm} implies that on each of these $\lfloor\varepsilon^{-1} \nu_2\rfloor$ squares either $|\partial_2 \bar{u}_2-1|\le \frac{1}{50}$ holds or $|\partial_2 \bar{u}_2+1|\le \frac{1}{50}$ holds. So by Lemma \ref{lem-nbgh-good-sq-pm} the sign of $\partial_2 \bar{u}_2$ cannot change from one of these $\lfloor\varepsilon^{-1} \nu_2\rfloor$ squares to another.

In order to finish the proof of the lemma let us therefore  without loss of generality  assume that $(A_{S'})_{22}>0$ holds, i.e., that $\partial_2 \bar{u}_2$ is positive on all of the $\lfloor\varepsilon^{-1} \nu_2\rfloor$ squares in $C_{S'}$.

Let us now define $x_m':=\frac{x_b'+x_t'}{2}$. If the constant $c$ from the first step satisfies $c\le \bar{u}_2(x_m')$ we choose $z_2'=x_t'$ and $z_1':=z_2'-\frac{1}{4}\nu_2 \cdot e_2\in [x_b',x_t')$. 
Then it follows that
$$
|z_2'-z_1'|=\frac{1}{4} \nu_2\,.
$$
Furthermore for $x'\in [z_1',z_2')$ the function $\bar{u}_2$ jumps at most $\frac{|x'-z_1'|}{\varepsilon}+1$ times on $[z_1',x']$ with a jump control as in \eqref{eq:jumpcontrol-1}. We proceed similarly to  the first step.  By taking into account that $\partial_2 \bar{u}_2\ge \frac{49}{50}$ holds true on each of the squares that intersect $[z_1',x']$, we conclude
\begin{equation}
\bar{u}_2(x')\ge \bar{u}_2(z_1')+\frac{49}{50}\cdot |x'-z_1'|-\left( \frac{|x'-z_1'|}{\varepsilon}+1\right)\cdot \frac{1}{100}\varepsilon\ge\bar{u}_2(z_1')+ \frac{97}{100}|x'-z_1'|-\frac{1}{100}\varepsilon\,. \label{eq-bew-lem-u2bar-gr-en-rect-0a}
\end{equation}
 Similarly, because of $|z_1'-x_m'|=\frac{1}{2}\lfloor\varepsilon^{-1} \nu_2\rfloor\cdot \varepsilon-\frac{1}{4}\nu_2$ we arrive at 
\begin{equation}
\bar{u}_2(z_1')\ge \bar{u}_2(x_m')+\frac{97}{100}\cdot |z_1'-x_m'|-\frac{1}{100}\varepsilon\ge c+ \frac{97}{400}\cdot \nu_2-\frac{99}{200}\varepsilon\,. \label{eq-bew-lem-u2bar-gr-en-rect-0b}
\end{equation}
From  \eqref{eq-bew-lem-u2bar-gr-en-rect-0a}, \eqref{eq-bew-lem-u2bar-gr-en-rect-0b},  and $|x'-z_1'| \geq 0$  we conclude that for all $x'\in [z_1',z_2')$ 
$$ \bar{u}_2(x')-c\ge \frac{97}{400}\cdot \nu_2-\frac{101}{200}\varepsilon  \ge \frac{1}{5}\nu_2$$ holds  because of $\varepsilon \nu_2^{-1}\le \frac{1}{100}$. 
If we then choose  $z_1,z_2\in [x_b,x_t]$  such that $\Pi_2(z_i)=\Pi_2(z_i')$, $i=1,2$,  all bullet points are shown. 
In the case $c> \bar{u}_2(x_m')$ we choose $z_1'=x_b'$ and $z_2':=z_1'+\frac{1}{4}\nu_2\cdot e_2$. Then a similar argument as above shows the estimate $c-\bar{u}_2(x') \geq\frac{1}{5}\nu_2 $ for $x'\in [z_1',z_2')$. 
\end{proof}

Consider the setting of Lemma~\ref{lem-u2bar-gr-en-rect} and choose $m$ consecutive squares $S_1,\dots, S_m$, $m= \left\lfloor \frac{\varepsilon^{-1}\nu_2}{4}\right\rfloor$ in $C_S$ whose midpoints satisfy $x_{S_i}\in [z_1,z_2)$. Similarly, let $S_1',\dots, S_m'$ be the consecutive squares in $C_{S'}$ at the same respective heights, i.e., their midpoints lie in $[z_1', z_2')$. 
Moreover, we set
$$
T:=\bigcup_{j=1}^m S_j\quad \mbox{and}\quad T':=\bigcup_{j=1}^m S_j'\,.
$$
Then, in particular,
$$
\Pi_2(T)=\Pi_2(T')\,.
$$

With these notations in hand the next lemma addresses a version of Lemma~\ref{lem-u2bar-gr-en-rect}  for $u_2$ instead of $\bar{u}_2$.

\begin{lemma}\label{lem-rect-gr-en-x0-x0'}
    Consider $\nu_1>0$ satisfying the constraint \eqref{eq:possiblechoicesnu_1}.
Let $i\in \Phi_2$ and $k\in U_i$ be given and assume  $\varepsilon \nu_2^{-1} \le \frac{1}{100}$.  
 Further, suppose that the assumptions of Lemma \ref{lem-def-Ui-Phi2} and Corollary \ref{cor:howmuchofthewells} are satisfied.

There exist a rectangle $\Psi_{i,k} = [ x_0, x_0' ]\times \Pi_2(T)$  for some $x_0\in \Pi_1(T)$ and $x_0'\in \Pi_1(T')$,  and a constant $c\in\R$  such that the following properties hold:
\begin{enumerate}[itemsep=3pt, topsep=3pt, label=\textbullet]
\item For every $ y\in \Pi_2(T)$ it holds that $|u_2(x_0,y)-c| \leq \frac{1}{23} \nu_2 $.
\item Either it holds that $
u_2(x_0',y)-c \geq \frac{1}{17}\nu_2$ for every $ y\in \Pi_2(T')$ or
we have $
u_2(x_0',y)-c \le -\frac{1}{17}\nu_2 $ for every $ y\in \Pi_2(T')$.
\item We have $ 
\vert\Pi_2(T) \vert =  \left\lfloor \frac{\varepsilon^{-1}\nu_2}{4}\right\rfloor \varepsilon.
$

\end{enumerate}
\end{lemma}

\begin{figure}[t]
\begin{tikzpicture}[scale=3.5]
    \def\cols{12} 
    \def\rows{8} 
    \def\w{.25}  %
    \def\h{.25}  %

\foreach \k in {0,1,...,11} {
	\foreach \i in {0,1,...,7}{
    \draw[black, thin] (\w*\k,\h*\i) rectangle (\w*\k+\w,\h*\i+\h);
   
   } 
}  
  
   \node[text=gray] at (\w*3-0.07, 6.5*\h) {$T$};  
   
   \node[text=blue] at (\w*3+0.21*\w, 6*\h-.08) {$x_0$};
   
   \node[text=gray] at (\w*8+0.07, 6.5*\h) {$T'$};  
   
    \node[text=blue] at (\w*7.4, 6*\h-.08) {$x_0'$};
    
    \node[text=blue] at (\w*5+.5*\w, 6*\h-.08) {$\Psi_{i,k}$};

	\node at (-.2, .25*\h) {$R_{k,i}$}; 

 \draw[pattern=north west lines, pattern color=gray]  (\w*3,\h*6) rectangle (\w*3+\w,\h*7+\h);

 \draw[pattern=north west lines, pattern color=gray]  (\w*7,\h*6) rectangle (\w*7+\w,\h*7+\h);

 \draw[pattern=north east lines, pattern color=blue]  (\w*3+.2*\w,\h*6) rectangle (\w*7+.4*\w,\h*7+\h);

    \draw[black,thick] (0,0) rectangle (\cols*\w, \h);
    
    \draw [
    decorate, 
    decoration={brace, amplitude=10pt, raise=5pt}
  ] (\w*\cols,\h*\rows) -- (\w*\cols,0)
    node [midway, xshift=15pt, anchor=west] {$\left \lfloor   \varepsilon^{-1} \nu_2     \right\rfloor$ squares};

\end{tikzpicture}

\caption{Visualization of the rectangle $\Psi_{i,k}$ for $i \in \Phi_2$ and $k \in U_i$}

\label{fig:Psiik}
\end{figure}
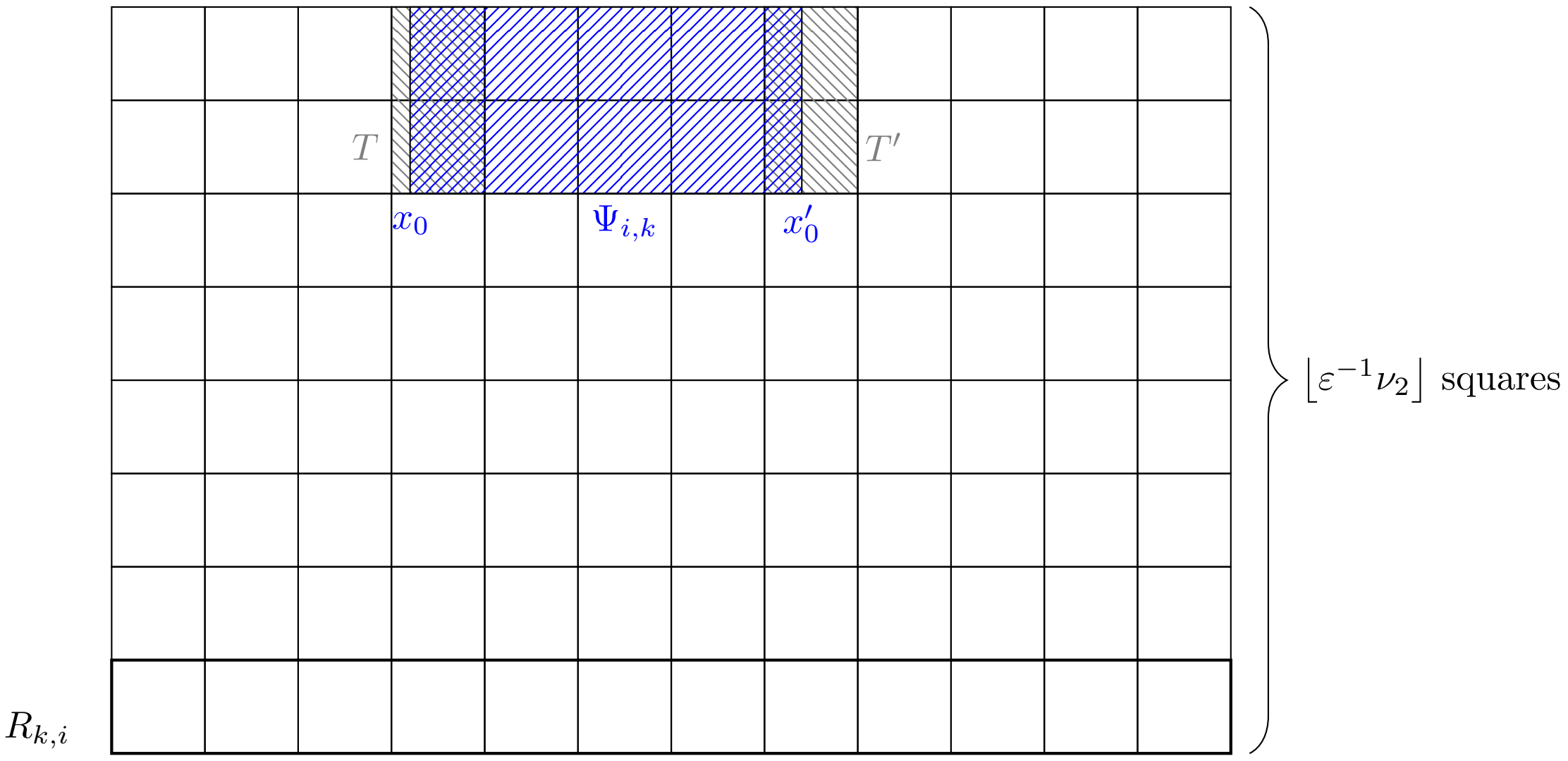

\begin{proof}

We divide the proof into four steps. In the first two steps we compare the error between $u$ and $\bar u$ and select vertical lines for the statement. In steps 3 and 4 we show that the bullet points in the lemma hold true. 

\textbf{Step 1:} We first show that the vertical averages
\begin{eqnarray*}
v:x\in \Pi_1(T)\mapsto \fint_{\Pi_2(T)} u_2(x,y)\, dy \quad \text{ and } \quad w:x\in \Pi_1(T')\mapsto \fint_{\Pi_2(T')} u_2(x,y)\, dy
\end{eqnarray*}
satisfy 
\begin{align}
\left| v(s)-\fint_T u_2\right| \le\frac{\varepsilon}{200}\quad \mbox{and}\quad \left| w(s')-\fint_{T'} u_2\right| \le\frac{\varepsilon}{200} \label{eq-bew-lem-u2-gr-en-rect-3}
\end{align}
for every $s\in \Pi_1(T)$ and every $s'\in \Pi_1(T')$, respectively,  and that 
\begin{equation}
\left|\fint_T u_2-c\right|\le \frac{1}{33}\nu_2\quad \mbox{and} \quad \left|\fint_{T'} u_2-c\right|\ge \frac{1}{5}\nu_2 \label{eq-bew-lem-u2-gr-en-rect-2a},
\end{equation}
where  $c$ denotes the constant from Lemma~\ref{lem-u2bar-gr-en-rect}.

Note that $v\in W^{1,1}(\Pi_1(T))$ and $w\in W^{1,1}(\Pi_1(T'))$ with 
\begin{equation}
v'(x)=\fint_{\Pi_2(T)} \partial_1 u_2(x,y)\, dy, \qquad
w'(x)=\fint_{\Pi_2(T')} \partial_1 u_2(x,y)\, dy \label{eq-bew-lem-u2-gr-en-rect-1}
\end{equation}
since $u_2\in W^{1,1}(\Omega)$ holds true. Consequently $v$ and $w$ are absolutely continuous. 
Furthermore Fubini's theorem implies 
$$
\fint_{\Pi_1(T)} v(x)\, dx=\fint_T u_2=\frac{1}{m}\sum_{j=1}^m \bar u_2(x_{S_j})\quad \mbox{and}\quad \fint_{\Pi_1(T')} w(x)\, dx=\fint_{T'} u_2=\frac{1}{m}\sum_{j=1}^m \bar u_2(x_{S_j'})\,.
$$
Additionally we get from the definition of $\bar{u}$ and the choice of $T$ and $T'$ together with Lemma \ref{lem-u2bar-gr-en-rect} the estimates \eqref{eq-bew-lem-u2-gr-en-rect-2a}.

By the fundamental theorem of calculus we conclude for $s\in \Pi_1(T)$
\begin{eqnarray}
\left| v(s)-\fint_T u_2\right|&=&\left| v(s)-\fint_{\Pi_1(T)} v(t)\, dt\right| = \left| \fint_{\Pi_1(T)} v(s)\, dt-\fint_{\Pi_1(T)} v(t)\, dt\right|\nonumber\\
&\le&\fint_{\Pi_1(T)}|v(s)-v(t)|\, dt \, = \fint_{\Pi_1(T)}\left|\int_t^s v'(\xi)\, d\xi\right|\, dt\nonumber\\
&\le& \fint_{\Pi_1(T)}\int_{\Pi_1(T)} |v'(\xi)|\, d\xi\, dt\nonumber\\
&=&\int_{\Pi_1(T)} |v'(\xi)|\, d\xi. \label{eq:bew:split1}
\end{eqnarray} 
As $S_1, \dots, S_m \in \mathcal{G}$, we have
$\big(E_\varepsilon^{(p)}(u,T)\big)^{1/p} = \big(\sum_{j=1}^m E_\varepsilon(u,S_j)\big)^{1/p} \leq m^{1/p}\cdot C^{-1}\frac{\varepsilon^{2/p}}{200}$.
Thus, we find that 
\begin{eqnarray}
\int_{\Pi_1(T)} |v'(\xi)|\, d\xi &\stackrel{\eqref{eq-bew-lem-u2-gr-en-rect-1}}{\le}& \int_{\Pi_1(T)}\fint_{\Pi_2(T)} |\partial_1 u_2| \stackrel{\mathscr{K}\subset\R^{2\times 2}_{diag}}{\le} (m \varepsilon)^{-1}\int_T \dist(\nabla u,\mathscr{K})\nonumber \\
&\le& (m \varepsilon)^{-1}\cdot m^{1-\frac{1}{p}}\cdot \varepsilon^{2-\frac{2}{p}}\left(\int_T \dist^p(\nabla u,\mathscr{K})\right)^{1/p}\nonumber \\
&\stackrel{C>1}{\le}& \frac{\varepsilon}{200}\,.  \label{eq:bew:split2}
\end{eqnarray} 
Thus, \eqref{eq:bew:split1} and \eqref{eq:bew:split2} show \eqref{eq-bew-lem-u2-gr-en-rect-3} for $v$.
The statement for $w$ is derived along similar lines. 

\textbf{Step 2:} We prove that there exist two vertical lines $\{x_0\}\times \Pi_2(T)\subset T$ and $\{x_0'\}\times \Pi_2(T')\subset T'$ which enjoy the following two properties:
\begin{itemize}
\item the functions $y\in \Pi_2(T)\mapsto u_2(x_0,y)$ and $y\in \Pi_2(T')\mapsto u_2(x_0',y)$ are absolutely continuous and 
\item the following two estimates hold true 
\begin{align}
\int_{\Pi_2(T)}|\nabla u(x_0,y)-K_1|\, dy\le \frac{6}{5}m\frac{\varepsilon}{50},\qquad \int_{\Pi_2(T')}|\nabla u(x_0',y)-K'|\, dy\le \frac{6}{5}m\frac{\varepsilon}{50} , \label{eq:selectionsliceest}
\end{align}
where $K'\in \{K_2,K_3\}$ denotes the matrix that satisfies 
$|K'-A_{S_j'}|\le \frac{1}{100}$ for $ j=1,\dots, m\,.$ 
\end{itemize}

Let us first note that $K'$ exists by the proof of Lemma \ref{lem-nbgh-good-sq-pm} and because $S_j'\in \mathcal{M}$ for all $j=1,\dots, m$. 
Similarly
$$
|K_1-A_{S_j}|\le \frac{1}{100}\,,\quad j=1,\dots, m
$$
follows.
Let us now define
$$
L:=\left\{ x\in \Pi_1(T)\,;\, \int_{\Pi_2(T)}|\nabla u(x,y)-K_1|\, dy\le \frac{6}{5}m\frac{\varepsilon}{50}\right\}
$$
and 
$$
L':=\left\{ x\in \Pi_1(T')\,;\, \int_{\Pi_2(T')}|\nabla u(x,y)-K'|\, dy\le \frac{6}{5}m\frac{\varepsilon}{50}\right\}\,.
$$
Then by Poincar\'e's inequality it follows for every $j=1,\dots, m$
$$
\int_{S_j}|\nabla u-K_1|\le \underbrace{\int_{S_j}|\nabla u-A_{S_j}|}_{\le C\varepsilon |D^2u|(S_j)}+\int_{S_j}\underbrace{|A_{S_j}-K_1|}_{\le \frac{1}{100}}\le CE_\varepsilon(u,S_j)+\frac{1}{100}\varepsilon^2\stackrel{S_j\in \mathcal{G}}{\le} \frac{\varepsilon^2}{50}\,.
$$
Therefore we derive that
$$
\int_T |\nabla u-K_1|=\sum_{j=1}^{m}\int_{S_j}|\nabla u-K_1|\le m\frac{\varepsilon^2}{50}\,.
$$
Consequently  we have 
$$
|\Pi_1(T)\backslash L|\cdot \frac{6}{5}m\frac{\varepsilon}{50}\le \int_{\Pi_1(T)}\int_{\Pi_2(T)} |\nabla u(x,y)-K_1|\, dy\, dx=\int_T|\nabla u-K_1|\le m\frac{\varepsilon^2}{50}\,.
$$  This shows  $|\Pi_1(T)\backslash L|\le \frac{5}{6}\varepsilon$ and hence
$
|L|\ge \frac{1}{6}\varepsilon
$.
 Similarly we conclude 
$
|L'|\ge \frac{1}{6}\varepsilon
$.
Due to the fact that $|L|,|L'|>0$, we can indeed choose $x_0\in L$ and $x_0'\in L'$ such that 
$$
y\in \Pi_2(T)\mapsto u_2(x_0,y),
$$
and 
$$
y\in \Pi_2(T')\mapsto u_2(x_0',y),
$$
are absolutely continuous.

\textbf{Step 3:} We prove that the function $u_2$ is pointwise close to $c$ on $\{x_0\}\times \Pi_2(T)$. To be more precise 
$$
|u_2(x_0,y)-c|\le \frac{1}{23}\nu_2
$$
holds true as claimed in the lemma.

By the choice of $x_0$ in step two and from the fundamental theorem of calculus we conclude
\begin{equation}
u_2(x_0,y)=u_2(x_0,y_0)+\underbrace{\int_{y_0}^{y}\partial_2u_2(x_0,s)\, ds}_{:=R(y)} \label{eq-bew-lem-u2-gr-en-rect-5}
\end{equation}
where $y_0$ is fixed such that $(x_0,y_0)\in T$. We will choose $y_0$ below.

Due to \eqref{eq:selectionsliceest}, we obtain
\begin{equation}
|R(y)|\le \int_{\Pi_2(T)}|\partial_2u_2(x_0,s)|\,ds\le \int_{\Pi_2(T)}|\nabla u(x_0,s)-K_1|\,ds  {\le} \frac{6}{5}\cdot m\frac{\varepsilon}{50}\le\frac{6\nu_2}{1000}\,. \label{eq-bew-lem-u2-gr-en-rect-6}
\end{equation}
With $\sigma=1$ if $K'=K_3$ and $\sigma=-1$ if $K'=K_2$ we similarly derive that  
\begin{equation}
u_2(x_0',y)=u_2(x_0',y_0)+\sigma \cdot (y-y_0)+\underbrace{\int_{y_0}^{y}(\partial_2u_2(x_0',s)-\sigma)\, ds}_{:=\tilde{R}(y)} ,\label{eq-bew-lem-u2-gr-en-rect-7}
\end{equation}
 Using \eqref{eq:selectionsliceest},  we can also estimate $\tilde{R}$ by 
\begin{equation}
|\tilde{R}(y)|\le \int_{\Pi_2(T')}|\partial_2u_2(x_0',s)-\sigma|\,ds\le \int_{\Pi_2(T')}|\nabla u(x_0',s)-K'|\,ds {\le} \frac{6\nu_2}{1000}\,. \label{eq-bew-lem-u2-gr-en-rect-8}
\end{equation}
Furthermore from \eqref{eq-bew-lem-u2-gr-en-rect-5} and \eqref{eq-bew-lem-u2-gr-en-rect-6} we get
$$
|v(x_0)-u_2(x_0,y_0)|=\left|\fint_{\Pi_2(T)}u_2(x_0,y)\, dy-u_2(x_0,y_0)\right|\le \fint_{\Pi_2(T)}|R(y)|\, dy \le\frac{6\nu_2}{1000}.
$$
Together with \eqref{eq-bew-lem-u2-gr-en-rect-2a} and \eqref{eq-bew-lem-u2-gr-en-rect-3} this implies
\begin{eqnarray*}
|u_2(x_0,y_0)-c|&\le& \underbrace{\left| v(x_0)-u_2(x_0,y_0)\right|}_{\le \frac{6\nu_2}{1000}}+ \underbrace{\left| v(x_0)-\fint_T u_2\right|}_{\stackrel{\eqref{eq-bew-lem-u2-gr-en-rect-3}}{\le} \frac{\varepsilon}{200}}+\underbrace{\left|\fint_T u_2 -c\right|}_{\stackrel{\eqref{eq-bew-lem-u2-gr-en-rect-2a}}{\le} \frac{\nu_2}{33}}\\
&\le &\frac{1}{27}\nu_2
\end{eqnarray*}
 because of $\varepsilon\nu_2^{-1}\le \frac{1}{100}$.  Therefore from \eqref{eq-bew-lem-u2-gr-en-rect-5} and \eqref{eq-bew-lem-u2-gr-en-rect-6} we conclude 
$$
|u_2(x_0,y)-c|\le |\underbrace{u_2(x_0,y)-u_2(x_0,y_0)}_{=R(y)}|+|u_2(x_0,y_0)-c| \le \frac{1}{27}\nu_2+\frac{6\nu_2}{1000}\le \frac{1}{23} \nu_2
$$ 
for all $y\in \Pi_2(T)$ which proves the first  bullet point  of the lemma.

\textbf{Step 4:}  Finally we show that  the function $u_2$ is separated from $c$ on $\{x_0'\}\times \Pi_2(T')$. To be more precise it holds 
$$
|u_2(x_0',y)-c|\ge \frac{1}{17}\nu_2
$$
for every $y\in \Pi_2(T')$.

By  the second bullet point of Lemma~\ref{lem-u2bar-gr-en-rect}, 
we now assume  without loss of generality  that in \eqref{eq-bew-lem-u2-gr-en-rect-2a} we even obtain 
\begin{equation}
\fint_{T'} u_2-c\ge \frac{1}{5}  \nu_2  \label{eq-bew-lem-u2-gr-en-rect-2b}.
\end{equation}  
and choose $y_0$ such that $\sigma(y-y_0)\ge 0$ holds for all $y\in \Pi_2(T')$.
The other case can be treated similarly.

By 
\eqref{eq-bew-lem-u2-gr-en-rect-7} and \eqref{eq-bew-lem-u2-gr-en-rect-8} we therefore derive that
\begin{eqnarray*}
u_2(x_0',y_0)+\frac{1}{8}\nu_2+\frac{6\nu_2}{1000}
&\ge& u_2(x_0',y_0)+\frac{1}{2}m\cdot \varepsilon + \fint_{\Pi_2(T')} \tilde{R}(y)\, dy\\
&\ge &\fint_{\Pi_2(T')} (u_2(x_0',y_0)+\sigma (y-y_0) +\tilde{R}(y))\, dy\\
&=&\fint_{\Pi_2(T')} u_2(x_0',y)\, dy\\
&=& w(x_0')\\
&\stackrel{\eqref{eq-bew-lem-u2-gr-en-rect-3}}{\ge} & \fint_{T'} u_2-\frac{\varepsilon}{200}\\
&\stackrel{\eqref{eq-bew-lem-u2-gr-en-rect-2b}}{\ge} & c+ \frac{1}{5}\nu_2 - \frac{\varepsilon}{200}.
\end{eqnarray*}
This implies 
$$
u_2(x_0',y_0)\ge c+ \frac{1}{15} \nu_2
$$
 since we assumed $\varepsilon\nu_2^{-1}\le \frac{1}{100}$. 
As we chose $y_0$ such that $\sigma (y-y_0)\ge 0$ for all $y$ with $y \in \Pi_2(T')$ we conclude from \eqref{eq-bew-lem-u2-gr-en-rect-7} and \eqref{eq-bew-lem-u2-gr-en-rect-8}
$$
u_2(x_0',y)\ge c+\frac{1}{15}\nu_2-|\tilde{R}(y)|\ge c+\frac{1}{17}\nu_2
$$
which finishes the proof.
\end{proof}
Lemma~\ref{lem-rect-gr-en-x0-x0'} allows us to deduce a bound on the energy on  $\Psi_{i,k}$.
\begin{corollary}\label{cor:energyPsiik}
      Consider $\nu_1>0$ satisfying the constraint \eqref{eq:possiblechoicesnu_1} and assume that   $\varepsilon \nu_2^{-1} \le \frac{1}{100}$. 
    Let $i\in \Phi_2$ and $k\in U_i$ be given and consider the rectangle  $\Psi_{i,k}$ from Lemma~\ref{lem-rect-gr-en-x0-x0'}.
    Then, it holds
\begin{equation}
E_\varepsilon^{(p)}(u,\Psi_{i,k}) \ge \frac{1}{16\cdot 80^p}  \nu_1^{ 1 - p} \nu_2^{p+1}  \label{eq-bew-thm-1}
\end{equation}
 for $\varepsilon$ sufficiently small.
\end{corollary}

\begin{proof}
  By Lemma~\ref{lem-rect-gr-en-x0-x0'}, $\Psi_{i,k}$ has a height of $ \left\lfloor \frac{\varepsilon^{-1}\nu_2}{4}\right\rfloor \varepsilon $ and a width of $ \vert x_0 - x_0' \vert \le \nu_1 $. 
Since $u_2$ is absolutely continuous on a.e.\ horizontal line, Hölder's inequality and Lemma~\ref{lem-rect-gr-en-x0-x0'} imply that
\begin{eqnarray}
\left( \left\lfloor \frac{\varepsilon^{-1}\nu_2}{4}\right\rfloor \varepsilon \nu_1 \right)^{1-\frac{1}{p}}  \left(E_\varepsilon^{(p)}(u,\Psi_{i,k})\right)^{1/p} &\geq& |\Psi_{i,k}|^{1-\frac{1}{p}}\left(\int_{\Psi_{i,k}} \dist^p(\nabla u, \mathscr{K})\right)^{1/p}\nonumber \\
&\ge& \int_{\Psi_{i,k}} \dist(\nabla u,\mathscr{K}) \nonumber\\
&\ge&\left|\int_{\Pi_2(T)}\int_{x_0}^{x_0'} \partial_1u_2(x,y)\, dx\, dy\right|\nonumber \\
&=&\left|\int_{\Pi_2(T)} (u_2(x_0',y)-u_2(x_0,y))\, dy\right|\nonumber\\
&\ge& \left\lfloor \frac{\varepsilon^{-1}\nu_2}{4}\right\rfloor \varepsilon \cdot \left(\frac{1}{17}-\frac{1}{23}\right)\nu_2\nonumber\,. 
\end{eqnarray}
This gives
\begin{equation*}
E_\varepsilon^{(p)}(u,\Psi_{i,k})\ge \left(\frac{1}{17}-\frac{1}{23}\right)^{p}   \left\lfloor \frac{\varepsilon^{-1}\nu_2}{4}\right\rfloor   \varepsilon \nu_1^{ 1 - p} \nu_2^p  \ge \frac{1}{16\cdot 80^p}  \nu_1^{ 1 - p} \nu_2^{p+1} 
\end{equation*}
 because of $\varepsilon \nu_2^{-1} \le \frac{1}{100}$. 
\end{proof}

\subsection{Proof of Theorem \ref{thm-lower-bound}}\label{subsec:proofofthreewell}
We are now ready to conclude Theorem \ref{thm-lower-bound}. 
\begin{proof}[Proof of Theorem \ref{thm-lower-bound}]
Let us define
$$
Y:=\{ (i,k)\,;\, i\in \Phi_2,k\in U_i\}\,.
$$
Then by the definition of $\Phi_2$ and Lemma \ref{lem-def-vi} we get for any $i\in \Phi_2$:
$$
\# U_i \ge \frac{1}{2}\cdot \# V_i \ge \frac{1}{ 24}\nu_2^{-1}\,.
$$
Therefore Lemma \ref{lem-def-Ui-Phi2} allows us to deduce
\begin{equation*}
\# Y\ge \# \Phi_2\cdot \frac{1}{ 24}\nu_2^{-1} \ge \frac{1}{2} \nu_1^{-1}\cdot  \frac{1}{ 24}\nu_2^{-1}=\frac{1}{ 48} \nu_1^{-1} \nu_2^{-1} \,.
\end{equation*}
Moreover, Lemma~\ref{lem-def-vi} guarantees that $\{ \Psi_{i,k}\}_{(i,k)\in Y}$ is a disjoint family of rectangles.
By Corollary~\ref{cor:energyPsiik} and the previous estimate we hence conclude
\begin{eqnarray*}
  E_\varepsilon^{(p)}(u,\Omega)
&\ge&\sum_{(i,k)\in Y}E_\varepsilon^{(p)}(u,\Psi_{i,k})\\
&\ge& \# Y\cdot \frac{1}{16\cdot 80^p}  \nu_1^{ 1 - p} \nu_2^{p+1} \\
&\ge& \frac{1}{ 768\cdot 80^p}  \nu_1^{-p}  \nu_2^{p}\,.
\end{eqnarray*}
This estimate becomes optimal if one chooses $\nu_1$ as small as possible and $\nu_2$ as large as possible, respectively.

In view of \eqref{eq:possiblechoicesnu_1} and Lemma~\ref{lem-def-Ui-Phi2}, we choose the parameters $ \nu_1 =  26  \cdot 4000 C E_\varepsilon^{(p)}(u,\Omega)^{1/p}    $ and  $ \nu_2 = \frac{2}{5 \cdot320 \cdot 200^p C^p } \frac{\varepsilon}{E_\varepsilon^{(p)}(u,\Omega) }$ and leading to
\begin{eqnarray*}
 E_\varepsilon^{(p)}(u,\Omega)\geq \left(  \frac{1}{ 768\cdot 2080^p \cdot 4000^p C^p}  \left( \frac{2}{5 \cdot 320 \cdot 200^p C^p } \right)^p \right)^{1/(p+2)} \varepsilon^{\frac{p}{p+2}}  \,.
\end{eqnarray*}

Therefore we conclude Theorem \ref{thm-lower-bound}. 
\end{proof}

\begin{remark}[Compatibility of the choice of $\nu_1$ and $\nu_2$ in the proof of Theorem~\ref{thm-lower-bound}]\label{rem:compatiblityofassumptions}
Let us note that the choice $ \nu_1 = 26 \cdot 4000 C E_\varepsilon^{(p)}(u,\Omega)^{1/p}    $ and  $ \nu_2 = \frac{2}{5 \cdot320 \cdot 200^p C^p } \frac{\varepsilon}{E_\varepsilon^{(p)}(u,\Omega) }$ in the preceding proof is
compatible with all the assumptions that we made before. In order to do this we use the following notations
$$
a:=26\cdot4000C,
\qquad
b:=\frac{2}{5\cdot320\cdot200^pC^p}.
$$

The assumptions that we made throughout Section \ref{sec:proofs_threewell} are satisfied if
$$
\begin{gathered}
0<\varepsilon\le\frac{1}{20},
\qquad
0<E_\varepsilon^{(p)}(u,\Omega)\le
\min\left\{1,\frac{1}{600\cdot(200C)^p\cdot10\cdot11^p}\right\},
\\
0<\nu_1<\frac{1}{110},
\qquad
\nu_1\ge2500\varepsilon\,,\qquad \varepsilon<\frac{11^{1-p}}{10}\,,
\\
\frac{500(6030+6190C)}{80}(E_\varepsilon^{(p)}(u,\Omega))^{1/p}
\le26\cdot4000C (E_\varepsilon^{(p)}(u,\Omega))^{1/p}
\le\nu_1
\le125\cdot4000C(E_\varepsilon^{(p)}(u,\Omega))^{1/p}\,,
\\
\varepsilon\le\nu_2
\le b\frac{\varepsilon}{E_\varepsilon^{(p)}(u,\Omega)}\,,
\qquad
\frac{\varepsilon}{\nu_2}\le\frac{1}{100}\,,\quad \text{ and } \quad 2\lfloor\varepsilon^{-1}\nu_2\rfloor
\le\lfloor\varepsilon^{-1}\rfloor+1\,.
\end{gathered}
$$
Here we used that $\nu_1\ge2500\varepsilon$  implies $\nu_1\ge500\varepsilon$ and
$\nu_1\ge12\varepsilon$ as well.

Furthermore we define
$$
E_*:=
\min\left\{
1,\,
(110a)^{-p},\,
\frac{1}{600\cdot(200C)^p\cdot10\cdot11^p},\,
\frac{b}{100}
\right\}.
$$
If $E_\varepsilon^{(p)}(u,\Omega)\ge E_*$, the lower bound in Theorem \ref{thm-lower-bound} holds
immediately for sufficiently small $\varepsilon$.
We therefore assume that $E_\varepsilon^{(p)}(u,\Omega)<E_*$.

Then the definition of $E_*$ and the choice of $\nu_1$ and $\nu_2$ in the proof of Theorem \ref{thm-lower-bound} imply
$$
\nu_1<\frac{1}{110},
\qquad
\frac{\varepsilon}{\nu_2}=\frac{E_\varepsilon^{(p)}(u,\Omega)}{b}<\frac{1}{100}\,.
$$
Moreover, since $C>1$, we have
$$
\frac{500(6030+6190C)}{80}
\le26\cdot4000C
\le125\cdot4000C\,.
$$
Thus, the required bounds on $\nu_1$ in terms of $(E_\varepsilon^{(p)}(u,\Omega))^{1/p}$
hold true.

Finally, Remark \ref{rem:epsilonlowerbound} yields
$$
(E_\varepsilon^{(p)}(u,\Omega))\ge\frac{10}{11C}\varepsilon
$$
for sufficiently small $\varepsilon$.
Since $E_\varepsilon^{(p)}(u,\Omega)\le1$ and $p\ge1$, this implies
$$
\nu_1=a(E_\varepsilon^{(p)}(u,\Omega))^{1/p}
\ge aE_\varepsilon^{(p)}(u,\Omega)
\ge\frac{26\cdot4000\cdot10}{11}\varepsilon
\ge2500\varepsilon\,.
$$
It also gives
$$
\nu_2=b\frac{\varepsilon}{E_\varepsilon^{(p)}(u,\Omega)}
\le\frac{11C}{10}b
\le\frac{11}{1600000}<\frac12
$$
which in turn yields
$$
2\lfloor\varepsilon^{-1}\nu_2\rfloor
\le\lfloor\varepsilon^{-1}\rfloor+1\,.
$$
Hence all the required conditions are indeed satisfied.
\end{remark}

\section{Remarks on matching upper bound constructions}
\label{sec:upper}
In this section, we discuss the sharpness of the lower bound in Theorem~\ref{thm-lower-bound}
by recalling the iterated branching constructions in \cite{RT23a}.
\begin{figure}[t]
  \centering
    \resizebox{\textwidth}{!}{%
  \begin{minipage}[t]{0.6\textwidth}
     \vspace{0pt}
    \centering
 \includegraphics{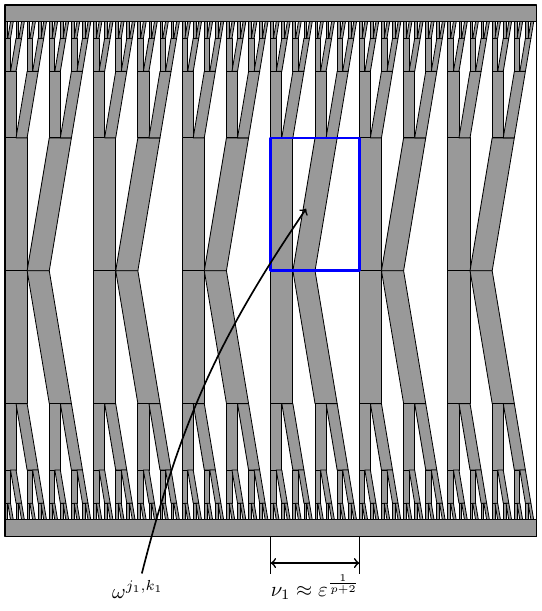}
  \end{minipage}
 \hfill
  \begin{minipage}[t]{0.6\textwidth}
     \vspace{0pt}
    \centering
 \includegraphics{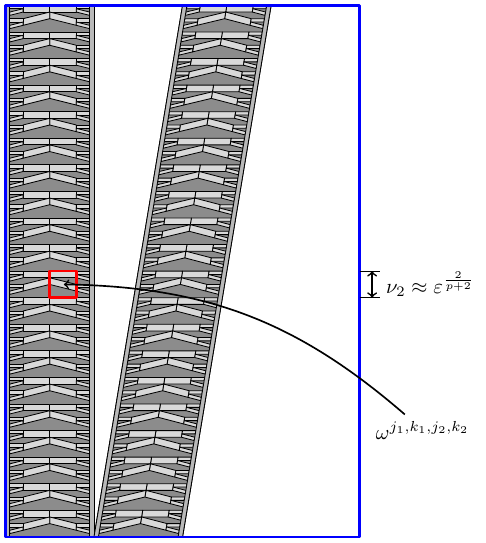}
  \end{minipage}
    }
\caption{
The figure shows a second-order branching construction as it was carried out in \cite{RT23a}.
The left picture represents a first-order branching construction for the
coarsest layer that oscillates on the length scale $\nu_1$ in the $e_1$-direction. More specifically,
the first-order construction $u^{(1)}$ in Subsection~\ref{firstorderconstruction} satisfies $\nabla u^{(1)} \approx K_1$ in the white parts, and $\nabla u^{(1)} \approx J_1$ in the parts highlighted in dark gray, respectively.
 As elastic energy is paid in the latter parts, further branching constructions are added in these phases with oscillations in the $e_2$-direction such that $\nabla u^{(2)} \approx \diag(-1,\pm 1)$.
This happens on a smaller length scale $\nu_2$ and is visualized in the right picture.
}
\label{fig:branchingsecondorder}
\end{figure}

Following \cite{RT23a}, let us briefly summarize the construction for the associated upper bounds that recover the $\varepsilon^{p/(p+1)}$ and $\varepsilon^{p/(p+2)}$-scaling, respectively.
As visualized in Figure~\ref{fig:branchingsecondorder}, we introduce two length scales $\nu_1$ and $\nu_2$ with $\lim\limits_{\varepsilon \to 0} \nu_2 \nu_{1}^{-1} = 0$.
\subsection{First-order branching}\label{firstorderconstruction}
As a preliminary step, let us describe a branching construction \linebreak $u^{(1)} \colon (0,1)^2 \to \R^2$ for the wells $K_1 = \diag(1,0)$ and $J_1 = \diag(-1,0)$, see  \eqref{eq:rankoneconnections}, such that $u^{(1)} = 0$ on $\partial \Omega$.
As visualized in the left picture of Figure~\ref{fig:branchingsecondorder},
the competitor is derived by a self-similar construction via building blocks $\omega^{j_1,k_1}$. Here, the integers $j_1$ and $k_1$ are the labels for the vertical and horizontal positions of the blocks, respectively. 
The white parts in Figure~\ref{fig:branchingsecondorder} correspond to the phases, where $\nabla u^{(1)} \approx K_1$, whereas in the dark gray parts the gradient is close to $J_1$ (and hence far away from the wells in \eqref{eq:wells}).
As shown in \cite[Lemma~3.1]{RT23a}, the construction satisfies $\dist( \nabla u^{(1)} , \{ K_1, J_1 \} )  \lesssim \ell_{j_1} h_{j_1}^{-1}$ on every building block $\omega^{j_1,k_1}$,
where the width $\ell_{j_1}$ and the height $h_{j_1}$ of building blocks are given as
\begin{align*}
	\ell_{j_1} = \frac{1}{2^{j_1} N_1} \quad \text{and} \quad  
h_{j_1} =\theta^{j_1}\frac{(1-\theta)}{2} \quad
\text{ for } \quad
	j_1=0,\dots,j^{\rm cut}_{1} ,\quad k_1=0,\dots, N_1 2^{j_1}-1
\end{align*}
such  that $\ell_{j_1} \leq h_{j_1}$ holds inside the blocks. More specifically, this condition would be trivially satisfied if $\theta = \frac{1}{2}$ and $N_1 \geq 4$.
For technical reasons, however, one needs to consider a slightly smaller $\theta$ and a small cut-off layer, ensuring  that  the energy over every building block $\omega^{j_1,k_1}$ is summable, see \eqref{eq:firstorderenergycont} below.
Hence, $j^{\rm cut}_{1} $ is the last index, for which $\ell_{j_1} \leq h_{j_1}$.
As shown in \cite[Lemma~3.2]{RT23a}, this allows for a negligible energy contribution of
the cut-off layer, and we refer to the latter article for a rigorous treatment of this layer.
 Further, the length scale $\nu_1$ is related to the number of building blocks $N_1$ via the relation  $N_1  = \lceil \nu_1^{-1} \rceil  $, and 
the energy contributions on every block $\omega^{j_1,k_1}$ are given as
\begin{align}\label{eq:firstorderenergyestimate}
\int_{\omega^{j_1,k_1}} \dist^p(\nabla u^{(1)}, \{K_1,J_1\}) dx \lesssim \ell_{j_1}^{p+1} h_{j_1}^{1-p} \quad \text{ and } \quad \vert D^2 u^{(1)} \vert (\omega^{j_1,k_1}) \lesssim h_{j_1},
\end{align} see \cite[Lemma~3.2]{RT23a}.
If we assumed that the energy wells were given by $\{K_1, J_1 \}$, the total energy contribution for a first-order branching 
would be
 \begin{align}\label{eq:firstorderenergycont}
     \sum_{j_1=0}^{\infty} N_1 2^{j_1}  \left(     \frac{\ell_{j_1}^{p+1}}{h_{j_1}^{p-1}} + \varepsilon h_{j_1} \right)   \lesssim       \sum_{j_1=0}^{\infty} N_1 2^{j_1}  \left(     \frac{2^{-j_1(p+1)} }{ N_1^{p+1} \theta^{j_1(p-1)}} + \varepsilon \theta^{j_1} \right)  \lesssim \nu_1^{p} + \varepsilon \nu_1^{-1}
 \end{align}
 as long as  $\theta \in(2^{-p/(p-1)},1/2)$ if $p>1$ and $\theta \in (0,1/2)$ if $p=1$, respectively.  The optimal length scale is hence given by $\nu_1 = \varepsilon^{1/(p+1)}$, yielding an upper bound with $\varepsilon^{p/(p+1)}$-scaling. Note that this does not correspond to the length scale $\nu_1$ in Figure~\ref{fig:branchingsecondorder} as the length scale $\nu_1$ changes for a second order branching construction. This is discussed in the next subsection, following \cite[Appendix~A]{RT23a}.
 
 \subsection{Second-order branching}\label{secondorderconstruction}
Since elastic energy is paid if $\nabla u^{(1)} \approx J_1$, one adds further branching constructions $v^{(j_1,k_1)}$  to $u^{(1)}$ in the parts of $\omega^{j_1,k_1}$ which are highlighted in dark gray, for every $j_1=0,\dots,j^{\rm cut}_{1} $ and $ k_1=0,\dots, N_1 2^{j_1}-1$, see the right picture in Figure~\ref{fig:branchingsecondorder} for an example of such a building block.
This time, the compatibility direction is $e_2$ instead of $e_1$, and $\nabla v^{(j_1,k_1)} $ oscillates between the wells $ \diag(0,-1)$ and $ \diag(0,1)$.
Note that every building block $\omega^{j_1,k_1}$ includes two regions, where $\nabla u^{(1)} \approx J_1$, and one needs to add
 branching constructions in both regions (the dark grey parts in the left picture).
As both energy contributions are comparable, we only focus on one phase, generating the blocks
$\omega^{j_1,k_1,j_2,k_2}$. On this block, the gradient of the resulting second-order construction $u^{(2)}\colon (0,1)^2 \to \R^2$ oscillates between the wells $K_2$ and $K_3$.
The width and height of these blocks (red rectangle in the picture) are given as
\begin{align*}
	\ell_{  j_2,j_1  } = \frac{h_{j_1}}{2^{j_2} N_2} \quad \text{and} \quad  
h_{  j_2,j_1  } =\theta^{j_2}\frac{\ell_{j_1}(1-\theta)}{2} \quad \text{for} \quad
	j_2=0,\dots,j^{\rm cut}_{2}  ( j_1 )  ,\ \  k_2=0,\dots, N_2(j_1) 2^{j_2}-1.
\end{align*}
As in the first-order construction, the energy contribution of the cut-off layer is sufficiently small, and,
since $\nu_2 \ll \nu_1$, the choice $$N_2(j_1)  =  \lceil (2\theta)^{j_1} \nu_2^{-1} \rceil  >  \frac{4 (2\theta)^{j_1}  (1-\theta)}{2} \lceil \nu_1^{-1}\rceil = \frac{4 (2\theta)^{j_1}  (1-\theta)}{2} N_1 = \frac{4 h_{j_1}}{\ell_{j_1}} \geq 4$$
ensures that every block $\omega^{j_1,k_1}$ can be filled with further building blocks and a branching construction. The integer $N_2$ thus depends on $j_1$. 
Besides the energy estimates \eqref{eq:firstorderenergyestimate}, which result from the first-order construction,
we hence also need to take the contributions 
\begin{align*}\label{eq:secondorderenergyestimate}
\int_{\omega^{j_1,k_1,j_2,k_2}} \dist^p(\nabla u^{(2)}, \mathscr{K}) dx \lesssim \ell_{{  j_2,j_1  }}^{p+1} h_{{  j_2,j_1  }}^{1-p} \quad \text{ and } \quad \vert D^2 u^{(2)} \vert (\omega^{j_1,k_1,j_2,k_2}) \lesssim h_{{  j_2,j_1  }}
\end{align*} 
into account.
By summing over all building blocks, we thus have to bound
\begin{align*}
        \sum_{j_1=0}^{\infty} N_1 2^{j_1}  \left(     \frac{\ell_{j_1}^{p+1}}{h_{j_1}^{p-1}} + \varepsilon h_{j_1} \right) +   \sum_{j_1=0}^{ j_1^{\rm cut}} \sum_{k_1=0}^{ N_1 2^{j_1}-1} \sum_{j_2=0}^{ j_2^{\rm cut}(j_1)}  N_2 2^{j_2}  \left(      \frac{\ell_{j_2,j_1}^{p+1}}{h_{j_2,j_1}^{p-1}} + \varepsilon h_{j_2,j_1}  \right)  .
\end{align*}
The former term was analyzed in \eqref{eq:firstorderenergycont},
and the latter term satisfies
\begin{align*}
       & \quad \  \sum_{j_1=0}^{ j_1^{\rm cut}} \sum_{k_1=0}^{ N_1 2^{j_1}-1} \sum_{j_2=0}^{ j_2^{\rm cut}(j_1)}  N_2 2^{j_2}  \left(      \frac{\ell_{j_2,j_1}^{p+1}}{h_{j_2,j_1}^{p-1}} + \varepsilon h_{j_2,j_1}  \right) \\
   &   \le  \sum_{j_1=0}^{ j_1^{\rm cut}} \sum_{k_1=0}^{ N_1 2^{j_1}-1} \sum_{j_2=0}^{ j_2^{\rm cut}(j_1)}   \left(       N_1^{p-1} N_2^{-p} \frac{ 2^{j_1(p-1)} 2^{-j_2 p}}{ \theta^{- j_1(p+1)} \theta^{ j_2(p-1)}  } + \varepsilon (2\theta)^{j_2} \frac{N_2}{2^{j_1} N_1} \right) \\
   &   \lesssim   \nu_1^{-p} \nu_2^{p} + \varepsilon \nu_2^{-1},
\end{align*}
where we have used that $\theta \in (2^{-p/(p-1)},1/2)$  for $p>1$ and $\theta\in (0,1/2)$ for $p=1$ as well as $N_2(j_1)\le 2(2\theta)^{j_1}\nu_2^{-1}$ for every $0\le j_1\le j_1^{\rm cut}$. 
As $\nu_2 \ll \nu_1$, one has to optimize $ \nu_1^p + \nu_1^{-p} \nu_2^{p} + \varepsilon \nu_2^{-1}$,
and the choices $\nu_1 = \varepsilon^{\frac{1}{p+2}}$ and $\nu_2 = \varepsilon^{\frac{2}{p+2}}$ hence lead to the energy scaling $\varepsilon^{\frac{p}{p+2}}$.

\subsection*{Acknowledgements}
All authors gratefully acknowledge support by the Deutsche Forschungsgemeinschaft (DFG, German Research Foundation) through CRC 1720 -- 539309657. L.M.\ and A.R.\ further gratefully acknowledge support by the Deutsche Forschungsgemeinschaft (DFG, German Research Foundation) under Germany's Excellence Strategy -- EXC-2047/1 -- 390685813.  \\
 Figure~\ref{fig:branchingsecondorder} was created with the assistance of ChatGPT and subsequently revised and suitably adapted.

\printbibliography

@article{ChanConti2015,
  author       = {Chan, Allan and Conti, Sergio},
  title        = {Energy scaling and branched microstructures in a model for shape-memory alloys
                  with {$\mathrm{SO}(2)$} invariance},
  journaltitle = {Mathematical Models and Methods in Applied Sciences},
  volume       = {25},
  number       = {6},
  date         = {2015},
  pages        = {1091--1124},
  doi          = {10.1142/S0218202515500281},
  issn         = {0218-2025},
  mrnumber     = {3325049},
  mrclass      = {49J45 (35Q74 74B20)},
  mrreviewer   = {Antoine Gloria},
}

@book{Bhat,
  author       = {Bhattacharya, Kaushik},
  title        = {Microstructure of martensite},
  subtitle     = {Why it forms and how it gives rise to the shape-memory effect},
  series       = {Oxford Series on Materials Modelling},
  publisher    = {Oxford University Press},
  location     = {Oxford},
  number       = {2},
  date         = {2003},
  pagetotal    = {xii+288},
  doi          = {10.1093/oso/9780198509349.001.0001},
  isbn         = {0-19-850934-0},
  mrnumber     = {2282631},
  mrclass      = {74-02 (49J45 74A50 74N15 82D30)},
  mrreviewer   = {Pilade Foti},
}

@incollection{M06,
  author       = {Müller, Stefan},
  title        = {Variational models for microstructure and phase transitions},
  editor       = {Hildebrandt, Stefan and Struwe, Michael},
  booktitle    = {Calculus of variations and geometric evolution problems},
  booksubtitle = {Lectures given at the 2nd session of the {Centro Internazionale Matematico
                  Estivo} ({C.I.M.E.}) held in {Cetraro}, {Italy}, June 15--22, 1996},
  series       = {Lecture Notes in Mathematics},
  publisher    = {Springer},
  location     = {Berlin and Heidelberg},
  number       = {1713},
  date         = {1999},
  pages        = {85--210},
  doi          = {10.1007/BFb0092670},
  isbn         = {3-540-65977-3},
  mrnumber     = {1731640},
  mrclass      = {49J45 (35A15 58E50 74B20 74N15)},
  mrreviewer   = {John M. Ball},
}

@book{Rindler,
  author       = {Rindler, Filip},
  title        = {Calculus of variations},
  series       = {Universitext},
  publisher    = {Springer},
  location     = {Cham},
  date         = {2018},
  pagetotal    = {xii+444},
  doi          = {10.1007/978-3-319-77637-8},
  isbn         = {978-3-319-77636-1},
  mrnumber     = {3821514},
  mrclass      = {49-01},
}

@incollection{R25micro,
  author       = {Rüland, Angkana},
  title        = {Microstructures in the modelling of shape-memory alloys: rigidity, flexibility
                  and scaling},
  editor       = {Bethuel, Fabrice and Orlandi, Giandomenico and Stroffolini, Bianca},
  booktitle    = {Variational and {PDE} methods in nonlinear science},
  booksubtitle = {{Cetraro}, {Italy} 2023},
  series       = {Lecture Notes in Mathematics},
  publisher    = {Springer},
  location     = {Cham},
  number       = {2366},
  date         = {2025},
  pages        = {83--144},
  doi          = {10.1007/978-3-031-87202-0_2},
  isbn         = {978-3-031-87201-3},
  mrnumber     = {4944781},
  mrclass      = {74M25},
}

@article{BellaKohn,
  author       = {Bella, Peter and Kohn, Robert V.},
  title        = {Wrinkles as the result of compressive stresses in an annular thin film},
  journaltitle = {Communications on Pure and Applied Mathematics},
  volume       = {67},
  number       = {5},
  date         = {2014},
  pages        = {693--747},
  doi          = {10.1002/cpa.21471},
  issn         = {0010-3640},
  mrnumber     = {3179665},
  mrclass      = {74K35 (74B20)},
  mrreviewer   = {Elvira Zappale},
}

@article{BellaKohn14,
  author       = {Bella, Peter and Kohn, Robert V.},
  title        = {Metric-induced wrinkling of a thin elastic sheet},
  journaltitle = {Journal of Nonlinear Science},
  volume       = {24},
  number       = {6},
  date         = {2014},
  pages        = {1147--1176},
  doi          = {10.1007/s00332-014-9214-9},
  issn         = {0938-8974},
  mrnumber     = {3275221},
  mrclass      = {74K35 (35Q74 49J45 74G65)},
  mrreviewer   = {Ciprian D. Coman},
}

@article{KnupferNolte18,
  author       = {Knüpfer, Hans and Nolte, Florian},
  title        = {Optimal shape of isolated ferromagnetic domains},
  journaltitle = {SIAM Journal on Mathematical Analysis},
  volume       = {50},
  number       = {6},
  date         = {2018},
  pages        = {5857--5886},
  doi          = {10.1137/18M1175719},
  issn         = {0036-1410},
  mrnumber     = {3878307},
  mrclass      = {49S05 (35B65 35J20 49Q10 78A30)},
  mrreviewer   = {Stefan Steinerberger},
}

@article{BallJames1987,
  author       = {Ball, John M. and James, Richard D.},
  title        = {Fine phase mixtures as minimizers of energy},
  journaltitle = {Archive for Rational Mechanics and Analysis},
  volume       = {100},
  number       = {1},
  date         = {1987},
  pages        = {13--52},
  doi          = {10.1007/BF00281246},
  issn         = {0003-9527},
  mrnumber     = {0906132},
  mrclass      = {80A15 (58E30 73B30)},
  mrreviewer   = {Renuka Datta},
}

@online{RTTZ25,
  ids          = {ARCTATCZ25},
  author       = {Rüland, Angkana and Tissot, Camillo and Tribuzio, Antonio and Zillinger,
                  Christian},
  title        = {On surface energies in scaling laws for singular perturbation problems for
                  martensitic phase transitions},
  date         = {2025},
  eprinttype   = {arxiv},
  eprint       = {2507.06773},
  eprintclass  = {math.AP},
  doi          = {10.48550/arXiv.2507.06773},
  url          = {https://arxiv.org/abs/2507.06773},
}

@article{Lorent01,
  author       = {Lorent, Andrew},
  title        = {An optimal scaling law for finite element approximations of a variational
                  problem with non-trivial microstructure},
  journaltitle = {ESAIM: Mathematical Modelling and Numerical Analysis},
  volume       = {35},
  number       = {5},
  date         = {2001},
  pages        = {921--934},
  doi          = {10.1051/m2an:2001143},
  issn         = {0764-583X},
  mrnumber     = {1866275},
  mrclass      = {74N15 (49J10 74B20 74S05)},
  mrreviewer   = {Matthias Wilhelm Winter},
}

@article{KM92,
  author       = {Kohn, Robert V. and Müller, Stefan},
  title        = {Branching of twins near an austenite—twinned-martensite interface},
  journaltitle = {Philosophical Magazine A},
  volume       = {66},
  number       = {5},
  date         = {1992},
  pages        = {697--715},
  doi          = {10.1080/01418619208201585},
  issn         = {0141-8610},
}

@article{KM94,
  author       = {Kohn, Robert V. and Müller, Stefan},
  title        = {Surface energy and microstructure in coherent phase transitions},
  journaltitle = {Communications on Pure and Applied Mathematics},
  volume       = {47},
  number       = {4},
  date         = {1994},
  pages        = {405--435},
  doi          = {10.1002/cpa.3160470402},
  issn         = {0010-3640},
  mrnumber     = {1272383},
  mrclass      = {73B99 (49Q10 73B30 73S10 73V25 80A22)},
  mrreviewer   = {J. Saint Jean Paulin},
}

@article{CO12,
  author       = {Capella, Antonio and Otto, Felix},
  title        = {A quantitative rigidity result for the cubic-to-tetragonal phase transition in
                  the geometrically linear theory with interfacial energy},
  journaltitle = {Proceedings of the Royal Society of Edinburgh Section A: Mathematics},
  volume       = {142},
  number       = {2},
  date         = {2012},
  pages        = {273--327},
  doi          = {10.1017/S0308210510000478},
  issn         = {0308-2105},
  mrnumber     = {2911169},
  mrclass      = {74A50 (35Q74 74B15 74N15)},
  mrreviewer   = {Cesare Davini},
}

@article{CO09,
  author       = {Capella, Antonio and Otto, Felix},
  title        = {A rigidity result for a perturbation of the geometrically linear three-well
                  problem},
  journaltitle = {Communications on Pure and Applied Mathematics},
  volume       = {62},
  number       = {12},
  date         = {2009},
  pages        = {1632--1669},
  doi          = {10.1002/cpa.20297},
  issn         = {0010-3640},
  mrnumber     = {2569073},
  mrclass      = {82D20 (74G65 82B26)},
  mrreviewer   = {Georg K. Dolzmann},
}

@article{KKO13,
  author       = {Knüpfer, Hans and Kohn, Robert V. and Otto, Felix},
  title        = {Nucleation barriers for the cubic-to-tetragonal phase transformation},
  journaltitle = {Communications on Pure and Applied Mathematics},
  volume       = {66},
  number       = {6},
  date         = {2013},
  pages        = {867--904},
  doi          = {10.1002/cpa.21448},
  issn         = {0010-3640},
  mrnumber     = {3043384},
  mrclass      = {74N20 (74G65)},
  mrreviewer   = {Xiaofeng Ren},
}

@article{KO19,
  author       = {Knüpfer, Hans and Otto, Felix},
  title        = {Nucleation barriers for the cubic-to-tetragonal phase transformation in the
                  absence of self-accommodation},
  journaltitle = {ZAMM -- Journal of Applied Mathematics and Mechanics / Zeitschrift für
                  Angewandte Mathematik und Mechanik},
  volume       = {99},
  number       = {2},
  date         = {2019},
  eid          = {e201800179},
  doi          = {10.1002/zamm.201800179},
  issn         = {0044-2267},
  mrnumber     = {3917631},
  mrclass      = {74N05 (74B05)},
}

@article{KK11,
  author       = {Knüpfer, Hans and Kohn, Robert V.},
  title        = {Minimal energy for elastic inclusions},
  journaltitle = {Proceedings of the Royal Society A: Mathematical, Physical and Engineering
                  Sciences},
  volume       = {467},
  number       = {2127},
  date         = {2011},
  pages        = {695--717},
  doi          = {10.1098/rspa.2010.0316},
  issn         = {1364-5021},
  mrnumber     = {2765222},
  mrclass      = {74G65 (49J45 74B05)},
  mrreviewer   = {Mircea Bîrsan},
}

@article{AKKR24,
  author       = {Akramov, Ibrokhimbek and Knüpfer, Hans and Kružík, Martin and Rüland, Angkana},
  title        = {Minimal energy for geometrically nonlinear elastic inclusions in two dimensions},
  journaltitle = {Proceedings of the Royal Society of Edinburgh Section A: Mathematics},
  volume       = {154},
  number       = {3},
  date         = {2024},
  pages        = {769--792},
  doi          = {10.1017/prm.2023.36},
  issn         = {0308-2105},
  mrnumber     = {4746501},
  mrclass      = {74N15 (74B20)},
  mrreviewer   = {Abderrezak Ghezal},
}

@article{RT23,
  author       = {Rüland, Angkana and Tribuzio, Antonio},
  title        = {On scaling laws for multi-well nucleation problems without gauge invariances},
  journaltitle = {Journal of Nonlinear Science},
  volume       = {33},
  number       = {2},
  date         = {2023},
  eid          = {25},
  doi          = {10.1007/s00332-022-09879-6},
  issn         = {0938-8974},
  mrnumber     = {4530307},
  mrclass      = {74N05 (49J45 49Q10 74N15 82C26)},
}

@article{RT22,
  author       = {Rüland, Angkana and Tribuzio, Antonio},
  title        = {On the energy scaling behaviour of a singularly perturbed {Tartar} square},
  journaltitle = {Archive for Rational Mechanics and Analysis},
  volume       = {243},
  number       = {1},
  date         = {2022},
  pages        = {401--431},
  doi          = {10.1007/s00205-021-01729-1},
  issn         = {0003-9527},
  mrnumber     = {4359455},
  mrclass      = {49J45 (35Q74)},
  mrreviewer   = {Francesco Maddalena},
}

@article{RT23a,
  author       = {Rüland, Angkana and Tribuzio, Antonio},
  title        = {On the energy scaling behaviour of singular perturbation models with prescribed
                  {Dirichlet} data involving higher order laminates},
  journaltitle = {ESAIM: Control, Optimisation and Calculus of Variations},
  volume       = {29},
  date         = {2023},
  eid          = {68},
  doi          = {10.1051/cocv/2023047},
  issn         = {1292-8119},
  mrnumber     = {4626324},
  mrclass      = {35B25 (35B36 74N15)},
}

@article{IKRTZ26,
  author       = {Indergand, Roman and Kochmann, Dennis and Rüland, Angkana and Tribuzio, Antonio
                  and Zillinger, Christian},
  title        = {On a {$T_3$}-structure in geometrically linearized elasticity: qualitative and
                  quantitative analysis and numerical simulations},
  journaltitle = {Mathematical Models and Methods in Applied Sciences},
  volume       = {36},
  number       = {4},
  date         = {2026},
  pages        = {887--940},
  doi          = {10.1142/S021820252650017X},
  issn         = {0218-2025},
  mrnumber     = {5041485},
  mrclass      = {74N15 (74A50 74B99)},
}

@article{L06,
  author       = {Lorent, Andrew},
  title        = {The two-well problem with surface energy},
  journaltitle = {Proceedings of the Royal Society of Edinburgh Section A: Mathematics},
  volume       = {136},
  number       = {4},
  date         = {2006},
  pages        = {795--805},
  doi          = {10.1017/S030821050000473X},
  issn         = {0308-2105},
  mrnumber     = {2250447},
  mrclass      = {74G65 (49J10 74N99 82B24)},
  mrreviewer   = {Georg K. Dolzmann},
}

@article{RT24,
  author       = {Rüland, Angkana and Tribuzio, Antonio},
  title        = {On the scaling of the cubic-to-tetragonal phase transformation with displacement
                  boundary conditions},
  journaltitle = {Journal of Elasticity},
  volume       = {156},
  number       = {3},
  date         = {2024},
  pages        = {837--875},
  doi          = {10.1007/s10659-024-10075-8},
  issn         = {0374-3535},
  mrnumber     = {4795070},
  mrclass      = {74B10 (35B25 74N15)},
}

@article{MR26,
  author       = {Machill, Lennart and Rüland, Angkana},
  title        = {The energy scaling behaviour of singular perturbation models of staircase type
                  in linearized elasticity for higher order laminates},
  journaltitle = {Archive for Rational Mechanics and Analysis},
  volume       = {250},
  number       = {5},
  date         = {2026},
  eid          = {80},
  doi          = {10.1007/s00205-026-02228-x},
  issn         = {0003-9527},
  mrnumber     = {5120895},
  mrclass      = {74N15 (42B05 74B05 74G55)},
}

@article{CKZ17,
  author       = {Conti, Sergio and Klar, Matthias and Zwicknagl, Barbara},
  title        = {Piecewise affine stress-free martensitic inclusions in planar nonlinear
                  elasticity},
  journaltitle = {Proceedings of the Royal Society A: Mathematical, Physical and Engineering
                  Sciences},
  volume       = {473},
  number       = {2203},
  date         = {2017},
  eid          = {20170235},
  doi          = {10.1098/rspa.2017.0235},
  issn         = {1364-5021},
  mrnumber     = {3685479},
  mrclass      = {74B20},
  mrreviewer   = {Georg K. Dolzmann},
}

@article{CDPRZZ20,
  author       = {Cesana, Pierluigi and Della Porta, Francesco and Rüland, Angkana and Zillinger,
                  Christian and Zwicknagl, Barbara},
  title        = {Exact constructions in the (non-linear) planar theory of elasticity: from
                  elastic crystals to nematic elastomers},
  journaltitle = {Archive for Rational Mechanics and Analysis},
  volume       = {237},
  number       = {1},
  date         = {2020},
  pages        = {383--445},
  doi          = {10.1007/s00205-020-01511-9},
  issn         = {0003-9527},
  mrnumber     = {4090470},
  mrclass      = {74B20 (74G05)},
  mrreviewer   = {Giuseppe Saccomandi},
}

@article{GRTZ25,
  author       = {Ginster, Janusz and Rüland, Angkana and Tribuzio, Antonio and Zwicknagl, Barbara},
  title        = {On the effect of geometry on scaling laws for a class of martensitic phase
                  transformations},
  journaltitle = {Annales de l'Institut Henri Poincaré C, Analyse non linéaire},
  volume       = {43},
  number       = {6},
  date         = {2026},
  pages        = {1299--1338},
  doi          = {10.4171/aihpc/163},
  issn         = {0294-1449},
  mrnumber     = {5123823},
  mrclass      = {74N15 (35B25 74B10 74B20)},
}

@article{CDKZ21,
  author       = {Conti, Sergio and Diermeier, Johannes and Koser, Melanie and Zwicknagl, Barbara},
  title        = {Asymptotic self-similarity of minimizers and local bounds in a model of
                  shape-memory alloys},
  journaltitle = {Journal of Elasticity},
  volume       = {147},
  number       = {1--2},
  date         = {2021},
  pages        = {149--200},
  doi          = {10.1007/s10659-021-09862-4},
  issn         = {0374-3535},
  mrnumber     = {4368614},
  mrclass      = {74N15 (49J10 49N60 74G65)},
  mrreviewer   = {Song Jiang},
}

@article{C00,
  author       = {Conti, Sergio},
  title        = {Branched microstructures: scaling and asymptotic self-similarity},
  journaltitle = {Communications on Pure and Applied Mathematics},
  volume       = {53},
  number       = {11},
  date         = {2000},
  pages        = {1448--1474},
  doi          = {10.1002/1097-0312(200011)53:11<1448::AID-CPA6>3.0.CO;2-C},
  issn         = {0010-3640},
  mrnumber     = {1773416},
  mrclass      = {74G65 (49Q20 74N15)},
  mrreviewer   = {Rustum Choksi},
}

@article{Lorent09,
  author       = {Lorent, Andrew},
  title        = {The regularisation of the {N}-well problem by finite elements and by singular
                  perturbation are scaling equivalent in two dimensions},
  journaltitle = {ESAIM: Control, Optimisation and Calculus of Variations},
  volume       = {15},
  number       = {2},
  date         = {2009},
  pages        = {322--366},
  doi          = {10.1051/cocv:2008039},
  issn         = {1292-8119},
  mrnumber     = {2513089},
  mrclass      = {74N15 (49J10 49M25 74G65)},
  mrreviewer   = {Andrzej Trzęsowski},
}

@article{C99,
  author       = {Chipot, Michel},
  title        = {The appearance of microstructures in problems with incompatible wells and their
                  numerical approach},
  journaltitle = {Numerische Mathematik},
  volume       = {83},
  number       = {3},
  date         = {1999},
  pages        = {325--352},
  doi          = {10.1007/s002110050452},
  issn         = {0029-599X},
  mrnumber     = {1714946},
  mrclass      = {65K10 (49M25 74G65 74M25)},
  mrreviewer   = {Tomáš Roubíček},
}

@incollection{CC14,
  author       = {Chan, Allan and Conti, Sergio},
  title        = {Energy scaling and domain branching in solid-solid phase transitions},
  editor       = {Griebel, Michael},
  booktitle    = {Singular phenomena and scaling in mathematical models},
  publisher    = {Springer},
  location     = {Cham},
  date         = {2014},
  pages        = {243--260},
  doi          = {10.1007/978-3-319-00786-1_11},
  isbn         = {978-3-319-00785-4},
  mrnumber     = {3205044},
  mrclass      = {74N15 (49J10)},
}

@article{Anastasija26,
  author       = {Ginster, Janusz and Pešić, Anastasija and Zwicknagl, Barbara},
  title        = {Nonlinear interpolation inequalities with fractional {Sobolev} norms and pattern
                  formation in biomembranes},
  journaltitle = {Calculus of Variations and Partial Differential Equations},
  volume       = {65},
  number       = {2},
  date         = {2026},
  eid          = {44},
  doi          = {10.1007/s00526-025-03172-6},
  issn         = {0944-2669},
  mrnumber     = {5015177},
  mrclass      = {46E35 (47J20 49J05 49S05 74K15)},
}

@article{CDZ17,
  author       = {Conti, Sergio and Diermeier, Johannes and Zwicknagl, Barbara},
  title        = {Deformation concentration for martensitic microstructures in the limit of low
                  volume fraction},
  journaltitle = {Calculus of Variations and Partial Differential Equations},
  volume       = {56},
  number       = {1},
  date         = {2017},
  eid          = {16},
  doi          = {10.1007/s00526-016-1097-1},
  issn         = {0944-2669},
  mrnumber     = {3597590},
  mrclass      = {49J45 (26B30 49Q20 74C05 74G65 74N15)},
  mrreviewer   = {Matteo Negri},
}

@article{CoKoOl24,
  author       = {Conti, Sergio and Kohn, Robert V. and Misiats, Oleksandr},
  title        = {An energy minimization approach to twinning with variable volume fraction},
  journaltitle = {Journal of Elasticity},
  volume       = {155},
  number       = {1--5},
  date         = {2024},
  pages        = {269--303},
  doi          = {10.1007/s10659-022-09952-x},
  issn         = {0374-3535},
  mrnumber     = {4774239},
  mrclass      = {74N15 (49J35 74B20)},
}

@online{PF25,
  author       = {Piemontese-Fischer, Noah},
  title        = {The energy scaling behavior of a class of incompatible two-well problems},
  date         = {2025},
  eprinttype   = {arxiv},
  eprint       = {2512.12014},
  eprintclass  = {math.AP},
  doi          = {10.48550/arXiv.2512.12014},
  url          = {https://arxiv.org/abs/2512.12014},
}

@unpublished{MRP26,
  author       = {Machill, Lennart and Piemontese-Fischer, Noah and Rüland, Angkana},
  title        = {A degenerate two-well problem related to quadrature domains and {Hele-Shaw}
                  flows},
  date         = {2026},
  note         = {In preparation},
}

@article{TZ24,
  author       = {Tribuzio, Antonio and Zemas, Konstantinos},
  title        = {Energy barriers for boundary nucleation in a two-well model without gauge
                  invariances},
  journaltitle = {Calculus of Variations and Partial Differential Equations},
  volume       = {64},
  number       = {1},
  date         = {2025},
  eid          = {11},
  doi          = {10.1007/s00526-024-02850-1},
  issn         = {0944-2669},
  mrnumber     = {4828912},
  mrclass      = {74N05 (49Q10)},
}

@article{SavinValdinoci12,
  author       = {Savin, Ovidiu and Valdinoci, Enrico},
  title        = {{$\Gamma$}-convergence for nonlocal phase transitions},
  journaltitle = {Annales de l'Institut Henri Poincaré C, Analyse non linéaire},
  volume       = {29},
  number       = {4},
  date         = {2012},
  pages        = {479--500},
  doi          = {10.1016/j.anihpc.2012.01.006},
  issn         = {0294-1449},
  mrnumber     = {2948285},
  mrclass      = {35B27 (35J20)},
  mrreviewer   = {Alexander A. Pankov},
}

@online{Heilmann25,
  author       = {Heilmann, Tim},
  title        = {{$\Gamma$}-convergence for nonlocal phase transitions involving the {$H^{1/2}$}
                  norm},
  date         = {2025},
  eprinttype   = {arxiv},
  eprint       = {2507.11054},
  eprintclass  = {math.AP},
  doi          = {10.48550/arXiv.2507.11054},
  url          = {https://arxiv.org/abs/2507.11054},
}

@online{HeilmannFusco26,
  author       = {Fusco, Giuliana and Heilmann, Tim},
  title        = {{$\Gamma$}-convergence for nonlocal phase transitions involving the {$H^{1/2}$}
                  norm and surfactants},
  date         = {2026},
  eprinttype   = {arxiv},
  eprint       = {2603.09690},
  eprintclass  = {math.AP},
  doi          = {10.48550/arXiv.2603.09690},
  url          = {https://arxiv.org/abs/2603.09690},
}

@article{Gianna26,
  author       = {Brazke, Denis and Götzmann, Gianna and Knüpfer, Hans},
  title        = {{$\Gamma$}-convergence of higher-order phase transition models},
  journaltitle = {Nonlinear Analysis},
  volume       = {263},
  date         = {2026},
  eid          = {113971},
  doi          = {10.1016/j.na.2025.113971},
  issn         = {0362-546X},
  mrnumber     = {4970116},
  mrclass      = {49J45 (82B26)},
  mrreviewer   = {Chiara Gavioli},
}

@article{Davide25,
  author       = {Brusca, Giuseppe Cosma and Donati, Davide and Trifone, Chiara},
  title        = {Singular perturbations models in phase transitions for anisotropic higher-order
                  materials},
  journaltitle = {Calculus of Variations and Partial Differential Equations},
  volume       = {64},
  number       = {8},
  date         = {2025},
  eid          = {243},
  doi          = {10.1007/s00526-025-03120-4},
  issn         = {0944-2669},
  mrnumber     = {4955662},
  mrclass      = {49J45 (26B30 74G65 74N15)},
  mrreviewer   = {Paolo Maria Mariano},
}

@online{Steinke2025,
  author       = {Colasanto, Francesco and Steinke, Pascal},
  title        = {Second-order {Gamma} limit for the {Cahn-Hilliard} functional with {Dirichlet}
                  boundary conditions},
  date         = {2025},
  eprinttype   = {arxiv},
  eprint       = {2510.15431},
  eprintclass  = {math.AP},
  doi          = {10.48550/arXiv.2510.15431},
  url          = {https://arxiv.org/abs/2510.15431},
}

@article{Kreutz1,
  author       = {Fonseca, Irene and Kreutz, Leonard and Leoni, Giovanni},
  title        = {Second-order {$\Gamma$}-limit for the {Cahn-Hilliard} functional with
                  {Dirichlet} boundary conditions, {I}},
  journaltitle = {Calculus of Variations and Partial Differential Equations},
  volume       = {65},
  number       = {1},
  date         = {2026},
  eid          = {8},
  doi          = {10.1007/s00526-025-03164-6},
  issn         = {0944-2669},
  mrnumber     = {4999779},
  mrclass      = {49J45 (35B25 49Q20)},
}

@article{Kreutz2,
  author       = {Fonseca, Irene and Kreutz, Leonard and Leoni, Giovanni},
  title        = {Second-order {$\Gamma$}-limit for the {Cahn-Hilliard} functional with
                  {Dirichlet} boundary conditions, {II}},
  journaltitle = {Calculus of Variations and Partial Differential Equations},
  volume       = {65},
  number       = {8},
  date         = {2026},
  eid          = {237},
  doi          = {10.1007/s00526-026-03392-4},
  issn         = {0944-2669},
  mrnumber     = {5103957},
  mrclass      = {49J45 (35B25 49Q20)},
}

@article{BellaMarziani25,
  author       = {Bella, Peter and Marziani, Roberta},
  title        = {{$\Gamma$}-convergence for plane to wrinkles transition problem},
  journaltitle = {Journal of Nonlinear Science},
  volume       = {35},
  number       = {1},
  date         = {2025},
  eid          = {23},
  doi          = {10.1007/s00332-024-10114-7},
  issn         = {0938-8974},
  mrnumber     = {4836731},
  mrclass      = {74N15 (49J45)},
}

@online{Marziani2026,
  author       = {Marziani, Roberta},
  title        = {Wrinkling in the {Lamé} problem: a {$\Gamma$}-convergence approach},
  date         = {2026},
  eprinttype   = {arxiv},
  eprint       = {2605.19598},
  eprintclass  = {math.AP},
  doi          = {10.48550/arXiv.2605.19598},
  url          = {https://arxiv.org/abs/2605.19598},
}

@article{CDMZ20,
  author       = {Conti, Sergio and Diermeier, Johannes and Melching, David and Zwicknagl, Barbara},
  title        = {Energy scaling laws for geometrically linear elasticity models for
                  microstructures in shape memory alloys},
  journaltitle = {ESAIM: Control, Optimisation and Calculus of Variations},
  volume       = {26},
  date         = {2020},
  eid          = {115},
  doi          = {10.1051/cocv/2020020},
  issn         = {1292-8119},
  mrnumber     = {4185057},
  mrclass      = {74G65 (49J40 74N15)},
}

@article{Z14,
  author       = {Zwicknagl, Barbara},
  title        = {Microstructures in low-hysteresis shape memory alloys: scaling regimes and
                  optimal needle shapes},
  journaltitle = {Archive for Rational Mechanics and Analysis},
  volume       = {213},
  number       = {2},
  date         = {2014},
  pages        = {355--421},
  doi          = {10.1007/s00205-014-0736-y},
  issn         = {0003-9527},
  mrnumber     = {3211854},
  mrclass      = {74A50 (74B20 74N15 74N30)},
  mrreviewer   = {Pilade Foti},
}

@article{TS21,
  author       = {Simon, Theresa M.},
  title        = {Rigidity of branching microstructures in shape memory alloys},
  journaltitle = {Archive for Rational Mechanics and Analysis},
  volume       = {241},
  number       = {3},
  date         = {2021},
  pages        = {1707--1783},
  doi          = {10.1007/s00205-021-01679-8},
  issn         = {0003-9527},
  mrnumber     = {4284533},
  mrclass      = {74A60 (49J45)},
  mrreviewer   = {Marin Marin},
}

@article{TS21a,
  author       = {Simon, Theresa M.},
  title        = {Quantitative aspects of the rigidity of branching microstructures in shape
                  memory alloys via {H}-measures},
  journaltitle = {SIAM Journal on Mathematical Analysis},
  volume       = {53},
  number       = {4},
  date         = {2021},
  pages        = {4537--4567},
  doi          = {10.1137/18M1220017},
  issn         = {0036-1410},
  mrnumber     = {4298536},
  mrclass      = {74N15 (35A15 74G55)},
  mrreviewer   = {Song Jiang},
}

@article{KW14,
  author       = {Kohn, Robert V. and Wirth, Benedikt},
  title        = {Optimal fine-scale structures in compliance minimization for a uniaxial load},
  journaltitle = {Proceedings of the Royal Society A: Mathematical, Physical and Engineering
                  Sciences},
  volume       = {470},
  number       = {2170},
  date         = {2014},
  eid          = {20140432},
  doi          = {10.1098/rspa.2014.0432},
  issn         = {1364-5021},
  mrnumber     = {3787032},
  mrclass      = {82D55},
}

@article{KW16,
  author       = {Kohn, Robert V. and Wirth, Benedikt},
  title        = {Optimal fine-scale structures in compliance minimization for a shear load},
  journaltitle = {Communications on Pure and Applied Mathematics},
  volume       = {69},
  number       = {8},
  date         = {2016},
  pages        = {1572--1610},
  doi          = {10.1002/cpa.21589},
  issn         = {0010-3640},
  mrnumber     = {3518240},
  mrclass      = {74P20 (74B05 74M25 74P05)},
  mrreviewer   = {Andrzej Trzęsowski},
}

@article{PW22,
  author       = {Potthoff, Jonas and Wirth, Benedikt},
  title        = {Optimal fine-scale structures in compliance minimization for a uniaxial load in
                  three space dimensions},
  journaltitle = {ESAIM: Control, Optimisation and Calculus of Variations},
  volume       = {28},
  date         = {2022},
  eid          = {27},
  doi          = {10.1051/cocv/2022023},
  issn         = {1292-8119},
  mrnumber     = {4429407},
  mrclass      = {49Q10 (49Q12 74P15)},
  mrreviewer   = {Joaquín Mura},
}

@article{ContiSchweizer06nonlin,
  author       = {Conti, Sergio and Schweizer, Ben},
  title        = {Rigidity and gamma convergence for solid-solid phase transitions with
                  {$\mathrm{SO}(2)$} invariance},
  journaltitle = {Communications on Pure and Applied Mathematics},
  volume       = {59},
  number       = {6},
  date         = {2006},
  pages        = {830--868},
  doi          = {10.1002/cpa.20115},
  issn         = {0010-3640},
  mrnumber     = {2217607},
  mrclass      = {74G65 (49J45 74N15)},
  mrreviewer   = {Giovanni Alberti},
}

@article{ContiSchweizer06lin,
  author       = {Conti, Sergio and Schweizer, Ben},
  title        = {A sharp-interface limit for a two-well problem in geometrically linear
                  elasticity},
  journaltitle = {Archive for Rational Mechanics and Analysis},
  volume       = {179},
  number       = {3},
  date         = {2006},
  pages        = {413--452},
  doi          = {10.1007/s00205-005-0397-y},
  issn         = {0003-9527},
  mrnumber     = {2208322},
  mrclass      = {74G65 (49J45 74N99)},
  mrreviewer   = {Marc Oliver Rieger},
}

@article{FriedrichDavoli25,
  author       = {Davoli, Elisa and Friedrich, Manuel},
  title        = {Two-well linearization for solid-solid phase transitions},
  journaltitle = {Journal of the European Mathematical Society},
  volume       = {27},
  number       = {2},
  date         = {2025},
  pages        = {615--707},
  doi          = {10.4171/jems/1385},
  issn         = {1435-9855},
  mrnumber     = {4859576},
  mrclass      = {35Q74 (49J45 49Q20 74E99)},
  mrreviewer   = {Xiaoguang Allan Zhong},
}

@article{ContiFonsecaLeoni02,
  author       = {Conti, Sergio and Fonseca, Irene and Leoni, Giovanni},
  title        = {A {$\Gamma$}-convergence result for the two-gradient theory of phase transitions},
  journaltitle = {Communications on Pure and Applied Mathematics},
  volume       = {55},
  number       = {7},
  date         = {2002},
  pages        = {857--936},
  doi          = {10.1002/cpa.10035},
  issn         = {0010-3640},
  mrnumber     = {1894158},
  mrclass      = {49J45 (35B25 74G65 74N15)},
  mrreviewer   = {Tomáš Roubíček},
}

@article{ModicaMortola77,
  author       = {Modica, Luciano and Mortola, Stefano},
  title        = {Un esempio di {$\Gamma^{-}$}-convergenza},
  journaltitle = {Bollettino della Unione Matematica Italiana. B, Serie V},
  volume       = {14},
  number       = {1},
  date         = {1977},
  pages        = {285--299},
  mrnumber     = {0445362},
  mrclass      = {49A50},
  mrreviewer   = {Francesco Barbieri},
}

@book{Braides02,
  author       = {Braides, Andrea},
  title        = {{$\Gamma$}-convergence for beginners},
  series       = {Oxford Lecture Series in Mathematics and its Applications},
  publisher    = {Oxford University Press},
  location     = {Oxford},
  number       = {22},
  date         = {2002},
  pagetotal    = {xii+218},
  doi          = {10.1093/acprof:oso/9780198507840.001.0001},
  isbn         = {0-19-850784-4},
  mrnumber     = {1968440},
  mrclass      = {49-02 (35B27 49J45 49K40 74Q05)},
  mrreviewer   = {Ilaria Fragalà},
}

@article{KitavtsevLuckhausRueland17,
  author       = {Kitavtsev, Georgy and Luckhaus, Stephan and Rüland, Angkana},
  title        = {Surface energies emerging in a microscopic, two-dimensional two-well problem},
  journaltitle = {Proceedings of the Royal Society of Edinburgh Section A: Mathematics},
  volume       = {147},
  number       = {5},
  date         = {2017},
  pages        = {1041--1089},
  doi          = {10.1017/S0308210516000433},
  issn         = {0308-2105},
  mrnumber     = {3705318},
  mrclass      = {74N15 (74B20 74N05)},
  mrreviewer   = {Andrzej Trzęsowski},
}

@online{MachillTartar,
  author       = {Machill, Lennart},
  title        = {Sharper energy scaling bounds of the singularly perturbed {Tartar} square},
  date         = {2026},
  eprinttype   = {arxiv},
  eprint       = {2611.09500},
  eprintclass  = {math.AP},
  doi          = {10.48550/arXiv.2611.09500},
  url          = {https://arxiv.org/abs/2611.09500},
}

@article{RRT23,
  author       = {Raiţă, Bogdan and Rüland, Angkana and Tissot, Camillo},
  title        = {On scaling properties for two-state problems and for a singularly perturbed
                  {$T_3$} structure},
  journaltitle = {Acta Applicandae Mathematicae},
  volume       = {184},
  number       = {1},
  date         = {2023},
  eid          = {5},
  doi          = {10.1007/s10440-023-00557-7},
  issn         = {0167-8019},
  mrnumber     = {4566177},
  mrclass      = {35Q74 (35F05 74G99 74N05)},
}

@article{CZ16,
  author       = {Conti, Sergio and Zwicknagl, Barbara},
  title        = {Low volume-fraction microstructures in martensites and crystal plasticity},
  journaltitle = {Mathematical Models and Methods in Applied Sciences},
  volume       = {26},
  number       = {7},
  date         = {2016},
  pages        = {1319--1355},
  doi          = {10.1142/S0218202516500317},
  issn         = {0218-2025},
  mrnumber     = {3494679},
  mrclass      = {74C05 (35A15 35Q74 49J40 74G65 74N15)},
  mrreviewer   = {Carolin Kreisbeck},
}

@article{GinsterZwicknagl24,
  author       = {Ginster, Janusz and Zwicknagl, Barbara},
  title        = {Energy scaling laws for microstructures: from helimagnets to martensites},
  journaltitle = {Calculus of Variations and Partial Differential Equations},
  volume       = {63},
  number       = {1},
  date         = {2024},
  eid          = {8},
  doi          = {10.1007/s00526-023-02604-5},
  issn         = {0944-2669},
  mrnumber     = {4668994},
  mrclass      = {82B21 (49J40 74G65 74N15 82B24)},
}

@article{KnupferStantejsky22,
  author       = {Knüpfer, Hans and Stantejsky, Dominik},
  title        = {Asymptotic shape of isolated magnetic domains},
  journaltitle = {Proceedings of the Royal Society A: Mathematical, Physical and Engineering
                  Sciences},
  volume       = {478},
  number       = {2263},
  date         = {2022},
  eid          = {20220018},
  doi          = {10.1098/rspa.2022.0018},
  issn         = {1364-5021},
  mrnumber     = {4466228},
  mrclass      = {78A30 (82D40)},
}

@article{KnupferMuratovNolte19,
  author       = {Knüpfer, Hans and Muratov, Cyrill B. and Nolte, Florian},
  title        = {Magnetic domains in thin ferromagnetic films with strong perpendicular
                  anisotropy},
  journaltitle = {Archive for Rational Mechanics and Analysis},
  volume       = {232},
  number       = {2},
  date         = {2019},
  pages        = {727--761},
  doi          = {10.1007/s00205-018-1332-3},
  issn         = {0003-9527},
  mrnumber     = {3925530},
  mrclass      = {78M35 (49Q10 74F15 74K35 78A48)},
  mrreviewer   = {Valeri G. Yakhno},
}

@article{ChoksiKohnOtto99,
  author       = {Choksi, Rustum and Kohn, Robert V. and Otto, Felix},
  title        = {Domain branching in uniaxial ferromagnets: a scaling law for the minimum energy},
  journaltitle = {Communications in Mathematical Physics},
  volume       = {201},
  number       = {1},
  date         = {1999},
  pages        = {61--79},
  doi          = {10.1007/s002200050549},
  issn         = {0010-3616},
  mrnumber     = {1669433},
  mrclass      = {49N90 (58E50 82D40)},
}

@article{RiedRoman25,
  author       = {Ried, Tobias and Román, Carlos},
  title        = {Domain branching in micromagnetism: scaling law for the global and local
                  energies},
  journaltitle = {Revista Matemática Iberoamericana},
  volume       = {41},
  number       = {2},
  date         = {2025},
  pages        = {401--460},
  doi          = {10.4171/rmi/1508},
  issn         = {0213-2230},
  mrnumber     = {4879783},
  mrclass      = {49N60 (49J10 49J45 74N15 82D40)},
}
%

\end{document}